\documentclass{article}

\usepackage{amsmath,amsfonts,amssymb,amsthm,bbm,enumerate,hyperref,mathrsfs,mathtools,xcolor}

\newtheorem*{theorem*}{Theorem}
\newtheorem{theorem}{Theorem}
\newtheorem{lemma}[theorem]{Lemma}
\newtheorem{proposition}[theorem]{Proposition}
\newtheorem{corollary}[theorem]{Corollary}
\newtheorem*{example*}{Example}
\newtheorem*{remark*}{Remark}
\newtheorem{question}{Question}
\newtheorem{theorema}{Theorem}

\theoremstyle{definition}
\newtheorem{definition}[theorem]{Definition}
\newtheorem{example}[theorem]{Example}
\newtheorem{remark}[theorem]{Remark}

\mathtoolsset{showonlyrefs}

\def\S{{\mathbb S}^2}
\def\M{\mathcal M}
\def\R{\mathbb R}
\def\Z{\mathbb Z}
\def\Tset{\mathbb T}
\def\o{\omega}
\def\a{\alpha}
\def\e{\varepsilon}
\def\t{\theta}
\def\f{\varphi}
\def\T{\Theta}

\def\g{\gamma}
\def\s{\sigma}
\def\C{\mathcal C}
\def\W{\mathcal W}
\def\Rot{\mathcal R}
\def\symp{\textrm{Symp}_{\omega}^{\infty}}
\def\Fcal{\mathcal F}
\def\Gcal{\mathcal G}
\def\Ucal{\mathcal U}
\def\Vcal{\mathcal V}
\def\Ocal{\mathcal O}
\def\Nset{\mathbb N}
\def\E{\mathcal E}
\def\B{\mathcal B}
\def\N{\mathcal N}

\def\A{\mathcal A}
\def\id{\mathrm{id}}
\def\L{\mathcal L}
\def\D{\mathbb D}
\def\G{\mathcal G}
\def\Q{\mathcal Q}
\def\n{\frak n}
\def\m{\frak m}
\def\q{\frak q}
\def\p{\frak p}
\def\afrak{\frak a}

\def\adj{L_{\rho}^*}
\def\dvol{\mathrm{dvol}}

\newcommand{\tnorm}[1]{\vert\!\vert\!\vert #1 \vert\!\vert\!\vert}
\newcommand{\new}[1]{{#1}}

\title{On the Richness of Dynamics of Geodesic Flows on Nearly Round Spheres}
\author{Andrew Clarke\footnote{Universitat Politècnica de Catalunya: andrew.michael.clarke@upc.edu}}
\date{\today}

\begin{document}

\maketitle

\abstract{Motivated by problems of metric entropy, it is proved that any near-identity smooth symplectic embedding of a disc in the plane is realised by a Poincaré map of a nearly round geodesic flow on the 2-sphere. More precisely, we consider the return map to the equator of the geodesic flow on the round 2-sphere. The Poincaré section inside an energy level is a topological annulus, and the return map is the identity. Fix a disc that does not accumulate on the boundary of this annulus, and fix any smooth sufficiently close-to-the-identity symplectic embedding of this disc. Then, by a small smooth perturbation of the metric we can find a geodesic flow whose return map is precisely the symplectic embedding of the disc we have fixed. This is an inversion problem, and the proof is an application of a Nash-Moser theorem to the operator that sends Riemannian metrics to the generating functions of near-identity symplectic maps. The proof utilises a variety of ideas from different areas of mathematics, including Hamiltonian dynamics and Riemannian geometry (as is always the case with geodesic flows), as well as functional analysis, partial differential equations, and integral geometry. The result has many consequences; for example, we obtain geodesic flows exhibiting homoclinic tangencies, Newhouse domains, and universal dynamics. One consequence of particular interest is the existence of smooth metrics arbitrarily close to the round metric for which the geodesic flow has positive metric entropy, thus answering affirmatively a long-standing open question. }

\tableofcontents

\section{Introduction}

This work is motivated by questions regarding the metric entropy of geodesic flows on the 2-sphere, which we denote by $\S$. Recall that the geodesic flow $\phi^t_g$ on $\S$ with respect to a smooth Riemannian metric $g$ is the Hamiltonian flow of the function $H(p,q)=\frac{1}{2}|p|_{g}^2$ with respect to the standard symplectic form $\o=dp \wedge dq$ via Hamilton's equations of motion: $\dot p = - \partial_q H$, $\dot q = \partial_p H$. As the dynamics of the geodesic flow is the same on every nonzero energy level, we may restrict our attention to the cosphere bundle $ST^*\S$ of covectors $(p,q) \in T^*\S$ such that $|p|_g=1$. We define the \emph{maximal Lyapunov exponent} of a covector $(p,q) \in ST^*\S$ by
\begin{equation}\label{eq_maxlyap}
\lambda_{\mathrm{max}}(p,q) = \limsup_{t \to \infty} \frac{1}{t} \log \left\| D \phi^t_g (p,q) \right\|,
\end{equation}
which measures the exponential rate of divergence of nearby orbits from that of $(p,q)$. Pesin's formula for the \emph{metric entropy} of the geodesic flow $\phi^t_g$ is 
\begin{equation}\label{eq_metricentropy}
h(g) = \int_{S T^* \S} \lambda_{\mathrm{max}}(p,q) \, d \mu(p,q)
\end{equation}
where $\mu$ is the Liouville measure on $ST^*\S$ \cite{pesin1977characteristic}. 

A fundamental question in the study of geodesic flows is: when is $h(g)>0$? In the case of non-positive curvature, there are some partial answers. For example Anosov proved that geodesic flows on closed manifolds of negative curvature are uniformly hyperbolic, a result that lent his name to uniformly hyperbolic flows and diffeomorphisms \cite{anosov1967geodesic}. Such flows trivially have positive metric entropy, but it cannot happen on $\S$. Indeed, the Gauss-Bonnet theorem implies that manifolds with negative curvature have negative Euler characteristic, which in turn implies that the genus is at least 2. Donnay constructed smooth metrics on $\S$ with positive metric entropy (and curvature that is positive in some places and negative in others) by projecting a hyperbolic metric onto a punctured $\S$, and blowing up and smoothing out the puncture points \cite{donnay1988geodesic}. In a sequel, he also constructed metrics on $\S$ with ergodic geodesic flows \cite{donnay1988geodesic2}. Real-analytic examples were constructed in \cite{burns1989real}. 

The case of positively curved metrics, however, is more subtle, and the following question has not been adequately addressed in the literature to date\footnote{While this article was being prepared, the paper \cite{liu2026positive} appeared on arXiv. The authors claim a proof of Theorem \ref{theorem_a} via a version of Theorem \ref{theorem_b}. I have not been able to verify the validity of the argument. The present work was conducted independently. }. 

\begin{question}\label{question1}
Are there smooth positively curved metrics on $\S$ for which the geodesic flow has positive metric entropy?
\end{question}

The question can be made even more stringent by demanding that the metric in question be taken close to the round metric, that is, the standard metric on $\S$ for which every geodesic is a great circle. 

\begin{question}\label{question2}
Are there metrics arbitrarily close to the round metric on $\S$ for which the geodesic flow has positive metric entropy?
\end{question}

A more difficult question, due to the requirement for control of the dynamics globally, is that of ergodicity.

\begin{question}\label{question3}
Are there smooth positively curved metrics on $\S$ for which the geodesic flow is ergodic?
\end{question}

These questions were described in \cite{knieper2002c} as `the outstanding open questions in the interface of geometry and ergodic theory'\footnote{In particular, Questions \ref{question1} and \ref{question3} were thus described. Question \ref{question2} was communicated to me in conversation by G. Knieper at a conference at the University of Warwick in January 2020. It is mentioned explicitly in Problem 2.18 of \cite{berger2026wild}. The paper \cite{burns2021open} mentions the nearly round case as being of particular interest, although that is in the context of ergodicity. }. Question \ref{question3} is beyond the methods introduced in this paper, but the following main result gives an affirmative answer to Questions \ref{question1} and \ref{question2}. 

\begin{theorema}\label{theorem_a}
There are smooth metrics arbitrarily close to the round metric on $\S$ for which the geodesic flow has positive metric entropy. 
\end{theorema}

Question \ref{question2} should be understood as the geodesic analogue of Herman's positive entropy conjecture, which asks: `are there smooth symplectic diffeomorphisms of the unit disc in $\R^2$, arbitrarily close to the identity in the $C^{\infty}$ topology, that have positive metric entropy?' \cite{Herman1998}. The reason Question \ref{question2} is its analogue is the following. Define a Poincaré section $\Sigma_0$ as the set of covectors $(p,q)\in ST^*\S$ for which $q$ lies on the equator, and $p$ points into the northern hemisphere. Since every geodesic is a great circle, every orbit of the geodesic flow is periodic with the same period (inside an energy level), and so the return map to $\Sigma_0$ is the identity. Therefore Question \ref{question2} becomes: by perturbing the Riemannian metric, can we produce a perturbation of the identity map in the Poincaré section that has positive metric entropy?

Herman's positive entropy conjecture was proved to be true via a remarkable construction due to Berger and Turaev \cite{berger2019herman}. The outline of the construction is as follows. They first construct a smooth symplectic diffeomorphism $F$ (far from the identity) of the unit disc $\D$ with positive metric entropy by modifying Arnold's cat map on $\Tset^2$ and projecting it onto $\D$. This map $F$ possesses a large stochastic island, that is, \new{an invariant domain, bounded by finitely many heteroclinic links, at every point of which the maximal Lyapunov exponent is positive.} Each of the four boundary components of this stochastic island is the coinciding stable and unstable manifolds of a hyperbolic 2-periodic orbit. Then, starting with the identity map, they perturb to make the origin an elliptic fixed point; by perturbing again, a homoclinic tangency is constructed, as per \cite{gelfreich2010universal}. Then, by unfolding the homoclinic tangency, a map exhibiting universal dynamics is produced, which means the renormalised iterations of the map approximate any symplectic dynamics, including that of $F$ \cite{gonchenko2007homoclinic}. This is not enough, however, because the property of having positive metric entropy is not stable under perturbation. They prove, however, that maps close to $F$ for which the separatrices bounding the stochastic island persist (that is, the stable and unstable manifolds of the hyperbolic 2-periodic orbits coincide for the perturbed map) also have positive metric entropy. Finally, by a clever perturbation scheme, they prove that the stable and unstable manifolds of the hyperbolic 2-periodic orbits of their approximation of $F$ can be made to coincide, and so the resulting symplectic map is close to the identity and has positive metric entropy. 

The reason their construction is outlined here is because the strategy of the proof of Theorem \ref{theorem_a} is to reconstruct those near-identity symplectic maps with positive metric entropy as the Poincaré map of the geodesic flow corresponding to a nearly round Riemannian metric. However a direct reconstruction appears to be \new{prohibitively} difficult. Indeed, the construction described above is complex, and the equations of the geodesic flow are restrictive, which leads us to the central question of this paper: \emph{in which sense are the geodesic flow equations restrictive?} On one hand, the Hamiltonian is a homogeneous quadratic polynomial in the momenta, which is certainly a small subclass of the set of all smooth Hamiltonians. Consequently, geodesic flows are studied in a class of their own, in the sense that perturbation results are proved independently for geodesic flows, by showing explicitly that the desired perturbation can be obtained via direct perturbation of the metric. The following theorem shows that, in the context of geodesic flows on nearly round 2-spheres, this is not necessary. 

\begin{theorema}\label{theorem_b}
Fix a closed disc $D$ of radius less than $1$ in $\R^2$. Any smooth symplectic map $f:D \to \R^2$, sufficiently close to the identity, is realised precisely by the first return map of a geodesic flow on a nearly round $\S$ to the Poincaré section inside the cosphere bundle defined by points on the equator with covectors pointing into the northern hemisphere. 
\end{theorema}

A more precise statement of the theorem is given later in the paper, after introducing some preliminary concepts (see Theorem \ref{theorem_main} in Section \ref{sec_mainresult}). The strategy for the proof of Theorem \ref{theorem_b} is to analyse the operator that sends Riemannian metrics to the Poincaré map, and to prove that it is locally surjective in a neighbourhood of the round metric. A regular inverse function theorem does not work here, for two reasons: first of all, the space of smooth metrics on $\S$ does not form a Banach space, but rather a Fréchet space; and in addition, there is no hope for this operator to be invertible. Indeed, the operator is not injective, so the inversion problem is underdetermined. Instead, we use a Nash-Moser-type theorem. The precise formulation we use is Theorem \ref{theorem_nashmoser}, which is from Hamilton's monograph on the topic \cite{hamilton1982inverse}.

\subsection{Metric Entropy Versus Topological Entropy}

A related concept is that of \emph{topological entropy}. Topological entropy is bounded from below by metric entropy, and so Theorem \ref{theorem_a} also implies that these nearly round geodesic flows have positive topological entropy. This fact is already known, however. Indeed, positive topological entropy follows from the existence of a transverse homoclinic to a hyperbolic closed geodesic. This gives a more straightforward blueprint for proofs of positive topological entropy, and consequently there have been many results in this direction. In the 90s Knieper and Weiss constructed an example of a metric on $\S$ with positive curvature for which the geodesic flow has positive topological entropy \cite{knieper1994surface}. Then in 2002, two papers appeared at around the same time proving in fact that \emph{generic} metrics on $\S$ have positive topological entropy \cite{contreras2002genericity,knieper2002c}. While the proof of \cite{contreras2002genericity} gives only $C^2$-genericity, the genericity established in \cite{knieper2002c} holds in the $C^{\infty}$ topology. The latter, however, uses the topology of $\S$ in an essential way, whereas the former was later generalised by Contreras to arbitrary smooth closed manifolds, in what is the most general result to date regarding positive topological entropy in geodesic flows \cite{contreras2010geodesic}. The results of \cite{contreras2010geodesic,knieper2002c} were extended to the class of hypersurfaces of Euclidean space equipped with the ambient metric, rather than allowing arbitrary perturbations of the metric \cite{clarke2022generic}. The latter paper also generalised the result of \cite{knieper2002c} to the real-analytic topology. A goal for the future would be to generalise the genericity result of \cite{contreras2010geodesic} to more stringent topologies, such as $C^{\infty}$ or even $C^{\omega}$. 

\subsection{Outline of the Proof of Theorem \ref{theorem_b}}

As we have already mentioned, the main idea of the proof is to apply Hamilton's Nash-Moser theorem. Appendix \ref{appendix_nashmoser} contains the relevant definitions and statements that we need from that paper. Briefly, the Nash-Moser theorem asserts that a smooth tame map $\Phi$ between tame Fréchet spaces for which the linearisation $D\Phi$ admits a smooth tame right inverse is locally surjective. We thus aim to frame the problem in that way. The main ideas of the proof are the following:
\begin{enumerate}
\item
First we note that, by the Korn-Lichtenstein theorem, every Riemannian metric on $\S$ is conformally equivalent to the round metric $g_0$, and so, as in \cite{guillemin1976radon}, we need only consider metrics of the form $g_{\rho}=e^{2\rho} g_0$ where $\rho \in C^{\infty} \left( \S \right)$ \cite{chern1955elementary}. We note that $C^{\infty} \left( \S \right)$ is a tame space. 
\item
We consider a Poincaré section given by unit cotangent vectors with base point on the equator of $\S$ (i.e. on the intersection of $\S$ with the horizontal plane through the origin) and momentum pointing into the northern hemisphere. There is a well-defined map $\Psi$ that sends $\rho$ to the corresponding Poincaré map $F \in \symp(U)$, for some subset $U$ of the Poincaré section. 
\item
The space $\symp(U)$ is not a linear space, so instead we work with generating functions. Every near-identity symplectic map has a generating function that vanishes at the origin (Lemma \ref{lemma_genfun}), and thus belongs to $C^{\infty}_0(D)$ for some disc $D$ in $U$. The space $C^{\infty}_0(D)$ is tame, and so we have an operator $\Phi:C^{\infty} \left( \S \right) \to C^{\infty}_0(D)$ between tame spaces. It remains to prove that $\Phi$ is a smooth tame map, that $D\Phi$ has a right inverse, and that this right inverse is smooth tame. 
\item
The majority of the work is in the inversion of $D\Phi$. The Nash-Moser theorem requires inversion of $D\Phi$ in a neighbourhood of $0$, and not just at $0$ itself. The inversion is equivalent to inverting $L_{\rho}\eta$, the Hamiltonian of the perturbation of the return map. This problem is heavily underdetermined, in the sense that the map $(\rho,\eta) \mapsto L_{\rho}\eta$ is not injective. The idea of the inversion is to compute the adjoint $L_{\rho}^*$ of $L_{\rho}$ with respect to the $L^2$ inner product, and to invert $L_{\rho} L_{\rho}^*$. Indeed if $\left(L_{\rho} L_{\rho}^*\right)^{-1}$ is its inverse, then $L_{\rho}^* \left(L_{\rho} L_{\rho}^*\right)^{-1}$ would be an inverse of $L_{\rho}$. 
\item
There are problems with this strategy. The first problem is that $L_{\rho}^* u$ is not necessarily a smooth function for $\rho \in C^{\infty}(\S)$ and $u\in C^{\infty}(U)$; indeed, generally it has discontinuities. This is resolved by choosing a smooth function $\chi$ that is zero near the discontinuities of the adjoint, and 1 outside a neighbourhood of those discontinuities. We then consider the operator $L_{\rho} \chi L_{\rho}^*$. The second problem is that this operator does not necessarily return functions supported in $U$, so we choose a bump function $\psi_0$ supported in $U$ and equal to 1 on $D$, and multiply the operator on the left with $\psi_0$. We also multiply on the right with the same bump function to guarantee a certain symmetry later on. The result is the so-called \emph{normal operator} $\N_{\rho} = \psi_0 L_{\rho} \chi L_{\rho}^* \psi_0$. 
\item
Inversion of the normal operator implies the right inversion of $L_{\rho}$ on $D$. With the intention of using the powerful methods of Fourier analysis and Hilbert space (in particular the Sobolev spaces), we extend the normal operator to functions defined on $\Tset^2$. However we could not expect $\N_{\rho}$ to be invertible on any Sobolev space $H^{\s}(\Tset^2)$, because it annihilates functions supported outside $U$. We therefore choose another bump function $\psi_1$ that is 0 near $D$ such that $\psi_0+\psi_1>0$, and define $\A_{\rho} = \N_{\rho} + \psi_1 \B \psi_1$, with $\B$ a particular invertible linear operator (the Bessel potential of order 1). 
\item
We then invert $\A_{\rho}$ as follows. It is not hard to show that $\A_0$ is invertible using the \emph{Funk transform}, an integral transform that returns the average of a function over a great circle of $\S$. This transform emerges naturally when $\rho=0$. Then, by studying the way in which nearby geodesics intersect one another, and using the Neumann series, it is shown that $\A_{\rho}$ is invertible for small $\rho$. 
\item
Finally we obtain tame estimates on $\Phi$ and on the inverse of its linearisation. This requires a variety of tools from the theory of ordinary and partial differential equations, and functional analysis, including Gronwall's inequality, and Peetre's and Young's inequalities. Every estimate is reduced to a single estimate in $\rho$, where $\rho$ is assumed to depend on parameters, in order to avoid calculating higher derivatives in $\rho$. 
\end{enumerate}

\subsection{Philosophical Implications and Extensions of Theorem \ref{theorem_b}}

Incidentally, the methods used to prove the Nash-Moser theorem that is applied in this paper (Theorem \ref{theorem_nashmoser}) were invented by Nash to prove his famous embedding theorems \cite{nash1954c,nash1956imbedding}. Those theorems raised an intriguing philosophical question: \emph{why have we developed the heavy machinery of Riemannian geometry if, in the end, we are simply working in a higher-dimensional Euclidean space?} Theorem \ref{theorem_b} of the present paper raises a philosophical question in the same spirit: \emph{why study geodesic flows if they contain all symplectic dynamics?}

Of course Theorem \ref{theorem_b} is only a local result, in contrast with the absolute generality of Nash's theorems, and the study of geodesic flows is far from over. The locality of Theorem \ref{theorem_b} is twofold. First of all, the methods of this paper apply only to the restriction of the return map to a disc in the Poincaré section, which itself is an annulus. Controlling the dynamics of the return map in the full section, or even a sub-annulus, appears to be impossible for the following reason. The linearisation of the operator we study is closely related to the Funk transform, which annihilates odd functions of $\S$. When we restrict attention to a disc, it doesn't matter whether functions are odd or even globally. However if we attempt to control dynamics in an annulus, odd functions would not be attainable by any potential right inverse. In addition, we would have to multiply the adjoint of the linearisation of our operator by a function of $\S$ supported away from the equator to guarantee smoothness, which would cut off some pairs of conjugate points. This would render the rest of the proof impossible via the methods of this paper. 

The other manner in which Theorem \ref{theorem_b} is a local result is that it applies only to perturbations of the round metric on $\S$. This leads to a natural question: can this result be generalised to other Riemannian manifolds? One class of Riemannian manifolds to which the proof can likely be repeated verbatim is \emph{Zoll surfaces}. These are topological 2-spheres with a Riemannian metric such that all geodesics are closed and have equal length. The round sphere itself is the prototypical example of a Zoll surface. In fact the Funk transform that is used in this paper was developed for the purpose of constructing Zoll surfaces \cite{funk1913flachen,funk1915geometrische}. This method was further developed by Guillemin, who also used Nash-Moser techniques in that context \cite{guillemin1976radon}. 

Curiously, it seems that the methods of this paper do not apply to the standard geodesic flow along straight lines in the plane. The natural setting is to take two transverse sections along a straight line, and to look at the Poincaré map of the geodesic flow from one section to the other. If we choose the sections and coordinates well, the return map is $:(x,y) \mapsto (x+y,y)$. The question is thus whether any smooth symplectic perturbation of that map can be obtained by perturbing the metric. We need to find zeros of Jacobi fields along the straight lines. A Jacobi field along a straight line is of the form $a+bt$ where $a,b \in \R$. These fields have no zeros in the case when $a \neq 0$ and $b=0$, and only one when $b \neq 0$, which can be located far from the region of interest, between the two sections. In addition, in this case the linearisation of the operator that sends metrics to return maps is the so-called Radon transform, that takes maps of the plane and returns the integral along a straight line. It is closely related to the Fourier transform. There is thus a mismatch: we only care about the perturbation of the metric between the two sections, so its Fourier transform is real-analytic, and by the Fourier-slice theorem its line integrals therefore have analytic dependence on the direction of the line. It follows that Poincaré maps with only smooth dependence on the direction cannot be obtained in this way. 

Nonetheless it is still not clear that an analogue of Theorem \ref{theorem_b} cannot be obtained in that setting, using other methods. A very interesting problem for the future would be to understand all settings where an analogue of Theorem \ref{theorem_b} could be obtained, or to identify true obstacles to such an analogue.

\section{The Mathematical Framework of the Problem}

In this section we describe the main objects that are studied in this paper. In addition, we introduce a useful system of coordinates, and study the generating functions of smooth near-identity symplectic maps. The main result is stated in Section \ref{sec_mainresult}. 

\subsection{Geodesic Flows on $\S$}
Denote by $q =(q_1,q_2,q_3)$ the usual Cartesian coordinates on $\R^3$, and by $p=(p_1,p_2,p_3)$ a vector in $ \R^3$. We can write the cotangent bundle of the 2-sphere as
\begin{equation}
T^* \S = \{(q,p) \in \R^3 \times \R^3 : |q|=1, \, q \cdot p=0\}
\end{equation}
The natural symplectic form on $T^* \S$ is $\o=dp \wedge dq = d (p \, dq)$. Let $g$ be a Riemannian metric on $\S$. Then the geodesic flow is the flow of the Hamiltonian function
\begin{equation}\label{eq_geodesicflow}
H(q,p) = \frac{|p|_g^2}{2} = \frac{1}{2} g^{ij}(q)p_i p_j
\end{equation}
where we are using the Einstein summation convention, and where $g^{ij}$ are the components of the inverse of the metric. 

Denote by $g_0$ the round metric, defined in spherical coordinates $(\vartheta, \phi)$ via the line element $ds^2 = d \vartheta^2 + \sin^2 \vartheta \, d \phi^2$. As was mentioned in the introduction, the Korn-Lichtenstein Theorem implies that every Riemannian metric on $\S$ is conformally equivalent to $g_0$ \cite{chern1955elementary}. Therefore, as in \cite{guillemin1976radon}, we restrict our attention to metrics of the form $g_{\rho}=e^{2\rho} g_0$ where $\rho \in C^{\infty} \left( \S \right)$. 

It can be seen from \eqref{eq_geodesicflow} that the Hamiltonian is homogeneous in the momentum $p$ with degree 2. Consequently the dynamics of the geodesic flow is the same in every energy level, and so it makes sense to fix an energy level and study the dynamics there. We denote by $S_{\rho}T^* \S$ the $g_{\rho}$-unit cotangent bundle (sometimes called the \emph{sphere bundle} with respect to $g_{\rho}$); that is, the subset of $T^* \S$ consisting of $(p,q)$ such that $q \in \S$, $p \in T_q^* \S$, and $|p|_{g_{\rho}}=1$.

\subsection{Coordinates}\label{sec_coordinates}

Denote by $\M$ the subset of $T^* \S$ consisting of $(q,p)$ such that $p \neq 0$, and if $q_3=0$ then $p_3 \neq 0$. In what follows, we introduce a new system of symplectic coordinates $(x,y,\t,\T) \in \Tset^2 \times \R \times \R_{>0}$ on $\M$, inspired by the Delaunay coordinates of celestial mechanics. We give each oriented great circle $\g$ on $\S$ different to the equator its arclength parametrisation $\g : \Tset \to \S$ such that $\g(0)$ lies on the equator, and $\gamma'(0)$ points into the northern hemisphere. Let $(q,p) \in \M$. Then there is exactly one great circle $\g$ and exactly one $\t \in \Tset$ such that $q = \g(\t)$ and $p=|p| \gamma'(\t)$. There is a unique $x \in \Tset$ such that the \emph{ascending node} is given by $\nu \coloneqq \g(0) = (\cos x, \sin x,0)$. We refer to $x$ as the \emph{longitude of the ascending node}. Denote by $\C = q \times p$ the angular momentum vector, and let $\T = |\C| = |p|$ be the total angular momentum (which equals total linear momentum since $|q|=1$ and $q \cdot p=0$ on $T^* \S$). Denote by $y=\C_3$ the vertical component of the angular momentum. Denote by $i$ the inclination between the horizontal plane and the plane containing $\g$. Then the cosine of $i$ is measured as the angle between the unit normal vectors to these planes: the vertical unit vector $e_3$ and the normalised angular momentum vector $\C/\T$. Therefore $\cos i = y/\T$. As is the case in celestial mechanics, we can recover $q$ and $p$ from these orbital elements via the formulas
\begin{equation}\label{eq_pqdelaunay}
\begin{split}
\begin{dcases}
q(x,\cos i,\t) ={}& \Rot_3 (x) \Rot_1 (i) \left(
\begin{matrix}
\cos \t \\
\sin \t \\
0 \\
\end{matrix}
\right), \\
p(x,\cos i,\t) ={}& \T \Rot_3 (x) \Rot_1 (i) \left(
\begin{matrix}
- \sin \t \\
\cos \t \\
0 \\
\end{matrix}
\right)
\end{dcases}
\end{split}
\end{equation}
where $\Rot_j(\vartheta)$ is the standard $3 \times 3$ rotation matrix by an angle $\vartheta$ around the $q_j$ axis. It remains to prove that the coordinate transformation $(x,y,\t,\T) \mapsto (q,p)$ is symplectic; that is the content of the following lemma. 

\begin{lemma}\label{lemma_delaunay}
In the coordinates $(x,y,\t,\T)$ the Liouville 1-form is $p \, dq = y \, d x + \T \, d\t$. 
\end{lemma}

\begin{proof}
\sloppy Recall that $\nu = \gamma(0)= (\cos x, \sin x,0)$ is the ascending node. Denote by $\mu = \gamma'(0)= (-\sin x \cos i, \cos x \cos i, \sin i)$ the \emph{normalised ascending momentum}. Equation \eqref{eq_pqdelaunay} implies that 
\begin{equation}\label{eq_qpmunu}
q = \nu \cos \t  +  \mu \sin \t, \quad p=\T \left( - \nu \sin \t + \mu \cos \t \right). 
\end{equation}
Directly differentiating the formula for $q$, 
\begin{equation}\label{eq_dq}
dq = \cos \t \, d \nu - \nu \sin \t \, d\t + \sin \t \, d \mu + \mu \cos \t \, d \t. 
\end{equation}
Note that $\mu \cdot \nu = 0$, and so $\mu \cdot d \nu = - \nu \cdot d \mu$. Moreover the fact that $| \mu| = |\nu| =1$ implies that $\mu \cdot d \mu = \nu \cdot d \nu = 0$. Combining these formulas with \eqref{eq_dq} and the second equation of \eqref{eq_qpmunu} yields
\begin{equation}
p \, dq = \T \, d \t + \T \mu \cdot d \nu. 
\end{equation}
Note that $d \nu = (- \sin x, \cos x,0) \, d x$, and so
\begin{equation}
\mu \cdot d \nu = \cos i \, dx = \frac{y}{\T} \, dx. 
\end{equation}
The last two equations imply that $p \, dq = \T \, d \t + y \, dx$, as required. 
\end{proof}

A particular case of significance in this paper is when $\T \equiv 1$. Indeed, in this case we have $\cos i = y$, so the ascending node and momentum are given by
\begin{equation}\label{eq_nodes}
\nu(x) = (\cos x, \sin x, 0), \quad \mu(x,y) = (-y \sin x, y \cos x, \sqrt{1-y^2}),
\end{equation}
and so the covector $(p,q)$ determined by $(x,y,\t,\T=1)$ is 
\begin{equation}\label{eq_qpmunu1}
q = \nu(x) \cos \t  +  \mu(x,y) \sin \t, \quad p= - \nu(x) \sin \t + \mu(x,y) \cos \t . 
\end{equation}
The unit normal to the plane of the oriented great circle determined by $(x,y) \in \Tset \times (-1,1)$ is
\begin{equation}\label{eq_normal}
N_0(x,y) = \nu(x) \times \mu(x,y) = (\sqrt{1-y^2} \,\sin x, -\sqrt{1-y^2} \,\cos x, y). 
\end{equation}
It can be seen that $N_0: \Tset \times (-1,1) \to \S \setminus \{ (0,0,\pm1\}$ is a diffeomorphism. Indeed, its inverse is given by
\begin{equation}\label{eq_normalinverse}
\cos x = - \frac{q_2}{\sqrt{1-q_3^2}}, \quad \sin x = \frac{q_1}{\sqrt{1-q_3^2}}, \quad y = q_3. 
\end{equation}
which is smooth on $\S \setminus \{ (0,0,\pm1\}$.

\subsection{Generating Functions of Near-Identity Symplectic Maps}

Denote by $U$ an open disc centred at the origin in $\R^2$. Let  $D$ be a closed disc centred at the origin  such that $D \subset U$. We use the Cartesian coordinates $(x,y)$ on $U$, with symplectic form $\omega = dy \wedge dx$. We say that a function $S$ is a \emph{generating function} for a symplectic map $F : U \to \R^2$ if $F(x,y)=(\bar x, \bar y)$ if and only if
\begin{equation}\label{eq_genfun0}
\bar x = x + \frac{\partial S}{\partial \bar y}(x, \bar y), \quad y = \bar y + \frac{\partial S}{\partial x}(x, \bar y). 
\end{equation}
Direct differentiation of such a function $S$ immediately implies that any map $F:(x,y) \mapsto \new{(\bar x, \bar y)}$ generated via \eqref{eq_genfun0} is necessarily symplectic.  The following lemma tells us that, for every smooth sufficiently close-to-the-identity symplectic map on $U$, there is a \new{generating function defined on $D$, unique up to the normalisation $S(0,0)=0$.} Denote by $\symp(U)$ the space of $C^{\infty}$ maps $F:U\to \R^2$ such that $F^* \o = \o$. 

\begin{lemma}\label{lemma_genfun}
There is a $C^1$-small neighbourhood $\W$ of the identity map in $\symp(U)$ such that for all $F=(F_1,F_2) \in \W$ we have:
\begin{enumerate}
\item \label{item_lemmagf1}
The map $\Upsilon_F^{-1}: U \to \R^2$ defined by $\Upsilon_F^{-1}(x,y) = (x,\bar y)$ whenever $F(x,y)=\new{(\bar x, \bar y)}$ is a $C^{\infty}$-diffeomorphism onto its image $V=\Upsilon_F^{-1}(U) \subset \R^2$; we denote by $\Upsilon_F$ its inverse. In addition $D \subset V$. 
\item \label{item_lemmagf2}
Write $\Upsilon_F(x,\bar y)=(x,\upsilon_F(x,\bar y))$. The function $S: V \to \R$ defined by
\begin{equation}\label{eq_genfun1}
S(x,\bar y) = \int_0^x \upsilon_F(s,0) \, ds + \int_0^{\bar y} \left( F_1(x, \upsilon_F(x,t))-x \right) \, dt
\end{equation}
generates $F$ in the sense of \eqref{eq_genfun0}. 
\end{enumerate}
\end{lemma}

\begin{proof}
Suppose $F \in \symp(U)$ is $C^1$-close to the identity, with $| F - \textrm{id} |_{1} \leq \e$ where $0<\e \ll 1$. Then $\Upsilon_F^{-1}(x,y) = (x,F_2(x,y))$ is $C^{\infty}$ because $F$ is. Moreover
\begin{equation}
D \Upsilon_F^{-1}(x,y) = \left(
\begin{matrix}
1 & 0 \\
\mathcal O (\e) & 1 + \mathcal O (\e)
\end{matrix}
\right)
\end{equation}
for all $(x,y) \in U$. This is clearly invertible for all sufficiently small $\e>0$, so $\Upsilon_F^{-1}$ is locally invertible with $C^{\infty}$ local inverse at every $(x,y) \in U$. In addition $\Upsilon_F^{-1}$ is injective; indeed if $\Upsilon_F^{-1}(x_1,y_1)=\Upsilon_F^{-1}(x_2,y_2)$ then $x_1=x_2$, and so $F_2(x_1,y_1)=F_2(x_1,y_2)$. Since $\partial_2 F_2=1+\mathcal O(\e) >0$ it follows that $y_1=y_2$. Therefore $\Upsilon_F^{-1}$ is a diffeomorphism onto its image, as claimed. Moreover since $D$ is compactly contained in $U$, and since $F$ is sufficiently close to the identity we have $D \subset V = \Upsilon_F^{-1}(U)$. 

As for \ref{item_lemmagf2}, we will directly differentiate the function $S$, defined by \eqref{eq_genfun1}, in order to check \eqref{eq_genfun0}. First, note that the function $\upsilon_F$ admits an implicit definition via the equation $\bar y = F_2(x, \upsilon_F(x,\bar y))$. Differentiating the latter, we find that
\begin{equation}\label{eq_upsilonFderivs}
\partial_1 \upsilon_F(x, \bar y) = -\frac{\partial_1 F_2 (x,\upsilon_F(x, \bar y))}{\partial_2 F_2 (x,\upsilon_F(x, \bar y))}, \quad \partial_2 \upsilon_F(x, \bar y) = \frac{1}{\partial_2 F_2 (x,\upsilon_F(x, \bar y))}
\end{equation}
where the denominators are $1 + \mathcal O(\e)$. Therefore
\begin{align}
\frac{d}{dx} F_1 (x, \upsilon_F(x,\bar y)) ={}& \partial_1 F_1 (x, \upsilon_F(x,\bar y)) + \partial_2 F_1 (x, \upsilon_F(x,\bar y)) \, \partial_1\upsilon_F(x,\bar y) \\
={}& \frac{\det DF (x, \upsilon_F(x,\bar y))}{\partial_2 F_2 (x, \upsilon_F(x,\bar y))} = \frac{1}{\partial_2 F_2 (x, \upsilon_F(x,\bar y))} = \partial_2 \upsilon_F(x, \bar y). 
\end{align}
Using this formula we see that the $x$-derivative of \eqref{eq_genfun1} is
\begin{equation}
\frac{\partial S}{\partial x} (x, \bar y) = \upsilon_F(x,0) + \int_0^{\bar y} \left( \partial_2 \upsilon_F(x,t) - 1 \right) \, dt = \upsilon_F(x,\bar y)-\bar y = y - \bar y. 
\end{equation}
On the other hand, the $\bar y$-derivative is 
\begin{equation}
\frac{\partial S}{\partial \bar y} (x, \bar y) =F_1(x, \upsilon_F(x,\bar y))-x = \bar x - x. 
\end{equation}
Therefore $S$ generates $F$ via \eqref{eq_genfun0}. 
\end{proof}

\subsection{A Poincaré Section and its Return Map: The Main Result}\label{sec_mainresult}

As has already been pointed out, for the round metric $g_0$ on $\S$, every orbit is periodic, and in the energy level $H_0=\frac{1}{2}$ the period is $2\pi$. In the coordinates $(x,y,\t,\T)$, the Hamiltonian is simply
\begin{equation}
H_0(x,y,\t,\T) = \frac{\T^2}{2}. 
\end{equation}
Consider the section
\begin{equation}
\Sigma_0 = \left\{ (x,y,\t,\T): \t=0, \, \T=1 \right\},
\end{equation}
which geometrically is the set of cotangent vectors of norm $1$ with footpoint on the equator, pointing into the northern hemisphere. Note that $(x,y)$ are coordinates on $\Sigma_0$, and that $\o_0=\o|_{\Sigma_0}=dy\wedge dx$. In addition there is a first-return map $F_0: \Sigma_0 \to \Sigma_0$ which is simply the identity on $\Sigma_0$ due to the periodicity of the flow. 

Consider now another metric; recall that, in this paper, we consider metrics of the form $g_{\rho} = e^{2\rho} g_0$ where $\rho \in C^{\infty}(\S)$. The Hamiltonian of the geodesic flow with respect to this metric is
\begin{equation}\label{eq_Hrho}
H_{\rho}(x,y,\t,\T) = e^{-2 \rho(q)} \frac{\T^2}{2}
\end{equation}
where $q=q(x,y/\T,\t)$ is defined via \eqref{eq_pqdelaunay}. We may define a new section $\Sigma_{\rho}$ by
\begin{equation}\label{eq_sigmarho}
\Sigma_{\rho} = \left\{ (x,y,\t,\T): \t=0, \, \T=e^{\rho(q)} \right\},
\end{equation}
which again is the equator inside the energy level $H_{\rho}=\frac{1}{2}$. Although the map $F_0: \Sigma_0 \to \Sigma_0$ is globally defined, the same is not necessarily true for the return map $F_{\rho}$ of the flow of $H_{\rho}$ to $\Sigma_{\rho}$, even in the case where $\rho$ is small, because generically the equator is no longer a closed geodesic. In order to avoid this problem we fix an open set that is compactly contained in $\Sigma_0$, and consider functions $\rho$ sufficiently small, so that the return map is well-defined in this open set. 

Indeed, fix a closed disc $D$ centred at the origin $x=y=0$ in $\Sigma_{\rho}$, and let $U$ be an open disc centred at the origin such that $D \subset U \Subset \Sigma_{\rho}$. We denote by $r_U$ the radius of $U$. The only assumption on the size of $U$ is that $0 < r_U <1$, where $r_U$ can be taken as close to $1$ as we like. Observe that there is a neighbourhood $\Ucal$ of $0$ in $C^{\infty} (\S)$ such that the return map $F_{\rho}: U \to \Sigma_{\rho}$ is well-defined. The set $\Ucal$ should be understood as a small neighbourhood of $0$, so that any $\rho \in \Ucal$ is small, along with some of its derivatives. Since $F_{\rho}$ is the return map of a Hamiltonian flow, and since $\rho$ is smooth and close to $0$, $F_{\rho}$ is a smooth near-identity symplectic map. Therefore Lemma \ref{lemma_genfun} implies that $F_{\rho}$ is generated by a smooth function $S_{\rho}$ of the form \eqref{eq_genfun1}. Note that the function $S_{\rho}$, by construction, satisfies $S_{\rho}(0,0)=0$, and so it belongs to the space $C^{\infty}_0(D)$ of smooth functions of $D$ that vanish at the origin. It follows that there is a well-defined map
\begin{equation}\label{eq_Phidef}
\Phi : \Ucal \subset C^{\infty} (\S) \to C^{\infty}_0(D), \quad \Phi(\rho) = S_{\rho}. 
\end{equation}
The following is the main result. 

\begin{theorem}\label{theorem_main}
There is an open neighbourhood $\Vcal$ of $0$ in $C^{\infty}_0 (D)$ such that $\Vcal \subset \Phi (\Ucal)$. 
\end{theorem}
The majority of this paper is dedicated to the deduction of Theorem \ref{theorem_main} from Theorem \ref{theorem_nashmoser}.

\section{The Linearised Problem}
\label{sec_linearisation}

Let $\rho \in \Ucal$, and consider the Hamiltonian $H_{\rho}$ defined by \eqref{eq_Hrho}. We first perform an isoenergetic reduction in the energy level $H_{\rho}=\frac{1}{2}$ in order to use $\t$ as time and $-\T$ as energy. Indeed, define $\widetilde F(x,y,\t,\T) = H_{\rho}(x,y,\t,\T)-\frac{1}{2}=e^{-2\rho(q)}\T^2-\frac{1}{2}$, so that $\widetilde F = 0$ on the energy level $H_{\rho}=\frac{1}{2}$. Then $\partial_{\T} \widetilde F = \T + \mathcal O(\rho) \neq 0$ near $\T=1$ and away from the singular horizontal planar motions. Therefore there is a function $K_{\rho}=K_{\rho}(x,y;\t)$ such that $\widetilde F(x,y,\t,-K_{\rho}(x,y;\t)) \equiv 0$, and so 
\begin{equation}\label{eq_Krhodef}
H_{\rho}(x,y,\t,-K_{\rho}(x,y;\t)) \equiv \frac{1}{2}. 
\end{equation}
Direct differentiation of the latter yields
\begin{equation}\label{eq_Krhodef0}
\partial_x K_{\rho} = \frac{\partial_x H_{\rho}}{\partial_{\T} H_{\rho}} = - \frac{\dot y}{\dot \t} = -\frac{dy}{d\t}, \quad \partial_y K_{\rho} = \frac{\partial_y H_{\rho}}{\partial_{\T} H_{\rho}} = \frac{\dot x}{\dot \t} = \frac{dx}{d\t},
\end{equation}
so the function $K_{\rho}=-\T \in C^{\infty}(U \times \Tset)$ defined implicitly by \eqref{eq_Krhodef} is the nonautonomous Hamiltonian, whereas $\t$ is time. Note that \eqref{eq_Krhodef} gives the formula 
\begin{equation}\label{eq_Krhodef1}
K_{\rho}(x,y;\t) = - e^{\rho(q(x,y/\T,\t))}
\end{equation}
for the new Hamiltonian $K_{\rho}$, since the energy level $H_{\rho}=\frac{1}{2}$ is defined by $\T=e^{\rho(q)}$ by \eqref{eq_Hrho}. Observe however that this formula is also an implicit  definition of $K_{\rho}$ since $q$ depends on $\T=-K_{\rho}$. 

The benefit of this construction is that the return map $F_{\rho}: U \to \Sigma_{\rho}$ is simply the time-$2\pi$ map of the Hamiltonian flow of $K_{\rho}$, starting at time $\t=0$. Denote by $\phi^{\t}_{K_{\rho}}=\phi^{\t}_{K_{\rho}}(x_0,y_0;\t_0)$ the Hamiltonian flow of $K_{\rho}$. Then
\begin{equation}\label{eq_returnmap0}
F_{\rho}(x,y) = \phi_{K_{\rho}}^{2\pi}(x,y;0) = (x,y) + \int_0^{2\pi} \Omega \nabla K_{\rho} \left( \phi_{K_{\rho}}^{\t}(x,y;0); \t \right) \, d \t
\end{equation}
where
\begin{equation}
\Omega = \left(
\begin{matrix}
0 & 1 \\
-1 & 0
\end{matrix}
\right)
\end{equation}
is the standard $2 \times 2$ symplectic matrix. In addition we use the following notation. 

\begin{definition}\label{def_gammarho}
We denote by $\g_{\rho}(x,y;\t)$ the $\t$-parametrisation in $q$-coordinates of the $g_{\rho}$-geodesic with ascending node $\nu=(\cos x, \sin x,0)$ and normalised ascending momentum $\mu=(-\sin x \cos i, \cos x \cos i, \sin i)$, with $\cos i = -y / K_{\rho}(x,y;0)$. 
\end{definition}

\begin{lemma}\label{lemma_hamofpert}
Let $\rho \in \Ucal$, $\eta \in C^{\infty}(\S)$, and let $\e>0$ be small, so that $\rho + \e \eta \in \Ucal$. Then
\begin{equation}\label{eq_Frhoepsetaexp}
F_{\rho+ \e \eta} = F_{\rho} \circ \tilde \phi^{\epsilon}_{L_{\rho} \eta} +  \mathcal O (\e^2)
\end{equation}
where $\tilde \phi^{\epsilon}_{L_{\rho} \eta}$ is the time-$\e$ map of the autonomous Hamiltonian flow of $L_{\rho} \eta$ on the section $\Sigma_{\rho}$.The Hamiltonian $L_{\rho} \eta$ is defined by 
\begin{equation}\label{eq_Lrhoeta}
L_{\rho} \eta (x,y) = \int_0^{2\pi} \eta \left( \g_{\rho} (x,y;\t)\right) \, w_{\rho} (x,y;\t) \, d \t
\end{equation}
where $\g_{\rho}$ is the notation of Definition \ref{def_gammarho}, and where
\begin{equation}\label{eq_kbarrhoeta}
w_{\rho}(x,y;\t) = \frac{K_{\rho}\left(\phi^{\t}_{K_{\rho}}(x,y;0);\t \right) }{1 + K_{\rho}\left(\phi^{\t}_{K_{\rho}}(x,y;0);\t\right) \partial_{\T} \tilde\rho\left(\phi^{\t}_{K_{\rho}}(x,y;0),\t,-K_{\rho}\left(\phi^{\t}_{K_{\rho}}(x,y;0);\t\right)\right)}
\end{equation}
with the notation $\tilde\rho$ meaning
\begin{equation}\label{eq_rhotildenotation}
\tilde\rho(x,y,\t,\T) = \rho (q(x,y/\T,\t))
\end{equation}
where $q=q(x,\cos i,\t)$ is defined by \eqref{eq_pqdelaunay}. 
\end{lemma}

\begin{proof}
The first part of the proof is the standard fact that the Hamiltonian of the perturbation of the return map is the integral of the Hamiltonian of the perturbation of the flow along orbits of the unperturbed flow; for completeness we include the details. Write
\begin{equation}
K_{\rho+\e\eta} = K_{\rho} + \e \bar K + \Ocal (\e^2), \quad \bar K = \left. \frac{d}{d \e} \right|_{\e=0} K_{\rho+\e\eta}
\end{equation}
and denote by
\begin{equation}
X_{\rho} = \Omega \nabla K_{\rho}, \quad \bar X = \Omega \nabla \bar K
\end{equation}
the Hamiltonian vector fields. We have
\begin{equation}\label{eq_Frhoepsetaexp1}
F_{\rho+\e \eta}(x,y) = \phi_{K_{\rho+\e \eta}}^{2\pi}(x,y;0) = F_{\rho}(x,y) + \e \xi(2 \pi) + \mathcal O (\e^2)
\end{equation}
where
\begin{equation}
\xi(\t) = \left. \frac{d}{d \e} \right|_{\e=0} \phi_{K_{\rho+\e \eta}}^{\t}(x,y;0)
\end{equation}
is the first variation of the flow. Therefore, differentiating the integral equation for $\phi_{K_{\rho+\e \eta}}^{2\pi}(x,y;0)$ (obtained upon substituting $\rho + \e \eta$ for $\rho$ and $\t$ for $2\pi$ in \eqref{eq_returnmap0}) we obtain
\begin{equation}
\xi(\t) = \int_0^{\t} \left[ DX_{\rho} \left( \phi_{K_{\rho}}^{\vartheta}(x,y;0); \vartheta \right) \xi(\vartheta) + \bar X \left( \phi_{K_{\rho}}^{\vartheta}(x,y;0); \vartheta \right) \right] \, d \vartheta. 
\end{equation}
Therefore $\xi$ is the solution of the nonhomogeneous linear initial value problem
\begin{equation}
\dot \xi (\t) = DX_{\rho} \left( \phi_{K_{\rho}}^{\t}(x,y;0); \t \right) \xi(\t) + \bar X \left( \phi_{K_{\rho}}^{\t}(x,y;0); \t \right), \quad \xi(0)=0.
\end{equation}
By the variation of constants formula the solution is
\begin{align}
\xi(2\pi) ={}&   D \phi^{2\pi}_{K_{\rho}}(x,y;0)  \int_0^{2\pi}  D \phi_{K_{\rho}}^{\vartheta} (x,y;0)^{-1} \, \bar X \left( \phi_{K_{\rho}}^{\vartheta}(x,y;0); \vartheta \right) \, d \vartheta \\
={}& D F_{\rho}(x,y) \Omega \nabla L(x,y)
\end{align}
where
\begin{equation}
L(x,y) = \int_0^{2\pi} \bar K \left( \phi_{K_{\rho}}^{\vartheta} (x,y;0); \vartheta \right) \, d \vartheta. 
\end{equation}
Expanding the formula \eqref{eq_Frhoepsetaexp} in powers of $\e$ and comparing it with \eqref{eq_Frhoepsetaexp1}, we see that it is true with $L_{\rho} \eta=L$ defined by \eqref{eq_Lrhoeta} as long as $\bar K \left( \phi_{K_{\rho}}^{\t} (x,y;0); \t \right)=\eta \left( \g_{\rho} (x,y;\t)\right) \, w_{\rho} (x,y;\t)$. 

It remains only to compute the Hamiltonian $\bar K$. By \eqref{eq_Hrho} and \eqref{eq_Krhodef}, $K_{\rho+\e\eta}$ is defined implicitly by the equation
\begin{align}
1 ={}& \exp\left[-2 \left( \tilde\rho \left(x,y,\t,-K_{\rho+\e\eta} \right) + \e \tilde\eta \left(x,y,\t,-K_{\rho+\e\eta} \right) \right)\right] K_{\rho+\e\eta}^2 \\
={}& \exp\left[-2 \left( \tilde\rho \left(x,y,\t,-K_{\rho} \right) + \e \left(\tilde\eta \left(x,y,\t,-K_{\rho} \right) - \bar K \partial_{\Theta} \tilde \rho\left(x,y,\t,-K_{\rho} \right) \right) \right)\right] \\
& \quad \times \left( K_{\rho} + \e \bar K \right)^2 + \Ocal (\e^2) \\
={}& e^{-2\tilde \rho} K_{\rho}^2 + \e 2 e^{-2 \tilde\rho} K_{\rho} \left[ \bar K + K_{\rho} \left( \bar K \partial_{\T} \tilde\rho  - \tilde\eta\right)\right] + \Ocal (\e^2),
\end{align}
where in the last formula the first term does not depend on $\e$. Obviously the term of order $\e$ must vanish identically, from which we obtain the formulas \eqref{eq_Lrhoeta} and \eqref{eq_kbarrhoeta}. 
\end{proof}

\begin{lemma}\label{lemma_Phideriv}
The derivative of the map $\Phi$, defined by \eqref{eq_Phidef}, at $\rho \in \Ucal$ in the direction $\eta \in C^{\infty}(\S)$ is
\begin{equation}\label{eq_Phiderivative}
D \Phi(\rho)\eta = S', \quad S'(x,\bar y) = L_{\rho}\eta \circ \Upsilon_{F_{\rho}}(x,\bar y) - L_{\rho}\eta \circ \Upsilon_{F_{\rho}} (0,0)
\end{equation}
where $L_{\rho} \eta$ is defined by \eqref{eq_Lrhoeta}, and $\Upsilon_{F_{\rho}}$ is defined in Lemma \ref{lemma_genfun}. 
\end{lemma}

\begin{proof}
For all sufficiently small $\e$ we have $\rho + \e \eta \in \Ucal$ since $\Ucal \subset C^{\infty}(\S)$ is open. Therefore $S_{\rho+\e \eta} = \Phi(\rho + \e \eta)$ is well-defined for all sufficiently small $\e$. By Definition \ref{def_derivative}, the derivative of $\Phi$ at $\rho$ in the direction $\eta$ is
\begin{equation}
D \Phi(\rho)\eta = \left. \frac{d}{d\e} \right|_{\e=0} S_{\rho+\e \eta} \eqqcolon S'. 
\end{equation}
It remains to prove the second equation of \eqref{eq_Phiderivative}. Fix a point $(x, \bar y)$ in mixed coordinates, and let $(\bar x_{\e}, y_{\e})$ be the remaining variables to be determined by the generating function $S_{\rho+\e \eta}$. Let 
\begin{equation}
\bar x' = \left. \frac{d}{d\e} \right|_{\e=0} \bar x_{\e}, \quad  y' = \left. \frac{d}{d\e} \right|_{\e=0}  y_{\e}. 
\end{equation}
Substituting these terms into \eqref{eq_genfun0}, expanding in powers of $\e$, and equating the terms of order $\e$, we find that 
\begin{equation}
\bar x' = \frac{\partial S'}{\partial \bar y}, \quad  y' = \frac{\partial S'}{\partial x}. 
\end{equation}

For compactness of notation write $L=L_{\rho} \eta$, where $L_{\rho} \eta$ is defined by \eqref{eq_Lrhoeta}. By Lemma \ref{lemma_hamofpert} we have 
\begin{align}
(\bar x_{\e}, \bar y) ={}& F_{\rho+\e\eta}(x,y_{\e}) = F_{\rho} \circ \phi_L^{\e} (x,y_{\e}) + \mathcal O(\e^2) \\
={}& F_{\rho}(x,y) + \e \left[ D F_{\rho}(x,y) \left( \begin{matrix} 0 \\ y'\end{matrix}\right)+ D F_{\rho}(x,y) X_L (x,y)\right] + \mathcal O(\e^2) \label{eq_genfunepsilonterms}
\end{align}
where $X_L$ is the Hamiltonian vector field of $L$. Write
\begin{equation}
D F_{\rho}(x,y) = \left(
\begin{matrix}
a & b \\
c & d
\end{matrix}
\right). 
\end{equation}
Since $F_{\rho}$ is symplectic, $ad-bc=1$. Since it is close to the identity, $d \approx 1$. Equating the terms of order $\e$ in \eqref{eq_genfunepsilonterms} yields
\begin{equation}
\left(
\begin{matrix}
\bar x' \\
0
\end{matrix}
\right) = \left(
\begin{matrix}
b y' + a \partial_y L - b \partial_x L \\
d y' + c \partial_y L - d \partial_x L
\end{matrix}
\right). 
\end{equation}
The solution of this system of linear equations is
\begin{equation}\label{eq_genfuntermseps}
\bar x' = \frac{1}{d} \partial_y L, \quad y' = \partial_x L - \frac{c}{d} \partial_y L. 
\end{equation}
If we can show that the derivatives of the function $S'$ defined by \eqref{eq_Phiderivative} give \eqref{eq_genfuntermseps} then the proof is complete. Indeed, this would imply that $S'$ is the derivative up to an additive constant; since the additive constant is determined by the condition that $S'(0,0)=0$, it must equal $D \Phi(\rho)\eta$ precisely. 

By \eqref{eq_upsilonFderivs} the derivatives of $\upsilon_F$ are
\begin{equation}
\partial_1 \upsilon_{F_{\rho}} = -\frac{c}{d}, \quad \partial_2 \upsilon_{F_{\rho}} = \frac{1}{d}. 
\end{equation}
Therefore
\begin{equation}
\partial_x \left( L (x, \upsilon_{F_{\rho}}(x,\bar y))\right) = \partial_x L + \partial_y L \, \partial_x \upsilon_{F_{\rho}} = \partial_x L - \frac{c}{d} \partial_y L = y'
\end{equation}
and 
\begin{equation}
\new{\partial_{\bar y}} \left( L (x, \upsilon_{F_{\rho}}(x,\bar y))\right) = \partial_y L \, \partial_{\bar y} \upsilon_{F_{\rho}} = \frac{1}{d} \partial_y L = \bar x'
\end{equation}
which completes the proof of the lemma. 
\end{proof}

\begin{remark}
The main challenges of the proof of Theorem \ref{theorem_main} are to invert the linearisation $D\Phi$ of the map $\Phi$, and to obtain tame estimates. Due to Lemma \ref{lemma_Phideriv}, inversion of $D\Phi$ is equivalent to the inversion of $L_{\rho}$. Note that the inversion of $L_{\rho}$ must be performed for all $\rho \in \Ucal$, as this is the requirement of the Nash-Moser Theorem (see Theorem \ref{theorem_nashmoser}). In fact, had we only to invert $L_{\rho}$ at $\rho=0$, we would already be finished. Indeed, observe that when $\rho=0$, $K_0 \equiv -1$ by \eqref{eq_Hrho} and \eqref{eq_Krhodef}, since $\T>0$. It follows that the function $w_{\rho}$, defined by \eqref{eq_kbarrhoeta}, is equal to \new{$-1$} when $\rho=0$. In addition, the curves $\g_0(x,y;\t)$ are simply arclength parametrisations of the great circles of $\S$, and so $L_0 \eta(x,y)$ is simply the (negative) integral of $\eta$ over the great circle determined by $(x,y)$. This integral operator is called the \emph{Funk transform}, and has been studied in the context of the construction of Zoll metrics (where sometimes it is called the Radon transform, due to its resemblance of its planar analogue) \cite{guillemin1976radon}. The Radon transform annihilates odd functions, and is invertible on the space of even functions. This poses no threat to our proof, as we seek only to control the return map in a disc, but it appears to be an obstacle to the control of the return map in an annulus. In any case, it is an indication of the extent to which the problem is underdetermined: $\Phi$ is not close to being injective. 
\end{remark}

\section{Construction of a Right Inverse of $D\Phi$}

In order to apply the Nash-Moser Theorem (Theorem \ref{theorem_nashmoser}) to the map $\Phi$, we must find a right inverse of the linearisation $D \Phi: \Ucal \times C^{\infty}(\S) \to C^{\infty}_0(D)$ computed in Lemma \ref{lemma_Phideriv}. That is, to use the notation of Hamilton, we must find a smooth tame map $V\Phi:\Ucal\times C^{\infty}_0(D)\to C^{\infty}(\S)$ such that \new{$D \Phi (\rho) V \Phi (\rho) S =S$ for all $S \in C_0^{\infty}(D)$}. 

\begin{theorem}\label{theorem_rightinverse}
If $\Ucal$ is a sufficiently small neighbourhood of 0 in $C^{\infty}(\S)$, there exists a map \new{$V\Phi:\Ucal\times C^{\infty}_0(D)\to C^{\infty}(\S)$ such that $D\Phi(\rho)V\Phi(\rho)S=S$ for all $\rho \in \Ucal$ and $S \in C_0^{\infty}(D)$.} 
\end{theorem}

\new{In the rest of this section we construct the map $V\Phi$; it is given explicitly by \eqref{eq_VPhidef}. The proof of Theorem \ref{theorem_rightinverse} is completed in Section \ref{sec_rightinverse} (see Lemma \ref{lemma_rightinverse}), and in Theorem \ref{theorem_tame2} it is shown that $V\Phi$ is smooth tame.} Several intermediate results are stated in this section and proved elsewhere. 

\subsection{Bump Functions}

In the rest of this paper we will repeatedly use three bump functions, and important properties of their definition. For this reason, they are stated here for reference. 

\begin{enumerate}
\renewcommand{\labelenumi}{[B\arabic{enumi}]}
\item \label{bump_psi0}
Fix a disc $D'$ centred at the origin in $\R^2$ such that $D \Subset D' \Subset U$. Choose a function $\psi_0 \in C^{\infty}(\R^2)$ such that: $0 \leq \psi_0 \leq 1$; $\psi_0 \equiv 1$ in a neighbourhood of $D$; and $\operatorname{supp} \psi_0 \Subset \operatorname{int} D'$. 
\item\label{bump_psi1}
We choose a function $\psi_1 \in C^{\infty}(\Tset^2)$ as follows: $0\leq\psi_1 \leq 1$; $\psi_1 \equiv 0$ on a neighbourhood of $D$; $\psi_1 \equiv 1$ on $\Tset^2 \setminus D'$; and $\psi_0+\psi_1>0$. Although $\psi_0$ is defined initially on $\R^2$, it can be considered as a function of $\Tset^2$ as it vanishes outside a neighbourhood of the origin. 
\item\label{bump_chi}
We choose a function $\chi \in C^{\infty}(\S)$ such that: $0\leq\chi (q)\leq 1$; $\chi \equiv 0$ in a small neighbourhood of
\begin{equation}\label{eq_badset}
\frak B = \left\{ q\left( x, -\frac{y}{K_{\rho} (x,y;0)},0\right): (x,y) \in U\right\}
\end{equation}
with $q(x,\cos i,\t)$ defined by \eqref{eq_pqdelaunay}; and $\chi$ is identically equal to $1$ outside a slightly larger neighbourhood. In particular, we assume that $\chi(q)+\chi(-q)\geq1$ for all $q \in \S$. \new{We note that $\frak B$, and therefore $\chi$, does not depend on $\rho$. Indeed by \eqref{eq_pqdelaunay} we have $q(x,\cos i,0)=\nu(x)=(\cos x,\sin x,0)$ for every inclination $i$, so $\frak B = \{ \nu(x) : (x,y) \in U\}$.} 
\end{enumerate}

\subsection{Reduction to Inversion of $L_{\rho}\eta$}\label{sec_reduction}

In what follows we simply write $\Upsilon_{\rho}$ instead of $\Upsilon_{F_{\rho}}$ for convenience. First of all, notice that the subtraction of the constant term $L_{\rho}\eta \circ \Upsilon_{{\rho}} (0,0)$ in \eqref{eq_Phiderivative} is only a convention to guarantee that $D\Phi(\rho)\eta \in C_0^{\infty}(D)$, and it has no bearing whatsoever on the construction of the right inverse. Therefore we need to find a right inverse of $L_{\rho}\eta \circ \Upsilon_{\rho}$. The main challenge is to invert $L_{\rho} \eta$, but first we need to remove $\Upsilon_{\rho}$. This is done as follows. Since the right inverse is allowed to depend on the function $\rho$, we already know the function $\Upsilon_{\rho}$ on $U \supset D$, so for $S \in C_0^{\infty}(D)$, we could simply define $W=S \circ \Upsilon_{\rho}^{-1}$. However we require that this function be defined on $D$. Since $S$ itself is only defined on $D$, and since $\Upsilon_{\rho}^{-1}$ deforms $D$, we thus need to extend $S$ to a slightly larger set. Recall the disc $D'$ defined by [B\ref{bump_psi0}] with $D \subset D' \subset U$. As in the proof of Theorem 1.3.6 in § II of \cite{hamilton1982inverse}, we can find a continuous linear extension operator $\E: C_0^{\infty}(D) \to C_0^{\infty}(D')$ such that $\E S (x,\bar y) = S (x,\bar y)$ for all $(x,\bar y) \in D$ that satisfies the tame estimates
\begin{equation}
\left\| \E S\right\|_n \leq C_{\E}(n) \left\| S\right\|_n
\end{equation}
for all $n \in \Nset$, where the seminorm on the left-hand side of the inequality is over the larger disc $D'$. Since in the end we need the function to be defined on all of $\S$, we use the function $\psi_0$ defined by [B\ref{bump_psi0}]. We thus define 
\begin{equation}\label{eq_Wrho}
W_{\rho} : C_0^{\infty}(D) \to C_0^{\infty}(D'), \quad W_{\rho}S = \psi_0 \cdot \left(\E S\right) \circ \Upsilon_{\rho}^{-1}. 
\end{equation}
In this way, the problem of right-inversion of $D \Phi$ is reduced to the right-inversion of $L_{\rho}\eta$. 

\subsection{The Adjoint of $L_{\rho}$}

Observe that the problem $L_{\rho} \eta = V$ is heavily underdetermined, in the sense that there are many solutions. The usual trick when trying to solve inversion problems of this type is to find the adjoint $\adj$, and study the so-called \emph{normal operator} $L_{\rho} \adj$. Indeed, if we can prove that $L_{\rho} \adj$ is invertible then $\eta=L_{\rho}^* (L_{\rho} L_{\rho}^*)^{-1} V$ is a solution of $L_{\rho} \eta = V$. Denote by $C_c^{\infty}(U)$ the set of smooth functions $u:U \to \R$ such that $\operatorname{supp} u \Subset U$. 

\begin{definition}\label{def_adjoint}
Define the operator $L_{\rho}^*$ on the space $C_c^{\infty}(U)$ as follows: if $u \in C_c^{\infty}(U)$ then $L_{\rho}^* u : \S \to \R$ is the function defined by 
\begin{equation}\label{eq_adjoint}
L_{\rho}^* u (q) = -  \int_{|p|_{g_{\rho}}=1} u(\beta_{\rho}(p,q)) \, dp
\end{equation}
where $\beta_{\rho}(p,q)$ is defined as follows. If $(p,q) \in T^* \S$ such that $|p|_{g_{\rho}}=1$ and $p$ is not tangent to the equator then $(p,q)$ can be described by the coordinates $(x,y,\t,\T)$. If in addition $(p,q)$ is sufficiently far from being tangent to the equator then we can write $\T=-K_{\rho}(x,y;\t)$ where $K_{\rho}$ is defined by \eqref{eq_Krhodef}. Then $\beta_{\rho}(p,q)=\phi_{K_{\rho}}^{-\t}(x,y;\t)$. The integrand of \eqref{eq_adjoint} is understood to be zero whenever $\beta_{\rho}(p,q) \notin U$. 
\end{definition}

It is not immediately clear from Definition \ref{def_adjoint} that $\adj$ is truly the adjoint of $L_{\rho}$, or even that it is well-defined. That is the content of the next lemma. Recall that the \emph{volume form} associated with a Riemannian metric $g$ in local coordinates $Q=(Q_1,Q_2)$ is $\dvol_g=\sqrt{ \det g_{ij}} \, dQ_1 \wedge dQ_2$. We use the notation $\dvol_{\rho}$ for the volume form of the Riemannian metric $g_{\rho}$. Note that $\dvol_{\rho}=e^{2\rho} \dvol_0$. 

\begin{lemma}\label{lemma_adjoint}
The operator $\adj$ constructed in Definition \ref{def_adjoint} has the following properties. 
\begin{enumerate}
\item
$\adj$ is well-defined on $C_c^{\infty}(U)$. 
\item
It is the adjoint of $L_{\rho}$ in the sense that
\begin{equation}\label{eq_adjeq}
\int_U L_{\rho} \eta (x,y) \, u(x,y) \, dx \, dy =  \int_{\S} \eta \, \adj u \, \dvol_{\rho}
\end{equation}
for all $\eta \in C^{\infty} (\S)$ and $u \in C_c^{\infty}(U)$. 
\item
For all $u \in C_c^{\infty}(U)$, the function $\adj u : \S \to \R$ is smooth, except on the set $\frak B$ defined by \eqref{eq_badset}, where it is discontinuous.
\end{enumerate}
\end{lemma}

\begin{proof}
The potential problem with the definition of $\adj$ is that for $u \in C^{\infty}_c(U)$, the function $\adj u$ must be defined for all \new{$q \in \S$}, and then the integral in \eqref{eq_adjoint} is over all directions $p \in T_q^* \S$. Therefore the integrand $u(\beta_{\rho}(p,q))$ must be calculated at points $(p,q)$ where $q$ lies on the equator and $p$ is tangent to the equator. At such points the $(x,y)$ coordinates are singular, and so the function $\beta_{\rho}$ is not well-defined. In addition, the isoenergetic reduction carried out in Section \ref{sec_linearisation}, which is also necessary for the definition of $\beta_{\rho}$, fails in a neighbourhood of those horizontal motions. We claim, however, that the facts that $u \in C_c^{\infty}(U)$, $U \Subset \Sigma_{\rho}$ has radius less than 1, and $\Ucal$ is a sufficiently small neighbourhood of $0$ in $C^{\infty} (\S)$ guarantee the well-definedness of $\adj$. 

Indeed, denote by $\Gamma_{\rho}$ an open region of the $g_{\rho}$-unit cotangent bundle of $\S$ where the coordinates $(x,y,\t,\T)$ are well-defined, and where the isoenergetic reduction makes sense. In addition, we assume that $\Gamma_{\rho}$ depends on $\rho$ only in choosing the norm of the covectors, and not their direction; that is, there is a set $\Gamma \subset T^* \S$, independent of $g_{\rho}$ such that $\Gamma_{\rho} = \Gamma \cap S_{\rho}T^* \S$, where $S_{\rho}T^* \S$ is the $g_{\rho}$-unit cotangent bundle. \new{Since $r_U<1$, every great circle determined by a point $(x,y) \in \overline U$ satisfies $|y| \leq r_U <1$, so its inclination is bounded away from $0$, and none of its covectors is horizontal at the equator. We may therefore fix an open set $\Gamma \subset T^* \S$ that is bounded away from horizontal equatorial covectors, and that contains all covectors $(p,q)$ with $\frac{1}{2} \leq |p| \leq 2$ tangent to these great circles. We then choose the neighbourhood $\Ucal$ of $0$ in $C^{\infty}(\S)$ so that} for any $(x,y) \in U$ and $\rho \in \Ucal$ the point of $S_{\rho}T^* \S$ corresponding to $\phi_{K_{\rho}}^{\t}(x,y;0)$ belongs to $\Gamma_{\rho}$ for all $\t \in [0,2\pi]$. Since $u$ is compactly supported inside $U$, we can smoothly extend the integrand of \eqref{eq_adjoint} to all of $S_{\rho}T^* \S$, so the operator $\adj$ is indeed well-defined on $C_c^{\infty}(U)$, and $\adj u : \S \to \R$ for all $u \in C_c^{\infty}(U)$. 

We must establish the adjoint condition \eqref{eq_adjeq}. We parametrise the cotangent spaces. Fix a point $q \in \S$, and denote by $Q=(Q_1,Q_2)$ coordinates on $\S$ near $q$. Then in a neighbourhood of $q$, $p(\f)= \cos \f \, d Q_1 +  \sin \f \, dQ_2$ is a parametrisation of $S_{\rho} T^* \S$. Moreover $| \frac{dp}{d\f} |_{g_{\rho}} = 1$, so the length of the curve $\{ |p|_{g_{\rho}}=1\}$ at a given $q \in \S$ is $2\pi$, and $dp=d\f$. It follows from \eqref{eq_adjoint} that
\begin{equation}
\adj u(q) = - \int_0^{2\pi}  \tilde u (p(\f),q) \, d \f, \quad \tilde u(p,q) = u(\beta_{\rho}(p,q)). 
\end{equation} 
Note in addition that $\mu_{\rho} = \dvol_{\rho} \, d\f$ is the Liouville measure on $S_{\rho} T^* \S$. Therefore the integral on the right-hand side of \eqref{eq_adjeq} is 
\begin{equation}\label{eq_adjlemmarhs}
\int_{\S} \eta \, \adj u \, \dvol_{\rho} = - \int_{S_{\rho} T^* \S} \eta \,  \tilde u \, d \mu_{\rho}. 
\end{equation}
In order to rewrite the left-hand side of \eqref{eq_adjeq} we must write the $d \mu_{\rho}$ in $(x,y,\t)$ coordinates in $\Gamma_{\rho}$. 

We claim that
\begin{equation}\label{eq_adjlemmaclaim}
d \mu_{\rho} = -\tilde w_{\rho}(x,y;\t) \,  dx \, dy \, d \t, \quad \tilde w_{\rho}(x,y;\t) = \frac{K_{\rho} (x,y;\t)}{1 + K_{\rho}(x,y;\t) \, \partial_{\T } \tilde \rho (x,y,\t,-K_{\rho}(x,y;\t))}
\end{equation}
where $\tilde \rho$ is defined by \eqref{eq_rhotildenotation}. Indeed, denote by $\lambda_1$ the restriction of the Liouville $1$-form $p \, dq$ to $S_{\rho} T^* \S$. Note that $\lambda_1=\cos \f \, dQ_1 + \sin \f \, dQ_2$ in the $(Q,\f)$ coordinates. It follows that 
\begin{equation}
d \lambda_1 = - \sin \f \, d \f \wedge dQ_1 + \cos \f \, d \f \wedge dQ_2. 
\end{equation}
Note that $\dvol_{\rho}=dQ_1 \wedge dQ_2$. Thus
\begin{equation}\label{eq_lambdawedgedlambda1}
\lambda_1 \wedge d \lambda_1 = dQ_1 \wedge d \f \wedge dQ_2 = - \dvol_{\rho} \wedge d \f. 
\end{equation}
On the other hand, in the $(x,y,\t)$ coordinates Lemma \ref{lemma_delaunay} and equation \eqref{eq_Krhodef} imply that $\lambda_1 = y \, dx - K_{\rho} (x,y;\t) \, d \t$. Therefore
\begin{equation}
d \lambda_1 = dy \wedge dx - \partial_x K_{\rho} \, dx \wedge d\t - \partial_y K_{\rho} \, dy \wedge d\t
\end{equation}
and so
\begin{equation}\label{eq_lambdawedgedlambda2}
\lambda_1 \wedge d \lambda_1 = \left( K_{\rho} - y \, \partial_y K_{\rho} \right) \, dx \wedge dy \wedge d\t. 
\end{equation}
Equations \eqref{eq_lambdawedgedlambda1} and \eqref{eq_lambdawedgedlambda2} together thus imply that
\begin{equation}
d \mu_{\rho} = - \left( K_{\rho} - y \, \partial_y K_{\rho} \right) \, dx \, dy \, d\t. 
\end{equation}
If we can prove that 
\begin{equation}\label{eq_adjlemmaclaim1}
 K_{\rho} - y \, \partial_y K_{\rho} =\frac{K_{\rho} }{1 + K_{\rho} \, \partial_{\T } \tilde \rho}
\end{equation}
then \eqref{eq_adjlemmaclaim} is true. Differentiating \eqref{eq_rhotildenotation} with respect to $y$ and $\T$, we obtain
\begin{equation}
y \, \partial_y \tilde \rho + \T \, \partial_{\T} \tilde \rho = 0. 
\end{equation}
Differentiating \eqref{eq_Krhodef1} with respect to $y$, we find that
\begin{equation}
\partial_y K_{\rho} (1+K_{\rho} \, \partial_{\T} \tilde\rho) = K_{\rho} \, \partial_y \tilde\rho. 
\end{equation}
The last two equations together imply that
\begin{equation}
y \, \partial_y K_{\rho} (1+K_{\rho} \, \partial_{\T} \tilde\rho) = K_{\rho} \,y \,  \partial_y \tilde\rho = -K_{\rho} \, \T \, \partial_{\T} \tilde\rho = K_{\rho}^2 \,  \partial_{\T} \tilde\rho. 
\end{equation}
Equation \eqref{eq_adjlemmaclaim1} follows, which in turn implies that the claim \eqref{eq_adjlemmaclaim} is indeed true. 

Now, define $\widetilde U_{\t} = \phi^{\t}_{K_{\rho}}(U; 0)$. We relabel our coordinates $(x,y, \t)$ as $(\tilde x, \tilde y, \t)$. Write $p=\tilde p(\tilde x, \tilde y, \t)$, $q=\tilde q(\tilde x, \tilde y, \t)$. Note that the function $w_{\rho}(x,y;\t)$ defined by \eqref{eq_kbarrhoeta} satisfies
\begin{equation}
w_{\rho}(x,y;\t) = \tilde w_{\rho}\left(\phi^{\t}_{K_{\rho}} (x,y;0);\t \right)
\end{equation}
where $\tilde w_{\rho}$ is given by \eqref{eq_adjlemmaclaim}. Consider the change of variables $(\tilde x, \tilde y)=\phi^{\t}_{K_{\rho}} (x,y;0)$: it satisfies $d \tilde x \, d \tilde y=dx \, dy$ by symplecticity, and moreover
\begin{equation}
\tilde u ( \tilde p, \tilde q) = u(\beta_{\rho}(\tilde p, \tilde q)) = u \left( \phi_{K_{\rho}}^{-\t} \left( \tilde x, \tilde y; \t \right) \right) = u(x,y). 
\end{equation}
These considerations, together with Fubini's theorem and \eqref{eq_adjlemmaclaim} imply that
\begin{align}
- \int_{S_{\rho} T^* \S} \eta \,  \tilde u \, d \mu_{\rho} ={}& \int_0^{2\pi} \int_{\widetilde U_{\t}} \eta (\tilde q) \, \tilde u(\tilde p, \tilde q) \, \tilde w_{\rho} (\tilde x, \tilde y;\t) \, d \tilde x \, d \tilde y \, d \t \\
={}& \int_0^{2\pi} \int_U \eta \left( \g_{\rho}(x,y;\t) \right) \, u(x,y) \, w_{\rho}(x,y;\t) \, dx \, dy \, d\t \\
={}& \int_U L_{\rho} \eta (x,y) \, u(x,y) \, dx \, dy
\end{align}
which, when combined with \eqref{eq_adjlemmarhs}, yields \eqref{eq_adjeq}. 

As for smoothness, problems can arise through the expression $\beta_{\rho}(p,q)$. Indeed, recall that $\beta_{\rho}(p,q)$ is defined as follows: if $(p,q) \in \Gamma_{\rho}$ then it is described by coordinates $(x,y,\t)$. If $\phi^{-\t}_{K_{\rho}}(x,y;\t)$ is not defined or does not belong to $U$ then the integrand of \eqref{eq_adjoint} is understood to be zero, and so $\beta_{\rho}$ is smooth at these points. If $\phi^{-\t}_{K_{\rho}}(x,y;\t) \in U$ then there are two cases. If $\t \in (0,2\pi)$ then the map $(x,y,\t) \mapsto \phi^{-\t}_{K_{\rho}}(x,y;\t)$ is smooth. However if $\t = 0 \mod 2 \pi$ then $(x,y,\t) \mapsto \phi^{-\t}_{K_{\rho}}(x,y;\t)$ is generally discontinuous, for the following reason. If $\rho=0$ then all orbits are periodic, so the arcs $\{ \phi^{-\t}_{K_{0}}(x,y;\t): \t \in \Tset \}$ are loops, for fixed $(x,y)$. However this is generally not true when $\rho \neq 0$, in the sense that $\phi^{-2\pi}_{K_{\rho}}(x,y;2 \pi) \neq (x,y)$. Therefore $\beta_{\rho}$ is discontinuous precisely at the points $(p,q)$ belonging to the section $\Sigma_{\rho}$, defined by \eqref{eq_sigmarho}. Since the integral in \eqref{eq_adjoint} is over all $p$ with $|p|_{g_{\rho}}=1$, it follows that $\adj u$ is discontinuous at the points $q \in S$ lying on the equator, in the projection onto $\S$ of the set $U \subset \Sigma_{\rho}$, which is exactly the set $\frak B$ defined by \eqref{eq_badset}. 
\end{proof}

\subsection{The Normal Operator $\N_{\rho}$}\label{sec_normalop}

Lemma \ref{lemma_adjoint} tells us that $\adj u$ fails to be smooth at the Poincaré section $\Sigma_{\rho}$, which poses a problem for the plan to invert $L_{\rho} \adj$. To overcome this problem we define the \emph{normal operator} as follows. Recall the definition of the bump function $\psi_0$ from [B\ref{bump_psi0}], and the bump function $\chi$ from [B\ref{bump_chi}]. \new{Recall from [B\ref{bump_chi}] that $0\leq\chi (q)\leq 1$ for all $q \in \S$.} Then the normal operator $\N_{\rho}$ is defined by 
\begin{equation}\label{eq_normalop}
\N_{\rho}: C^{\infty}(U) \to C^{\infty}(U), \quad \N_{\rho}(u) = \psi_0 \cdot L_{\rho} \left(\chi \cdot \left(\adj (\psi_0 \cdot u)\right) \right). 
\end{equation}
We note that the existence of an inverse of $\N_{\rho}$ implies the existence of a right inverse of $L_{\rho}$ on the disc $D$. Indeed, suppose $\N_{\rho}^{-1}$ exists. For any $u \in C^{\infty}(U)$ we let $\eta_u = \chi \cdot \adj \psi_0 \cdot \N_{\rho}^{-1} u$. Then for any $(x,y) \in D$, since $\psi_0 \equiv 1$ in a neighbourhood of $D$, we have
\begin{equation}
L_{\rho} \eta_u (x,y) = \left( \psi_0 \cdot L_{\rho} \eta_u \right) (x,y) = \left( \psi_0 \cdot L_{\rho} \chi \cdot \adj \psi_0 \right) \N_{\rho}^{-1} u (x,y) = \N_{\rho} \N_{\rho}^{-1} u (x,y) = u(x,y). 
\end{equation}
We thus focus on inverting the normal operator $\N_{\rho}$. 

\begin{theorem}\label{theorem_normalop}
The normal operator $\N_{\rho}$ satisfies the following. 
\begin{enumerate}
\item
$\N_{\rho}$ is an integral operator of the form
\begin{equation}\label{eq_normalopint}
\N_{\rho} u(x,y) = \int_U u(x',y') \, k_{\rho} (x,y,x',y') \, d x' \, dy'
\end{equation}
for $u \in C^{\infty}(U)$ where the kernel $k_{\rho}$ is defined by 
\begin{equation}\label{eq_normalkernel}
k_{\rho}(x,y,x',y') = \psi_0(x,y) \, \psi_0(x',y') \sum_{q \in \sigma_{\rho}(x,y,x',y')} \frac{\chi(q)}{| \sin \f_{\rho} (q;x,y,x',y') |}
\end{equation}
with
\begin{equation}\label{eq_sigmaset}
\sigma_{\rho}(x,y,x',y') = \g_{\rho} (x,y;[0,2\pi)) \cap \g_{\rho} (x',y';[0,2\pi))
\end{equation}
being the set of crossings of the $g_{\rho}$-geodesic segments $\g_{\rho} (x,y;[0,2\pi))$ and $\g_{\rho} (x',y';[0,2\pi))$, and $\f_{\rho} (q;x,y,x',y')$ being the angle from $\g_{\rho} (x,y;[0,2\pi))$ to $\g_{\rho} (x',y';[0,2\pi))$ at $q \in \sigma(x,y,x',y')$ in a counter-clockwise direction. Moreover, the integral \eqref{eq_normalopint} converges absolutely. 
\item
The kernel $k_{\rho}$ defined by \eqref{eq_normalkernel} is well-defined and smooth, except at $(x,y)=(x',y')$ where it is singular. 
\item
The kernel $k_{\rho}$ is uniformly integrable, in the sense that $k_{\rho} \geq 0$ and 
\begin{equation}\label{eq_kernelintegrable}
\sup_{(x,y)\in U} \int_U k_{\rho} (x,y,x',y') \, dx' \, dy' \leq 2 \pi \sup_{(x,y) \in U} \tau_{\rho} (x,y) \left( \sup_{(x,y) \in U} \psi_0(x,y)\right)^2
\end{equation}
where $\tau_{\rho}(x,y)$ is the return time of the flow of the Hamiltonian $H_{\rho}$ defined by \eqref{eq_Hrho} to the section $\Sigma_{\rho}$. 
\item\label{item_normaltheorem4}
$k_{\rho}$ is symmetric, in the sense that $k_{\rho}(x,y,x',y')=k_{\rho}(x',y',x,y)$. 
\end{enumerate}
\end{theorem}

Before tackling the proof of Theorem \ref{theorem_normalop} we first state and prove two lemmas. The following lemma allows us to rewrite the operator $L_{\rho}$ using the $g_{\rho}$-arclength parametrisation of geodesics.

\begin{lemma}\label{lemma_normalop1}
We have
\begin{equation}
L_{\rho} \eta (x,y) = - \int_0^{\tau_{\rho}(x,y)} \eta \left( \tilde \g_{\rho} (x,y;\xi) \right) \, d \xi
\end{equation}
where $\tau_{\rho}(x,y)$ is the return time of the Hamiltonian flow of $H_{\rho}$ to $\Sigma_{\rho}$, and $\tilde \g_{\rho} (x,y;\xi)$ is the $g_{\rho}$-arclength parametrisation of the geodesic $\g_{\rho} (x,y;\t)$. 
\end{lemma}

\begin{proof}
Since $\xi$ is the $g_{\rho}$-arclength parameter, it is equivalent to the time of the Hamiltonian flow of $H_{\rho}$ in $S_{\rho} T^* \S$ along orbits. Therefore, writing $\t = \t(\xi)$, we have $\frac{d \t}{d \xi} = \dot \t$. Differentiating \eqref{eq_Hrho} and using the notation \eqref{eq_rhotildenotation}, we find that
\begin{equation}
\dot \t = \frac{\partial H_{\rho}}{\partial \T} = e^{-2\tilde\rho} \left[ \T - \T^2 \new{\frac{\partial \tilde\rho}{\partial \T}} \right] = \frac{1 - \T \partial_{\T} \tilde\rho}{\T} = \frac{1 + K_{\rho} \partial_{\T} \tilde\rho}{-K_{\rho}} = -\frac{1}{w_{\rho}}
\end{equation}
on $S_{\rho} T^* \S$, where $w_{\rho}$ is defined by \eqref{eq_kbarrhoeta}, and where we have used \eqref{eq_Krhodef1}. It follows that 
\begin{align}
L_{\rho} \eta (x,y) = \int_0^{\tau_{\rho}(x,y)} \eta \left( \g_{\rho} (x,y;\t(\xi)) \right) w_{\rho} (x,y;\t(\xi)) \, \dot \t \, d \xi = - \int_0^{\tau_{\rho}(x,y)} \eta \left( \tilde \g_{\rho} (x,y;\xi) \right) \, d \xi
\end{align}
as required. 
\end{proof}

Fix $(x,y) \in U$, and let $c(\xi)=\tilde \g(x,y;\xi)$. Denote by $n(\xi)$ a smooth unit normal to $c(\xi)$ in $T \S$. Let $v(\xi,\f) = \cos \f \, c'(\xi) + \sin \f \,n( \xi)$, and denote by $p(\xi,\f)$ the corresponding covector; that is, $p(\xi,\f)=(p_1(\xi,\f),p_2(\xi,\f))$ with $p_i(\xi,\f) = (g_{\rho})_{ij} v^j(\xi,\f)$. Define 
\begin{equation}
\Xi_{x,y} (\xi,\f) = (p(\xi,\f),c(\xi)). 
\end{equation}
The following lemma tells us how the symplectic form changes when pulled back by $\beta_{\rho} \circ \Xi_{x,y}$. 

\begin{lemma}\label{lemma_normalop2}
In the region where $\beta_{\rho}$ is well-defined and smooth we have the following:
\begin{enumerate}
\item \label{item_lemmaforms1}
$\beta_{\rho}^* (dy \wedge dx) = d \lambda |_{S_{\rho} T^* \S}$. 
\item \label{item_lemmaforms2}
$\left(\beta_{\rho} \circ \Xi_{x,y} \right)^* (dy \wedge dx) = \sin \f \, d \xi \wedge d \f$. 
\end{enumerate}
\end{lemma}

\begin{proof}
Define $Z(x,y;\t) = (\phi^{\t}_{K_{\rho}}(x,y;\t);\t)$ and denote by $\kappa : \Gamma_{\rho} \to U \times \Tset$ the coordinate transformation $(x,y;\t)=\kappa(p,q)$, where $\Gamma_{\rho}$ is the neighbourhood defined in the proof of Lemma \ref{lemma_adjoint}. Then $\beta_{\rho} \circ \kappa^{-1} \circ Z$ is the projection $: (x,y;\t) \mapsto (x,y)$. It follows that 
\begin{equation}
dy \wedge dx = \left( \beta_{\rho} \circ \kappa^{-1} \circ Z \right)^{*} (dy \wedge dx) = \left( \kappa^{-1} \circ Z \right)^{*} \left( \beta_{\rho}^* (dy \wedge dx) \right). 
\end{equation}
Since $\widetilde Z \coloneqq \kappa^{-1} \circ Z$ is a diffeomorphism, it is enough to prove that 
\begin{equation}\label{eq_lemmaformsclaim}
\widetilde Z^* \left( d \lambda |_{S_{\rho} T^* \S}\right) = dy \wedge dx. 
\end{equation}
Indeed, Lemma \ref{lemma_delaunay} and \eqref{eq_Krhodef} imply that 
\begin{equation}\label{eq_lemmaforms1}
\widetilde Z^* \left( d \lambda |_{S_{\rho} T^* \S}\right) = Z^* \left( dy \wedge dx - d K_{\rho} \wedge d\t\right) = Z^* (dy \wedge dx) - Z^* \left( d K_{\rho} \wedge d\t \right). 
\end{equation}
Write $\phi_{K_{\rho}}^{\t} (x,y;0) = (\tilde x(x,y;\t),\tilde y(x,y;\t))$. Then direct computation yields
\begin{equation}\label{eq_lemmaforms2}
Z^* (dy \wedge dx) = d\tilde y \wedge d \tilde x =  dy \wedge dx + \left( \frac{\partial \tilde y}{\partial x} \frac{\partial \tilde x}{\partial \t} - \frac{\partial \tilde y}{\partial \t} \frac{\partial \tilde x}{\partial x} \right) dx \wedge d\t + \left( \frac{\partial \tilde y}{\partial y} \frac{\partial \tilde x}{\partial \t} - \frac{\partial \tilde y}{\partial \t} \frac{\partial \tilde x}{\partial y} \right) dy \wedge d\t
\end{equation}
where we have used the fact that
\begin{equation}
 \frac{\partial \tilde y}{\partial y} \frac{\partial \tilde x}{\partial x} - \frac{\partial \tilde y}{\partial x} \frac{\partial \tilde x}{\partial y}  = \det D \phi_{K_{\rho}}^{\t} = 1. 
\end{equation}
On the other hand, 
\begin{align}
Z^* \left( d K_{\rho} \wedge d\t \right) ={}& \partial_x K_{\rho} \circ Z \, d \tilde x \wedge d\t + \partial_y K_{\rho} \circ Z \, d \tilde y \wedge d\t \\
={}& - \partial_{\t} \tilde y \, d \tilde x \wedge d\t + \partial_{\t} \tilde x \, d\tilde y \wedge d\t \\
={}& \left( \partial_x \tilde y \, \partial_{\t} \tilde x - \partial_x \tilde x \, \partial_{\t} \tilde y\right) \, dx \wedge d\t + \left( \partial_y \tilde y \, \partial_{\t} \tilde x - \partial_y \tilde x \, \partial_{\t} \tilde y\right) \, dy \wedge d\t. 
\end{align}
The latter, together with \eqref{eq_lemmaforms1} and \eqref{eq_lemmaforms2}, implies \eqref{eq_lemmaformsclaim} which in turn implies part \ref{item_lemmaforms1} of the lemma. 

As for part \ref{item_lemmaforms2} of the lemma, we have
\begin{equation}
\Xi_{x,y}^* \left(\lambda_{S_{\rho} T^* \S}\right) = p(\xi,\f) \left[ c'(\xi) \right] \, d \xi = \cos \f \, d \xi. 
\end{equation}
Therefore
\begin{equation}
\Xi_{x,y}^* \left(d \lambda_{S_{\rho} T^* \S}\right) = d \left( \Xi_{x,y}^* \left(\lambda_{S_{\rho} T^* \S}\right) \right) = \sin \f \, d \xi \wedge d \f. 
\end{equation}
Using part \ref{item_lemmaforms1} of the lemma we thus obtain
\begin{equation}
\left(\beta_{\rho} \circ \Xi_{x,y} \right)^* (dy \wedge dx) = \Xi_{x,y}^* \left(\beta_{\rho}^* (dy \wedge dx) \right) = \Xi_{x,y}^* \left( d \lambda |_{S_{\rho} T^* \S} \right) = \sin \f \, d \xi \wedge d \f
\end{equation}
which is part \ref{item_lemmaforms2}. 
\end{proof}

\begin{proof}[Proof of Theorem \ref{theorem_normalop}]
Let $u \in C^{\infty}(U)$. Then for $(x,y) \in U$ we have 
\begin{equation}
\N_{\rho} u (x,y) = \psi_0(x,y) \int_0^{\tau_{\rho}(x,y)} \int_0^{2\pi} \chi (c(\xi)) (\psi_0 \cdot u) \left( \beta_{\rho} \circ \Xi_{x,y} (\xi,\f) \right) \, d \f \, d \xi
\end{equation}
by \eqref{eq_normalop} and Lemma \ref{lemma_normalop1}. Let $f=\beta_{\rho} \circ \Xi_{x,y}$. Note that $f$ is smooth in the region where $\chi$ is supported. Then part \ref{item_lemmaforms2} of Lemma \ref{lemma_normalop2} implies that $\det Jf = \sin \f$. Since $f$ is a non-injective local diffeomorphism, changing the variables of integration from $\f$, $\xi$ to $x',y'$ we find that $\N_{\rho}$ takes the form \eqref{eq_normalopint} where the kernel $k_{\rho}$ is given by 
\begin{equation}\label{eq_normalkernel1}
k_{\rho}(x,y,x',y') = \psi_0(x,y) \, \psi_0(x',y') \sum_{(\xi,\f) \in \left( \beta_{\rho} \circ \Xi_{x,y}\right)^{-1} (x',y')} \frac{\chi(c(\xi))}{|\sin \f|}. 
\end{equation}
It remains to prove that the latter equals \eqref{eq_normalkernel}. 

Indeed, suppose $\beta_{\rho} \circ \Xi_{x,y} (\xi,\f) =(x'y')$. This means that we begin on the section $\Sigma_{\rho}$ and follow the geodesic defined by $(x,y)$ for time $\xi$. We then rotate the cotangent vector by an angle $\f$, and then project backwards onto $(x',y')$, the pair defining the geodesic on which $c(\xi)$ lies and to which $p(\xi,\f)$ is cotangent in the positive direction. It is thus clearly the sum over crossings $q \in \S$ of the geodesic segments $\g_{\rho} (x,y;[0,2\pi))$ and $\g_{\rho} (x',y';[0,2\pi))$, with $\f$ being the angle from $\g_{\rho} (x,y;[0,2\pi))$ to $\g_{\rho} (x',y';[0,2\pi))$ at $q$. 

As for smoothness, off the diagonal $(x,y)=(x',y')$ we obviously have $\f \neq0$ since orbits of an autonomous ordinary differential equation cannot cross. \new{On the other hand $\f=\pi$ cannot occur. Indeed, when $\rho=0$ two great circles cross at an angle $\pi$ only if their unit normals satisfy $N_0(x',y')=-N_0(x,y)$, that is, $(x',y')=\mathcal I(x,y)$ where $\mathcal I(x,y)=(x+\pi,-y)$. This is impossible because $\overline U \cap \mathcal I(\overline U)=\emptyset$, since $U$ has radius less than 1. By compactness, the angles of crossings of the great circles determined by points of $\overline U$ are bounded away from $\pi$, and so, by continuity, the same is true of the crossings of the arcs $\g_{\rho}$ for $\rho \in \Ucal$.} Thus we need only consider transverse crossings. Obviously the curves $\g_{\rho} (x,y;(0,2\pi))$ depend smoothly on $x, y$. Therefore the (transverse) intersections of $\g_{\rho} (x,y;(0,2\pi))$ and $\g_{\rho} (x',y';(0,2\pi))$ depend smoothly on $x,y,x',y'$ by the implicit function theorem. In addition there are only finitely many points of intersection, since transverse intersections are isolated. It follows that non-smoothness can arise only with the creation or destruction of crossings by varying $(x,y)$ or $(x',y')$. The number of intersections of $\g_{\rho} (x,y;(0,2\pi))$ and $\g_{\rho} (x',y';(0,2\pi))$ away from the endpoints is stable under perturbation of $(x,y)$ and $(x',y')$ by transversality (i.e. $\f \neq 0, \pi$). It follows that creation or destruction of crossings can occur only at the endpoints of the geodesic segments, but this is the region where $\chi=0$, so $k_{\rho}$ is indeed smooth away from the diagonal. 

The uniform integrability of $k_{\rho}$ follows directly from the computation of \eqref{eq_normalkernel1}. Indeed, we have proved that
\begin{equation}
\int_U u(x',y') \, k_{\rho} (x,y,x',y') \, d x' \, dy' =\psi_0(x,y) \int_0^{\tau_{\rho}(x,y)} \int_0^{2\pi} \chi (c(\xi)) (\psi_0 \cdot u) \left( \beta_{\rho} \circ \Xi_{x,y} (\xi,\f) \right) \, d \f \, d \xi. 
\end{equation}
Moreover $k_{\rho} \geq 0$ because $\psi_0, \chi, |\sin \f| \geq 0$. Therefore letting $u \equiv 1$ and taking the supremum of the latter equation yields \eqref{eq_kernelintegrable}. As for part \ref{item_normaltheorem4} of the theorem, symmetry follows from the facts that $\sigma_{\rho}(x,y,x',y')=\sigma_{\rho}(x',y',x,y)$ where $\sigma_{\rho}$ is the set defined by \eqref{eq_sigmaset}, and $\sin \f_{\rho}(q;x,y,x',y') = -\sin \f_{\rho}(q;x',y',x,y)$. Indeed, we thus obtain
\begin{equation}
k_{\rho}(x',y',x,y) = \psi_0(x',y') \, \psi_0(x,y) \sum_{q \in \sigma_{\rho}(x',y',x,y)} \frac{\chi(q)}{| \sin \f_{\rho} (q;x',y',x,y) |} = k_{\rho}(x,y,x',y')
\end{equation}
which completes the proof of the theorem. 
\end{proof}

\subsection{Analysis of the Kernel of  $\N_{\rho}$ and Tame Estimates}\label{sec_brho}

In Section \ref{sec_normalop} we proved that the normal operator $\N_{\rho}$ is an integral operator with kernel $k_{\rho}$ (Theorem \ref{theorem_normalop}). However $k_{\rho}(x,y,x',y')$ is not smooth globally, as it has singularities at the diagonal $(x,y)=(x',y')$. In this section, we will modify the kernel by expressing $(x',y')$ in polar coordinates, resulting in a new kernel $b_{\rho}$ that is globally well-defined and smooth. Indeed, write $(x',y')=(x,y)+r(\cos \a,\sin \a)$, and let
\begin{equation}\label{eq_krhosingularity}
b_{\rho}(x,y,r,\a)  = r \, k_{\rho}(x,y,x+r \, \cos \a, y+ r \, \sin \a). 
\end{equation}
Note that $b_{\rho}$ can be extended smoothly to a larger set by setting $b_{\rho}(x,y,r,\a)=0$ whenever $(x,y)+r(\cos \a, \sin \a) \notin U$. In this way, by choosing $r_0= 2 r_U>0$ we see that
\begin{equation}\label{eq_normaloppolar}
\N_{\rho} u(x,y) = \int_0^{2\pi} \int_0^{r_0} u(x+r \cos \a,y+r \sin\a) \, b_{\rho} (x,y,r,\a) \, dr \, d\a
\end{equation}
for $u \in C^{\infty}(U)$, where we have used \eqref{eq_krhosingularity} and changed the variables of integration. The following theorem tells us that $b_{\rho}$ can be extended smoothly to $r=0$, and that it satisfies tame estimates.

\begin{theorem}\label{theorem_brho}
There is $\delta_0>0$ such that if $\rho, \eta \in C^{\infty}(\S)$ with \new{$|\rho|_{4} \leq \delta_0$} we have the following. 
\begin{enumerate}
\item
The kernel $b_{\rho}$ defined by \eqref{eq_krhosingularity} extends to a smooth function of \new{$\Tset^2  \times [0,r_0]\times \Tset$}, where $r_0$ is as in \eqref{eq_normaloppolar}. 
\item
The derivative $D b_{\rho} \eta = \left. \frac{d}{d\e} \right|_{\e=0} b_{\rho+\e \eta}$ exists and satisfies
\begin{equation}
\left| D b_{\rho} \eta \right|_n \leq C_n \left( | \eta |_{n+4} +|\rho|_{n+4} |\eta|_4 \right)
\end{equation}
for all $n \in \Nset_0$. 
\item\label{item_brho3}
For all $n \in \Nset_0$ we have
\begin{equation}\label{eq_brhob0small}
|b_{\rho}-b_0|_{n} \leq C_n|\rho|_{{n+3}}. 
\end{equation}
\end{enumerate}
\end{theorem}
The proof of Theorem \ref{theorem_brho} is deferred to Section \ref{section_theorembrho}.

\subsection{Extension of $\N_{\rho}$ to $H^{\sigma} (\Tset^2)$}\label{sec_normalsobolev}

It is convenient to embed $U$ in the 2-torus, by extending our coordinates $(x,y)$ on $U$ periodically to $\Tset^2$. In fact $x$ is already defined on $\Tset$, so we only have to extend $y$ to $\Tset$. Since $\operatorname{supp} \psi_0 \Subset U$, the operator $\N_{\rho}$ defined by \eqref{eq_normalop} thus admits a natural extension to $C^{\infty}( \Tset^2)$, which by an abuse of notation we also denote by 
\begin{equation}\label{eq_normaltorus}
\N_{\rho} : C^{\infty}( \Tset^2) \to C^{\infty}( \Tset^2), \quad \N_{\rho}(u) = \psi_0 \cdot L_{\rho} \left(\chi \cdot \left(\adj (\psi_0 \cdot u)\right) \right). 
\end{equation}
In fact, the following theorem tells us that $\N_{\rho}$ extends naturally to the Sobolev spaces $H^{\sigma}(\Tset^2)$, and that it gains a derivative. Recall that $H^{\sigma}(\Tset^2)$ is the completion of $C^{\infty}(\Tset^2)$ in the norm
\begin{equation}\label{eq_sobnorm}
\| u \|_{\sigma}^2 = \sum_{k \in \Z^2} (1+|k|^2)^{\sigma} \left| \hat u(k) \right|^2
\end{equation}
where
\begin{equation}\label{eq_ufourier}
u(x,y) = \sum_{k \in \Z^2} \hat u(k) \, e^{i k \cdot (x,y)}, \quad \hat u(k) = \frac{1}{(2 \pi)^2} \int_{\Tset^2} u(x,y) \, \new{e^{-ik \cdot (x,y)}} \, dx \, dy
\end{equation}
is a formal Fourier series such that $\| u\|_{\sigma} < \infty$. 

\begin{theorem}\label{theorem_normalsobolev}
For every $\sigma \in \R$, the normal operator $\N_{\rho}$ is defined on $H^{\sigma} (\Tset^2)$, and
\begin{equation}
\N_{\rho} :H^{\sigma} (\Tset^2) \to H^{\sigma+1} (\Tset^2)
\end{equation}
is a bounded linear operator. In addition we have the estimate 
\begin{equation}
\| \N_{\rho} u \|_{\sigma+1} \leq C_{\sigma} |b_{\rho}|_{{n_{\s}}} \| u \|_{\sigma}
\end{equation}
for each $u \in H^{\s}(\Tset^2)$, where $b_{\rho}$ is defined by \eqref{eq_krhosingularity}, and $n_{\s} = \left\lfloor |\s+1|\right\rfloor+5$. 

\end{theorem}

We must state and prove two lemmas before proving Theorem \ref{theorem_normalsobolev}. In what follows we use the angle bracket notation $\langle k \rangle$ to mean
\begin{equation}\label{eq_angbrack}
\langle k \rangle = \sqrt{1 + |k_1|^2 +|k_2|^2}
\end{equation}
for $k \in \Z^2$. 

\begin{lemma}\label{lemma_normalsobolev1}
Suppose
\begin{equation}\label{eq_lemmaBdef}
B(x,y,k) = \int_0^{2\pi} \int_0^{r_0} b(x,y,r,\a) \, e^{irk \cdot (\cos \a,\sin \a)} \, dr \, d \a
\end{equation}
 for each $k \in \Z^2$, where $b$ is a smooth function, compactly supported in $U \times [0,r_0) \times \Tset$. Then
 \begin{equation}\label{eq_lemmaBderivs}
 \left| \partial_x^{m_1} \partial_y^{m_2} B(x,y,k) \right| \leq C |b|_{{|m|+2}} \langle k \rangle^{-1}
 \end{equation}
 for all $(x,y) \in \Tset^2$, $k \in \Z^2$, and $m=(m_1,m_2) \in \Nset_0^2$. 
\end{lemma}

\begin{proof}
Since $b$ is smooth, $\partial_x^{m_1} \partial_y^{m_2} B$ is obtained by replacing b with $\partial_x^{m_1} \partial_y^{m_2} b$ in \eqref{eq_lemmaBdef}. Therefore we assume that $m=0$, as the other cases follow analogously. If $k=0$ then $| B(x,y,0)| \leq 2 \pi r_0 |b|_{0}$, so \eqref{eq_lemmaBderivs} is trivially true. Suppose $k \in \Z^2 \setminus \{0\}$, so $|k| \geq 1$. Choose a function $\zeta \in C^{\infty}([0,\infty))$ such that $0 \leq \zeta \leq 1$, $\zeta \equiv 0$ on $[0,1]$, and $\zeta \equiv 1$ on $[2,\infty)$. Let $\zeta_k(r) = \zeta(r|k|)$ and write $B=B^0+B^1$ where
\begin{equation}
\begin{split}
B^0(x,y,k) ={}& \int_0^{2\pi} \int_0^{r_0} (1 - \zeta_k(r)) \, b(x,y,r,\a) \, e^{irk \cdot (\cos\a,\sin\a)} \, dr \, d\a \\
B^1(x,y,k) ={}& \int_0^{2\pi} \int_0^{r_0} \zeta_k(r) \, b(x,y,r,\a) \, e^{irk \cdot (\cos\a,\sin\a)} \, dr \, d\a. 
\end{split}
\end{equation}
Since $1-\zeta_k(r)=0$ whenever $r \geq \frac{2}{|k|}$ we may replace the upper limit of $r_0$ in the inner integral of $B^0$ by $\frac{2}{|k|}$ and bound directly to find that
\begin{equation}
|B^0(x,y,k)| \leq 4\pi |b|_{0} |k|^{-1}
\end{equation}
since $0 \leq 1 - \zeta_k \leq 1$. 

As for $B^1$, we can write
\begin{equation}
B^1(x,y,k)= \int_0^{2\pi} \int_0^{r_0} f_k(r,\a) \, g(r,\a) \, r \, dr \, d\a
\end{equation}
with
\begin{equation}
f_k(r,\a) = e^{irk \cdot (\cos\a,\sin\a)}, \quad g(r,\a) = \frac{\zeta_k(r) \, b(x,y,r,\a)}{r}. 
\end{equation}
Recall that the gradient and Laplacian take the form $\nabla f = (\partial_r f, r^{-1} \partial_{\a} f)$ and $\Delta f = \partial_r^2 f + r^{-1} \partial_r f + r^{-2} \partial_{\a}^2 f$ in polar coordinates. Note that $f_k$ is an eigenfunction of the Laplacian, with $\Delta f_k = -|k|^2 f_k$. Moreover
\begin{equation}
\int_0^{2\pi} \int_0^{r_0} \Delta f_k(r,\a) \, g(r,\a) \, r \, dr \, d\a = \int_0^{2\pi} \int_0^{r_0} f_k(r,\a) \, \Delta g(r,\a) \, r \, dr \, d\a. 
\end{equation}
The latter equation is perhaps easiest to see by passing to Cartesian coordinates, integrating by parts twice (using the fact that $g$ is compactly supported inside $\Tset \times (0,r_0)$ since it has factors of $b$ and $\zeta_k$), and returning to polar coordinates. It follows that
\begin{equation}\label{eq_Bouterk2}
B^1(x,y,k) = -|k|^{-2} \int_0^{2\pi} \int_0^{r_0} f_k(r,\a) \, \Delta g(r,\a) \, r \, dr \, d\a. 
\end{equation}
Therefore we proceed by bounding the Laplacian of $g$. Recall that $| \zeta|\leq 1$, and choose a constant $C_{\zeta}>0$ such that $|\zeta'|, |\zeta''| \leq C_{\zeta}$. We have
\begin{equation}
\zeta_k'(r) = |k| \zeta'(r|k|), \quad \zeta_k''(r) = |k|^2 \zeta''(r|k|). 
\end{equation}
Then
\begin{equation}
|\zeta_k'| \leq C_{\zeta} |k| \leq 2 C_{\zeta} r^{-1}, \quad |\zeta_k''| \leq C_{\zeta} |k|^2 \leq 2 C_{\zeta} r^{-2}
\end{equation}
where we have used the fact that the derivatives of $\zeta_k$ can be nonzero only when $|k| r \leq 2$, since $\zeta_k(r) \equiv 1$ whenever $r|k| \geq 2$. We thus obtain
\begin{equation}
|\Delta \zeta_k| = | \zeta_k'' + r^{-1} \zeta_k'| \leq 4 C_{\zeta} r^{-2}. 
\end{equation}

Now, we write $g(r,\a)=\zeta_k(r) \, h(r,\a)$ where $h(r,\a)=r^{-1}b(x,y,r,\a)$. The derivatives of $h$ are 
\begin{equation}
\partial_{\a} h = r^{-1} \partial_{\a} b, \quad \partial_{\a}^2 h = r^{-1} \partial_{\a}^2 b, \quad \partial_r h = r^{-1} \partial_r b - r^{-2} b, \quad \partial_r^2 h = r^{-1} \partial_r^2 b - 2r^{-2} \partial_r b +2r^{-3} b. 
\end{equation}
This gives rise to the estimates
\begin{equation}
|\partial_{\a} h| \leq r^{-1} |b|_{2}, \quad |\partial_{\a}^2 h| \leq r^{-1} |b|_{2}, \quad |\partial_r h| \leq (1+r_0) r^{-2} |b|_{2}, \quad |\partial_r^2 h| \leq r^{-3} (2r_0+r_0^2+2) |b|_{2}
\end{equation}
where we have used the fact that $r_0>r>0$. It follows that
\begin{equation}
| \nabla \zeta_k \cdot \nabla h| \leq 2C_{\zeta} (1+r_0) r^{-3} |b|_{2}, \quad | \Delta h | \leq (3 r_0 +r_0^2 +4) r^{-3} |b|_{2}. 
\end{equation}
Then we obtain the estimate
\begin{equation}
| \Delta g | = | \Delta \zeta_k \, h + 2 \nabla \zeta_k \cdot \nabla h + \zeta_k \new{\Delta h}| \leq C_0 r^{-3} |b|_{2}
\end{equation}
on the Laplacian of $g$. Combining the latter with \eqref{eq_Bouterk2}, we see that
\begin{equation}
|B^1| \leq C_0 |k|^{-2} |b|_{2}  \int_0^{2\pi} \int_{1/|k|}^{r_0} r^{-2} \, dr \, d\a \leq C_1 |b|_{2} |k|^{-1} \leq C_2 |b|_{2} \langle k \rangle^{-1}, 
\end{equation}
as required. 
\end{proof}

\begin{lemma}\label{lemma_normalsobolev2}
Let $\sigma, s \in \R$, and fix an integer $M >|\sigma+s|+2$. Suppose we have an operator $\N: C^{\infty}( \Tset^2) \to C^{\infty}( \Tset^2)$ such that 
\begin{equation}\label{eq_lemmaNdef}
\N u(x,y) = \sum_{k \in \Z^2} \hat u(k)  \, B (x,y,k) \, e^{ik \cdot(x,y)}
\end{equation}
where $\hat u(k)$ are the Fourier coefficients of $u$, defined by \eqref{eq_ufourier}, and where $B (x,y,k)$ is smooth in $(x,y)$ for each $k \in \Z^2$. Suppose moreover that
\begin{equation}\label{lemma_bddderivshyp}
\left| \partial_x^{m_1}\partial_y^{m_2} B(x,y,k) \right| \leq A \left\langle k \right\rangle^{-s}
\end{equation}
for all $m=(m_1,m_2) \in \Nset_0^2$ such that $|m| \leq M$. Then
\begin{equation}
\left\| \N u \right\|_{\sigma+s} \leq C_{\sigma,s,M} A \|u\|_{\sigma}
\end{equation}
for all $u \in C^{\infty} (\Tset^2)$. 
\end{lemma}

\begin{proof}
The proof uses two main analytical tools. The first is Peetre's inequality, which says that
\begin{equation}
\left( \frac{1+|v|^2}{1+|v'|^2} \right)^t \leq 2^{|t|} \left(1+|v-v'|^2 \right)^{|t|}
\end{equation}
for all $t \in \R$ and all $v, v' \in \R^n$. The second is a version of Young's inequality, which in this context takes the form
\begin{equation}
\| a \ast b \|_{\ell^2} \leq \| a \|_{\ell^1} \| b \|_{\ell^2}
\end{equation}
where $a=\{ a_j\}_{j \in \Z^2} \in \ell^1$, $b=\{ b_j\}_{j \in \Z^2} \in \ell^2$, and the convolution $a \ast b = \{ (a \ast b)_j\}_{j\in \Z^2}$ is defined by $(a \ast b)_j = \sum_k a_{j-k} b_k$. Both of these facts are elementary consequences of the Cauchy-Schwarz inequality. 

Now, we expand $B (x,y,k)$ in its Fourier series via
\begin{equation}\label{eq_Bfourier}
B (x,y,k) = \sum_{j \in \Z^2} \widehat B(j,k) \, e^{ij \cdot (x,y)}, \quad \widehat B(j,k) = \frac{1}{(2\pi)^2} \int_{\Tset^2} \new{B(x,y,k)} \, e^{-ij \cdot (x,y)} \, dx \, dy. 
\end{equation}
Integrating the latter by parts $(m_1,m_2)$ times in $(x,y)$, respectively, and using \eqref{lemma_bddderivshyp}, we obtain
\begin{equation}
\left| \widehat B (j,k) \right| \leq C_M A \new{\langle j \rangle^{-M}} \langle k \rangle^{-s}. 
\end{equation}
Combining \eqref{eq_ufourier}, \eqref{eq_lemmaNdef}, and \eqref{eq_Bfourier} we find that
\begin{equation}
\N u(x,y) = \sum_{j \in \Z^2} \widehat{\N u} (j) \, e^{ij \cdot (x,y)}, \quad \widehat{\N u} (j) = \sum_{k \in \Z^2} \widehat B (j-k,k) \, \hat u(k). 
\end{equation}
Peetre's inequality implies that
\begin{equation}
\langle j \rangle^{\s+s}  \leq 2^{|\s+s|/2} \langle j - k \rangle^{|\s+s|} \langle k \rangle^{\s+s}. 
\end{equation}
The last three formulas thus imply that
\begin{equation}\label{eq_lemmabddopests}
\langle j \rangle^{\s+s} \left| \widehat{\N u} (j) \right| \leq 2^{|\s+s|/2} C_M A \sum_{k \in \Z^2} \langle j-k \rangle^{|\s+s|-M} \, | \hat u(k)| \, \langle k \rangle^{\s}. 
\end{equation}
Write $a = \{ a_j \}_{j \in \Z^2}$, $b = \{ b_j \}_{j \in \Z^2}$ where $a_j = \langle j \rangle^{|\s+s|-M}$ and $b_j = | \hat u(j)| \langle j \rangle^{\s}$. Then $a \in \ell^1$ because $M > |\s+s| +2$, and $b \in \ell^2$ because $\| b \|_{\ell^2} = \| u \|_{\s} < \infty$. Moreover the sum on the right-hand side of \eqref{eq_lemmabddopests} is $(a \ast b)_j$. Therefore, by the definition \eqref{eq_sobnorm} of the norm, the notation \eqref{eq_angbrack}, the inequality \eqref{eq_lemmabddopests}, and the inequality of Young, we obtain
\begin{equation}
\left\| \N u \right\|_{\sigma+s}^2 = \sum_{j \in \Z^2} \langle j \rangle^{2(\s+s)} \left| \widehat{\N u} (j) \right|^2 \leq 2^{|\s+s|} C_M^2 A^2 \| a\|_{\ell^1}^2 \| b \|_{\ell^2}^2 = C_{\s,s,M}^2 A^2 \| u\|_{\s}^2 
\end{equation}
as required. 
\end{proof}

\begin{proof}[Proof of Theorem \ref{theorem_normalsobolev}.]
Recall that $\N_{\rho}$ is given in terms of $b_{\rho}$ by \eqref{eq_normaloppolar}. Moreover $b_{\rho}$ is a smooth function by Theorem \ref{theorem_brho}, compactly supported in $U \times [0,r_0) \times \Tset$. For $u \in C^{\infty}(\Tset^2)$, written in its Fourier series via \eqref{eq_ufourier} we thus have
\begin{equation}
\N_{\rho} u(x,y) = \sum_{k \in \Z^2} \hat u(k)  \, B_{\rho} (x,y,k) \, e^{ik \cdot(x,y)}
\end{equation}
where
\begin{equation}
B_{\rho} (x,y,k) = \int_0^{2\pi} \int_0^{r_0} b_{\rho} (x,y,r,\a) \, e^{irk \cdot (\cos \a,\sin\a)} \,  dr \, d\a. 
\end{equation}
By Lemma \ref{lemma_normalsobolev1} $B_{\rho}$ satisfies an estimate of the form \eqref{lemma_bddderivshyp} with $s=1$ for all $m=(m_1,m_2) \in \Nset_0^2$ such that $|m| \leq M$ for any $M > |\s+1|+2$. We thus choose the smallest such value of $M$, which is $M=\left\lfloor |\s+1|\right\rfloor+3$. Then Lemma \ref{lemma_normalsobolev2} implies that, with $A=C|b_{\rho}|_{{M+2}}$, we have
\begin{equation}
\left\| \N_{\rho} u \right\|_{\s+1} \leq C_{\s,1,M} C \left|b_{\rho}\right|_{{M+2}} \| u\|_{\s} = C_{\s} |b|_{{n_{\s}}} \|u\|_{\s}
\end{equation}
with $n_{\s} = M+2 = \left\lfloor |\s+1|\right\rfloor+5$, as required. All of the computations were done for smooth functions, but it extends to the rest of $H^{\sigma}(\Tset^2)$ by denseness. 
\end{proof}

\subsection{Definition of the Operator $\A_{\rho}$}\label{sec_Arhointro}

As was explained in Section \ref{sec_normalop}, inversion of the normal operator would lead to the existence of a right inverse of $L_{\rho}$. In Section \ref{sec_normalsobolev} we extended the normal operator to the Sobolev space $H^{\s}(\Tset^2)$, which will allow us to use the powerful theory of those spaces to invert it. However there is no hope of inverting $\N_{\rho}$ in $H^{\s}(\Tset^2)$, since $\operatorname{supp} \N_{\rho} u \subset U \subsetneq \Tset^2$ for all $u \in H^{\s}(\Tset^2)$. For this reason, we extend $\N_{\rho}$ to an operator $\A_{\rho}$ whose images can be globally defined on $\Tset^2$. 

We denote by $\B = (1-\Delta)^{-1/2}$ the so-called \emph{Bessel potential of order 1}, which acts on $u \in H^{\s}(\Tset^2)$ via
\begin{equation}\label{eq_bessel}
\B u(x,y) = \sum_{k \in \Z^2} \langle k \rangle^{-1} \hat u(k) e^{ik \cdot (x,y)}. 
\end{equation}
Then $\B : H^{\s}(\Tset^2) \to H^{\s+1}(\Tset^2)$ is an invertible isometric linear operator. Indeed, it can be checked via direct computation that $\| \B u\|_{\s+1}=\| u\|_{\s}$, and that the inverse of $\B$ is the Bessel potential of order -1, that is, $\B^{-1} = (1-\Delta)^{1/2}$. 

We now use the bump function $\psi_1$ defined by [B\ref{bump_psi1}]. We define the operator $\A_{\rho}$ by 
\begin{equation}\label{eq_Arhodef}
\A_{\rho}: H^{\s}(\Tset^2) \to H^{\s+1}(\Tset^2), \quad \A_{\rho} = \N_{\rho} + \psi_1 \B \psi_1, 
\end{equation}
so that $\A_{\rho}$ acts on $u \in H^{\s}(\Tset^2)$ via $\A_{\rho} u (x,y) = \N_{\rho} u (x,y) + \new{\psi_1(x,y)} \B ( \psi_1 \cdot u)(x,y)$. Note that invertibility of \new{$\A_{\rho}$} would imply the invertibility of $\N_{\rho}$ on the space of smooth functions of $D$. Indeed, for any $u \in H^{\s}(\Tset^2)$ and $(x,y) \in D$ we have $\A_{\rho}u(x,y)=\N_{\rho}u(x,y)$. This in turn would imply the (right) invertibility of $L_{\rho}$. The invertibility of \new{$\A_{\rho}$} is the subject of Theorem \ref{theorem_Arho}, which is stated and proved in Section \ref{sec_Arho}. It thus follows that $L_{\rho}$ is right-invertible.

\section{Tame Estimates: Part I}\label{sec_tame1}

In this section it is proved that $\Phi$ is a smooth tame map. In addition we prove Theorem \ref{theorem_brho}; in fact a stronger result is proved: the dependence of $b_{\rho}$ on $\rho$ is smooth tame. The following is the main result of this section. 

\begin{theorem}\label{theorem_tame1}
There is $\delta_0>0$ such that, writing $\Ucal_0 = \left\{ \rho \in C^{\infty}(\S): |\rho|_4<\delta_0 \right\}$, we have the following. 
\begin{enumerate}[(i)]
\item \label{item_tame1i}
For each $\rho \in \Ucal_0$ the kernel $b_{\rho}$ extends to a function $b_{\rho} \in C^{\infty}(\Tset^2 \times [0,r_0] \times \Tset)$, and the map 
\begin{equation}
\Ucal_0 \to C^{\infty}(\Tset^2 \times [0,r_0] \times \Tset), \quad \rho \mapsto b_{\rho}
\end{equation}
is smooth tame. Moreover, for each $n \in \Nset_0$ there is $C_n>0$ such that
\begin{equation}\label{eq_tame1bests1}
|b_{\rho}-b_0|_n \leq C_n |\rho|_{n+3}
\end{equation}
for all $\rho \in \Ucal_0$, and 
\begin{equation}\label{eq_tame1bests2}
|Db_{\rho}\eta|_n \leq C_n \left( |\eta|_{n+4} + |\rho|_{n+4} |\eta|_4 \right)
\end{equation}
for all $\rho,\eta \in C^{\infty}(\S)$ with $|\rho|_4 \leq \frac{\delta_0}{2}$. 
\item \label{item_tame1ii}
If $\Ucal \subset \Ucal_0$ then the map $\Phi: \Ucal \to C^{\infty}_0(D)$ defined by \eqref{eq_Phidef} is smooth tame. 
\end{enumerate}
\end{theorem}

Note that Theorem \ref{theorem_brho} follows from Theorem \ref{theorem_tame1}. The rest of this section is devoted to the proof of Theorem \ref{theorem_tame1}.

\subsection{Smooth Tame Maps and Families of Functions}\label{sec_tametools}

By a \emph{compact domain} we mean either the sphere $\S$, or a product of finitely many closed balls in Euclidean spaces, closed intervals, and tori. If $f$ is a smooth function (possibly vector-valued) on a compact domain, we denote by $|f|_n$ its $C^n$ norm, that is, the supremum of the absolute values of all partial derivatives of $f$ of order at most $n$. For a compact manifold $X$, possibly with boundary, the space $C^{\infty}(X)$ is a tame space with these norms (see Theorem 1.3.6 and Corollary 1.3.7 in § II of \cite{hamilton1982inverse}).

\begin{lemma}[Hamilton \cite{hamilton1982inverse}]\label{lemma_hamiltonests}
We have the following estimates. 
\begin{enumerate}
\item
If $f,g \in C^{\infty}(X)$ where $X$ is a smooth manifold, then
\begin{equation}\label{eq_lemmahamiltontame1}
|f g |_{n} \leq C \left( |f|_{n} |g|_{0} + |f|_{0} |g|_{n}\right). 
\end{equation}
\item
Denote by $\mathbb B^n$ the unit ball in $\R^n$. Let $f \in C^{\infty}(\mathbb B^m,\mathbb B^n)$ and $g \in C^{\infty}(\mathbb B^{\ell},\mathbb B^m)$. Fix a constant $M$ and assume that $|f|_1, |g|_1 \leq M$. Then we can find constants $C_n$ depending on $M$ such that for $n \geq 1$
\begin{equation}\label{eq_lemmahamiltontame2}
|f \circ g|_{n} \leq C_n \left( |f|_{n} + |f|_{1} |g|_{n} \right). 
\end{equation}
\end{enumerate}
\end{lemma}

\begin{proof}
The estimate \eqref{eq_lemmahamiltontame1} is Corollary 2.2.3 in §II of \cite{hamilton1982inverse}. As for \eqref{eq_lemmahamiltontame2}, under our assumptions, Lemma 2.3.4 in §II of \cite{hamilton1982inverse} implies that there is a constant $C_n'$, depending on $M$ such that
\begin{equation}\label{eq_lemmahamiltontame3}
| f \circ g|_{n} \leq C_n \left( |f|_{n} + |g|_{n} + 1\right). 
\end{equation}
If $|f|_1=0$ then \eqref{eq_lemmahamiltontame2} is trivially true. If not, let $c = \frac{M}{|f|_{1}}$. Then $|cf|_{1}=M$, so \eqref{eq_lemmahamiltontame3} applies to $cf$ and $g$, and we obtain
\begin{equation}
c | f \circ g|_{n} \leq C_n \left( c|f|_{n} + |g|_{n} + 1\right). 
\end{equation}
Dividing the latter by $c$, 
\begin{equation}
| f \circ g|_{n} \leq C_n \left( |f|_{n} + \frac{|f|_{1}}{M} \left(|g|_{n} + 1 \right)\right) \leq C_n \left( |f|_{n} + |f|_{1} |g|_{n} \right) 
\end{equation}
which completes the proof of the lemma. 
\end{proof}

The following consequence of Lemma \ref{lemma_hamiltonests} is used repeatedly. Its second part is the argument used in the proof of Lemma \ref{lemma_arcstame} below. 

\begin{lemma}\label{lemma_tamedifference}
Let $X$ and $Y$ be compact domains. 
\begin{enumerate}[(i)]
\item \label{item_tamedifference1}
Let $f_0, g_0 \in C^{\infty}(X)$ be (possibly vector-valued) functions, and let $\langle \cdot,\cdot \rangle$ denote any bilinear product. There are constants $C_n>0$ such that if $f,g \in C^{\infty}(X)$ with $|f-f_0|_0, |g-g_0|_0 \leq 1$ then
\begin{equation}\label{eq_tamedifference1}
|\langle f,g \rangle - \langle f_0,g_0 \rangle|_n \leq C_n \left( |f-f_0|_n + |g-g_0|_n \right)
\end{equation}
for all $n \in \Nset_0$. 
\item \label{item_tamedifference2}
Let $f_0 \in C^{\infty}(Y)$ and $g_0 \in C^{\infty}(X,Y)$. There are constants $C_n>0$ such that if $f\in C^{\infty}(Y)$ and $g \in C^{\infty}(X,Y)$ with $|f-f_0|_1, |g-g_0|_1 \leq 1$, and $g_0(z) + t(g(z)-g_0(z)) \in Y$ for all $z \in X$ and $t \in [0,1]$, then 
\begin{equation}\label{eq_tamedifference2}
|f \circ g - f_0 \circ g_0|_n \leq C_n \left( |f-f_0|_n + |g-g_0|_n \right)
\end{equation}
for all $n \in \Nset_0$. 
\end{enumerate}
In both cases the constants $C_n$ depend only on $n$, $f_0$, $g_0$, $X$, and $Y$. 
\end{lemma}

\begin{proof}
For part (\textit{\ref{item_tamedifference1}}), write $\langle f,g \rangle-\langle f_0,g_0 \rangle = \langle f-f_0,g \rangle + \langle f_0,g-g_0 \rangle$. Applying \eqref{eq_lemmahamiltontame1} to each component, 
\begin{align}
|\langle f-f_0,g \rangle|_n \leq{}& C \left( |f-f_0|_n |g|_0 + |f-f_0|_0 |g|_n \right) \\
\leq{}& C \left( |f-f_0|_n \left(|g_0|_0+1\right) + |f-f_0|_0 |g_0|_n + |g-g_0|_n\right) \leq C_n \left( |f-f_0|_n + |g-g_0|_n \right)
\end{align}
where we have used $|g|_n \leq |g_0|_n+|g-g_0|_n$ and $|f-f_0|_0 \leq 1$. Similarly $|\langle f_0,g-g_0 \rangle|_n \leq C ( |f_0|_n |g-g_0|_0 + |f_0|_0 |g-g_0|_n) \leq C_n |g-g_0|_n$. 

As for part (\textit{\ref{item_tamedifference2}}), write $g_t = g_0+t(g-g_0)$ for $t \in [0,1]$. If $n=0$ then 
\begin{equation}
|f \circ g - f_0 \circ g_0|_0 \leq |(f-f_0) \circ g|_0 + |f_0 \circ (g - g_0)|_0 \leq |f-f_0|_0 + |Df_0|_0 \, |g-g_0|_0
\end{equation}
by the mean value theorem along the segments $t \mapsto g_t(z)$. Suppose $n \geq 1$. We have
\begin{equation}\label{eq_tamedifferencesplit}
f \circ g - f_0 \circ g_0 = (f-f_0) \circ g + h \, (g-g_0), \quad h = \int_0^1 Df_0 \circ g_t \, dt. 
\end{equation}
Let $M=|g_0|_1+1$, so that $|g_t|_1 \leq M$ for all $t \in [0,1]$, and $|f-f_0|_1 \leq 1 \leq M$. Then \eqref{eq_lemmahamiltontame2} implies
\begin{equation}
|(f-f_0) \circ g|_n \leq C_n \left( |f-f_0|_n + |f-f_0|_1 \left(|g_0|_n + |g-g_0|_n\right) \right) \leq C_n \left( |f-f_0|_n + |g-g_0|_n \right)
\end{equation}
since $|f-f_0|_1 \leq \min \{ 1, |f-f_0|_n\}$. Applying \eqref{eq_lemmahamiltontame2} again, we have $|Df_0 \circ g_t|_n \leq C_n ( |Df_0|_n + |Df_0|_1 |g_t|_n) \leq C_n (1 + |g-g_0|_n)$ for all $t \in [0,1]$, and so $|h|_n \leq C_n (1+|g-g_0|_n)$ and $|h|_0 \leq |Df_0|_0$. Therefore, applying \eqref{eq_lemmahamiltontame1} to each component gives
\begin{equation}
|h \, (g-g_0)|_n \leq C \left( |g-g_0|_n |h|_0 + |g-g_0|_0 |h|_n \right) \leq C_n \left( |g-g_0|_n + |g-g_0|_0 \left(1+|g-g_0|_n\right) \right) \leq C_n |g-g_0|_n 
\end{equation}
since $|g-g_0|_0 \leq 1$. Combining these estimates with \eqref{eq_tamedifferencesplit} yields \eqref{eq_tamedifference2}. 
\end{proof}

\begin{remark}\label{remark_fixedfunctions}
\new{Part (\textit{\ref{item_tamedifference2}}) of Lemma \ref{lemma_tamedifference} is often applied with $f=f_0$ a fixed smooth function defined on a closed set $K \subset \R^m$ that is not itself a compact domain; for example the inverse $B \mapsto B^{-1}$ on a compact set of invertible matrices, the radial projection $\Pi(v)=v/|v|$ on $\{\frac{1}{2} \leq |v| \leq 2\}$, or $s \mapsto 1/|s|$ on $\{ |s| \geq c\}$ for some $c>0$. In this case we extend $f_0$ to a smooth function on a closed ball $Y$ containing all the points at which it is evaluated, and apply part (\textit{\ref{item_tamedifference2}}) of Lemma \ref{lemma_tamedifference} on $Y$. Since $f=f_0$, the condition $|f-f_0|_1 \leq 1$ holds trivially, and if the segments $g_0(z)+t(g(z)-g_0(z))$ lie in $K$, then the values of the extension outside $K$ play no role. The constants $C_n$ then depend on the extension, which is fixed once and for all.}
\end{remark}

The following tame version of the implicit function theorem is quite standard, but the precise statement we need does not seem to appear in the literature, so we include a proof for completeness. It is used to control the crossings of geodesics and the generating function of the return map. If $W = \R^{d_1} \times \Tset^{d_2}$ and $w,w' \in W$ such that $|w-w'|<1$, we assume that the difference $w-w' \in \R^{d_1+d_2}$ is expressed such that the Euclidean norm of $w-w'$ is less than 1. 

\begin{lemma}\label{lemma_implicit}
Let $Z$ be a compact domain, let $W=\R^{d_1} \times \Tset^{d_2}$, and write $d=d_1+d_2$. Let $w_0 \in C^{\infty}(Z,W)$ and $\kappa_0 \in (0,1)$, and denote by $Z_{\kappa_0}$ the set of $(p,w) \in Z \times W$ such that $|w-w_0(p)| \leq \kappa_0$. Suppose $F_0 \in C^{\infty}(Z_{\kappa_0},\R^d)$ is such that $F_0(p,w_0(p))=0$ and $D_w F_0(p,w_0(p))$ is invertible for all $p \in Z$. Then there are $\kappa \in (0,\kappa_0]$ and $\e_1>0$ with the following properties. 
\begin{enumerate}[(a)]
\item \label{item_implicita}
Suppose $F \in C^{\infty}(Z_{\kappa_0},\R^d)$ with $|F-F_0|_0 + |D_wF-D_wF_0|_0 \leq \e_1$. Then for each $p \in Z$ there is exactly one $w=w_F(p) \in W$ such that $|w-w_0(p)| \leq \kappa$ and $F(p,w)=0$. Moreover $|w_F(p)-w_0(p)|<\kappa$, $D_wF(p,w_F(p))$ is invertible, $w_F \in C^{\infty}(Z,W)$, and $|w_F-w_0|_0 \leq C_0 |F-F_0|_0$, where $C_0$ depends only on $F_0$ and $w_0$. 
\item \label{item_implicitb}
If in addition $|F-F_0|_2 \leq \e_1$ then 
\begin{equation}\label{eq_implicittame}
|w_F-w_0|_n \leq C_n |F-F_0|_n
\end{equation}
for all $n \in \Nset_0$, where the constants $C_n$ depend only on $n$, $F_0$, and $w_0$. 
\end{enumerate}
\end{lemma}

\begin{proof}
Denote by $\overline{B}_{\kappa_0}$ the closed ball of radius $\kappa_0$ centred at $0$ in $\R^d$, and define $\widetilde F(p,v) = F(p,w_0(p)+v)$ and $\widetilde F_0(p,v) = F_0(p,w_0(p)+v)$ for $(p,v) \in Z \times \overline{B}_{\kappa_0}$. Since $(p,v) \mapsto (p,w_0(p)+v)$ is a fixed smooth map, \eqref{eq_lemmahamiltontame2} implies that $|\widetilde F-\widetilde F_0|_n \leq C_n |F-F_0|_n$ for all $n$. Moreover $D_v \widetilde F(p,v)=D_w F(p,w_0(p)+v)$, and $w$ is a zero of $F(p,\cdot)$ with $|w-w_0(p)| \leq \kappa$ if and only if $v=w-w_0(p)$ is a zero of $\widetilde F(p,\cdot)$ with $|v| \leq \kappa$. Therefore it is enough to prove the lemma for $\widetilde F$ and $\widetilde F_0$, with $w_0$ replaced by $0$. To reduce clutter we drop the tildes; thus $F_0(p,0)=0$ for all $p \in Z$, and we must find the zero $v_F(p)$ of $F(p,\cdot)$, and prove that $|v_F|_n \leq C_n |F-F_0|_n$. 

Let $A(p)=D_vF_0(p,0)$, and let $L_0 = \sup_{p \in Z} |A(p)^{-1}|$, which is finite by continuity and compactness. By uniform continuity of $D_vF_0$ there is $\kappa \in (0,\kappa_0]$ such that $|D_vF_0(p,v)-A(p)| \leq \frac{1}{4L_0}$ for all $p \in Z$ and $|v| \leq \kappa$. Let $\e_1>0$ be sufficiently small; in particular $\e_1 \leq \min \{ \frac{1}{4L_0}, \frac{\kappa}{4 L_0}, 1\}$, and further smallness conditions, depending only on $F_0$, are imposed in the proof of part (\textit{\ref{item_implicitb}}). 

We first prove part (\textit{\ref{item_implicita}}). Under its hypotheses we have $|D_vF(p,v)-A(p)| \leq \frac{1}{2L_0}$, and so $|A(p)^{-1} D_vF(p,v) - \id| \leq \frac{1}{2}$, for all $p \in Z$ and $|v| \leq \kappa$. By the Neumann series, $D_vF(p,v)$ is invertible with $|D_vF(p,v)^{-1}| \leq 2L_0$. Fix $p \in Z$ and define $T_p(v) = v - A(p)^{-1} F(p,v)$ for $|v| \leq \kappa$. Then $|D T_p(v)| = |\id - A(p)^{-1} D_vF(p,v)| \leq \frac{1}{2}$, and $|T_p(0)| = |A(p)^{-1}(F(p,0)-F_0(p,0))| \leq L_0 \e_1 \leq \frac{\kappa}{4}$. Therefore 
\begin{equation}
|T_p(v)| \leq |T_p(v)-T_p(0)|+|T_p(0)| \leq \frac{\kappa}{2} + \frac{\kappa}{4} < \kappa
\end{equation}
for all $|v| \leq \kappa$, so $T_p$ is a contraction of the closed ball of radius $\kappa$ into itself. Since the zeros of $F(p,\cdot)$ in this ball are exactly the fixed points of $T_p$, there is exactly one such zero $v_F(p)$, and $|v_F(p)| = |T_p(v_F(p))| \leq \frac{3\kappa}{4}$. We have already seen that $D_vF(p,v_F(p))$ is invertible. Fix $p_1 \in Z$. By the implicit function theorem (extending $F$ smoothly across the boundary of $Z$ if necessary) there is a smooth function $\tilde v$ defined on a neighbourhood $N$ of $p_1$ in $Z$ such that $\tilde v(p_1)=v_F(p_1)$ and $F(p,\tilde v(p))=0$ for all $p \in N$. By continuity, $|\tilde v(p)| < \kappa$ for all $p$ in a possibly smaller neighbourhood of $p_1$, and so $\tilde v = v_F$ there by uniqueness. Therefore $v_F$ is smooth. Finally, since $F(p,v_F(p))=0=F_0(p,0)$ we have
\begin{equation}
M(p) \, v_F(p) = F_0(p,v_F(p)) - F_0(p,0) = -(F-F_0)(p,v_F(p)), \quad M(p) = \int_0^1 D_vF_0(p,t v_F(p)) \, dt. 
\end{equation}
Since $|M(p)-A(p)| \leq \frac{1}{4L_0}$, the Neumann series gives $|M(p)^{-1}| \leq 2L_0$, and so 
\begin{equation}\label{eq_implicitC0}
|v_F|_0 \leq 2L_0 |F-F_0|_0. 
\end{equation}

As for part (\textit{\ref{item_implicitb}}), define 
\begin{equation}
H = - (D_vF)^{-1} D_pF, \quad H_0 = - (D_vF_0)^{-1} D_pF_0, 
\end{equation}
both of which are smooth on $Z \times \overline{B}_{\kappa}$ by the above. Differentiating the identity $F(p,v_F(p))=0$ we obtain $Dv_F = H \circ (\id,v_F)$, where $(\id,v_F)$ denotes the map $p \mapsto (p,v_F(p))$. Moreover, differentiating $F_0(p,0)=0$ we obtain $D_pF_0(p,0)=0$, so $H_0 \circ (\id,0)=0$. Therefore 
\begin{equation}\label{eq_implicitDv}
D v_F = H \circ (\id, v_F) - H_0 \circ (\id, 0). 
\end{equation}
We claim that 
\begin{equation}\label{eq_implicitH}
|H-H_0|_m \leq C_m |F-F_0|_{m+1}
\end{equation}
for all $m \in \Nset_0$. Indeed, every matrix $B$ on the segment between $D_vF_0(p,v)$ and $D_vF(p,v)$ satisfies $|B - A(p)| \leq \frac{1}{2L_0}$, and so lies in the compact set $K=\{ B : |B| \leq |A|_0+1, \, |B^{-1}| \leq 2L_0\}$ of invertible matrices. Since $|D_vF-D_vF_0|_1 \leq |F-F_0|_2 \leq 1$, part (\textit{\ref{item_tamedifference2}}) of Lemma \ref{lemma_tamedifference}, applied to the function $B \mapsto B^{-1}$ as explained \new{in Remark \ref{remark_fixedfunctions}}, implies $|(D_vF)^{-1} - (D_vF_0)^{-1}|_m \leq C_m |D_vF-D_vF_0|_m \leq C_m |F-F_0|_{m+1}$. Since $\e_1$ is small, the $C^0$ norms of $(D_vF)^{-1} - (D_vF_0)^{-1}$ and $D_pF-D_pF_0$ are at most $1$, so the claim \eqref{eq_implicitH} follows from part (\textit{\ref{item_tamedifference1}}) of Lemma \ref{lemma_tamedifference}. 

Using \eqref{eq_implicitDv}, \eqref{eq_implicitH}, and \eqref{eq_implicitC0} we obtain
\begin{equation}
|Dv_F|_0 \leq |H-H_0|_0 + |D_vH_0|_0 \, |v_F|_0 \leq C |F-F_0|_1, 
\end{equation}
and so $|v_F|_1 \leq C' |F-F_0|_1$ and $|H-H_0|_1 \leq C' |F-F_0|_2$ for some constant $C'$ depending only on $F_0$. Since $\e_1$ is small, we may assume that $C' \e_1 \leq 1$, so that $|v_F|_1 \leq 1$ and $|H-H_0|_1 \leq 1$. Now let $n \geq 2$. Part (\textit{\ref{item_tamedifference2}}) of Lemma \ref{lemma_tamedifference}, applied to \eqref{eq_implicitDv} with $f=H$, $f_0=H_0$, $g=(\id,v_F)$, and $g_0=(\id,0)$, together with \eqref{eq_implicitH}, yields
\begin{equation}
|Dv_F|_{n-1} \leq C_n \left( |H-H_0|_{n-1} + |v_F|_{n-1} \right) \leq C_n \left( |F-F_0|_n + |v_F|_{n-1} \right). 
\end{equation}
Since $|v_F|_n \leq |v_F|_0 + |Dv_F|_{n-1}$, the estimate $|v_F|_n \leq C_n |F-F_0|_n$ follows by induction on $n$, using \eqref{eq_implicitC0} and the case $n=1$ established above. 
\end{proof}

We now introduce families of functions depending on a finite number of parameters. For $k \in \Nset$ let $E_k=[-1,1]^k$, and let $E_0$ be a point. 

\begin{definition}\label{def_tamefamily}
Let $Y$ be a compact domain and $\delta>0$. Suppose that for each $\rho \in C^{\infty}(\S)$ with $|\rho|_4<\delta$ we are given a function $f_{\rho} \in C^{\infty}(Y,\R^m)$. If $k \in \Nset_0$ and $\rho \in C^{\infty}(\S \times E_k)$ with $|\rho|_4<\delta$, we write $\rho^{\lambda}=\rho(\cdot,\lambda)$ and $f_{\rho}(z,\lambda) = f_{\rho^{\lambda}}(z)$ for $(z,\lambda) \in Y \times E_k$; this is well-defined since $|\rho^{\lambda}|_4 \leq |\rho|_4$. Let $s \in \{0,1,2,3\}$. We say that $f_{\rho}$ \emph{depends tamely on $\rho$ with loss $s$} if, for all $k \in \Nset_0$ and all $\rho \in C^{\infty}(\S \times E_k)$ with $|\rho|_4<\delta$, we have $f_{\rho} \in C^{\infty}(Y \times E_k,\R^m)$ and 
\begin{equation}\label{eq_tamefamily}
|f_{\rho}-f_0|_n \leq C_{n,k} |\rho|_{n+s}
\end{equation}
for all $n \in \Nset_0$, where the norms are taken on $Y \times E_k$ and $\S \times E_k$ respectively, and the constants $C_{n,k}$ do not depend on $\rho$. 
\end{definition}

If $f_{\rho}$ depends tamely on $\rho$ with loss $s \leq 3$ then $|f_{\rho}-f_0|_1 \leq C_{1,k} |\rho|_{s+1} \leq C_{1,k} \delta$; this is the reason for the use of the $C^4$ norm in the definition of $\Ucal_0$ in Theorem \ref{theorem_tame1}. Functions that do not depend on $\rho$ at all depend tamely on $\rho$ with loss $0$ trivially. In what follows, $\delta$ is decreased finitely many times, and when we say that $f_{\rho}$ depends tamely on $\rho$ we mean that the conditions of Definition \ref{def_tamefamily} hold for some $\delta>0$. 

\begin{lemma}\label{lemma_tameclosure}
Suppose that $f_{\rho}$ and $g_{\rho}$ depend tamely on $\rho$ with losses $s_1$ and $s_2$ respectively, and let $s=\max\{s_1,s_2\}$. Then, after decreasing $\delta$ if necessary, we have the following. 
\begin{enumerate}[(i)]
\item\label{item_tameclosure1}
If $f_{\rho}$ and $g_{\rho}$ are defined on the same compact domain then $\langle f_{\rho},g_{\rho} \rangle$ depends tamely on $\rho$ with loss $s$, where $\langle \cdot,\cdot \rangle$ denotes any bilinear product. 
\item\label{item_tameclosure2}
Let $Y$ and $Y'$ be compact domains, and suppose $f_{\rho} \in C^{\infty}(Y')$ and $g_{\rho} \in C^{\infty}(Y,Y')$ are such that $g_0(z)+t(g_{\rho}(z,\lambda)-g_0(z)) \in Y'$ for all $z \in Y$, $\lambda \in E_k$, $t \in [0,1]$, and all $\rho$. Then $f_{\rho} \circ g_{\rho}$, defined by $(f_{\rho}\circ g_{\rho})(z,\lambda)=f_{\rho}(g_{\rho}(z,\lambda),\lambda)$, depends tamely on $\rho$ with loss $s$. 
\item\label{item_tameclosure3}
If $s_1 \leq 2$ then the derivative $Df_{\rho}$ of $f_{\rho}$ with respect to the variables of its domain (not including $\lambda$) depends tamely on $\rho$ with loss $s_1+1$. 
\end{enumerate}
\end{lemma}

\begin{proof}
Since $s_1, s_2 \leq 3$, \eqref{eq_tamefamily} implies that $|f_{\rho}-f_0|_1, |g_{\rho}-g_0|_1 \leq C\delta \leq 1$ for $\delta$ sufficiently small. Part (\textit{\ref{item_tameclosure1}}) thus follows from part (\textit{\ref{item_tamedifference1}}) of Lemma \ref{lemma_tamedifference}, applied on $Y \times E_k$. Part (\textit{\ref{item_tameclosure2}}) follows from part (\textit{\ref{item_tamedifference2}}) of Lemma \ref{lemma_tamedifference}, applied on $Y \times E_k$ and $Y' \times E_k$ with $f=f_{\rho}$, $f_0$ (regarded as a function independent of $\lambda$), $g(z,\lambda)=(g_{\rho}(z,\lambda),\lambda)$ and $g_0(z,\lambda)=(g_0(z),\lambda)$. Part (\textit{\ref{item_tameclosure3}}) is immediate since $|D(f_{\rho}-f_0)|_n \leq |f_{\rho}-f_0|_{n+1}$. 
\end{proof}

The following lemma tells us that tame dependence on $\rho$, in the sense of Definition \ref{def_tamefamily}, implies smooth tameness. 

\begin{lemma}\label{lemma_smoothtame}
Suppose $f_{\rho}$ depends tamely on $\rho$ with loss $s$, and let $\Ucal_{\delta} = \{ \rho \in C^{\infty}(\S): |\rho|_4<\delta\}$. Then the map 
\begin{equation}
f: \Ucal_{\delta} \to C^{\infty}(Y,\R^m), \quad \rho \mapsto f_{\rho}
\end{equation}
is smooth tame. Its derivatives are given by
\begin{equation}\label{eq_smoothtamederivs}
D^k f(\rho)\{\eta_1, \ldots, \eta_k\} = \left. \frac{\partial^k}{\partial \lambda_1 \cdots \partial \lambda_k} \right|_{\lambda=0} f_{\rho+\lambda_1\eta_1 + \cdots + \lambda_k \eta_k}, 
\end{equation}
and for each $\delta' \in (0,\delta)$, $k\in \Nset$, and $n \in \Nset_0$ there is $C>0$ such that 
\begin{equation}\label{eq_smoothtameests}
\left| D^k f(\rho)\{\eta_1, \ldots, \eta_k\} \right|_n \leq C \left( |\rho|_{n+s+k} \prod_{j=1}^k |\eta_j|_4 + \sum_{i=1}^k |\eta_i|_{n+s+k} \prod_{j \neq i} |\eta_j|_4 \right)
\end{equation}
for all $\rho \in C^{\infty}(\S)$ with $|\rho|_4 \leq \delta'$ and all $\eta_1, \ldots, \eta_k \in C^{\infty}(\S)$. 
\end{lemma}

\begin{proof}
Fix $\delta' \in (0,\delta)$, $k \in \Nset$, $\rho \in C^{\infty}(\S)$ with $|\rho|_4 \leq \delta'$, and $\eta_1, \ldots, \eta_k \in C^{\infty}(\S)$. If some $\eta_j$ vanishes then the right-hand side of \eqref{eq_smoothtamederivs} vanishes, so we may assume that each $\eta_j$ is nonzero. Let $t_j = \frac{\delta-\delta'}{2k |\eta_j|_4}$, and consider the family 
\begin{equation}
\tilde \rho (q,\lambda) = \rho(q) + \sum_{j=1}^k \lambda_j t_j \eta_j(q), \quad (q,\lambda) \in \S \times E_k. 
\end{equation}
Since $\partial_{\lambda_j} \tilde \rho = t_j \eta_j$, and all derivatives of $\tilde \rho$ of order at least $2$ in $\lambda$ vanish, we have $|\tilde\rho|_m \leq |\rho|_m + \sum_j t_j |\eta_j|_m$ for all $m \in \Nset_0$. In particular $|\tilde \rho|_4 \leq \delta' + \frac{\delta-\delta'}{2} <\delta$. By hypothesis, $G=f_{\tilde\rho} \in C^{\infty}(Y \times E_k,\R^m)$, and $|G-f_0|_m \leq C |\tilde \rho|_{m+s}$ for all $m$. Note that $f_{\rho+\lambda_1\eta_1+\cdots+\lambda_k\eta_k}(z) = G(z,\lambda_1/t_1, \ldots, \lambda_k/t_k)$ whenever $|\lambda_j| \leq t_j$ for each $j$. 

We first prove \eqref{eq_smoothtamederivs} by induction on $k$, the case $k=0$ being trivial. Suppose \eqref{eq_smoothtamederivs} holds with $k-1$ in place of $k$, for all base points in $\Ucal_{\delta}$. Write 
\begin{equation}
g(z,\tau) = \left. \frac{\partial^{k-1}}{\partial \lambda_1 \cdots \partial \lambda_{k-1}} \right|_{\lambda=0} f_{\rho+\lambda_1\eta_1+\cdots+\lambda_{k-1}\eta_{k-1}+\tau \eta_k}(z)
\end{equation}
for $z \in Y$ and $|\tau| \leq t_k$, so that $g(\cdot,\tau) = D^{k-1}f(\rho+\tau\eta_k)\{\eta_1, \ldots, \eta_{k-1}\}$ by the inductive hypothesis. The function $g$ is smooth on $Y \times [-t_k,t_k]$ because $G$ is. By Taylor's theorem, for any multi-index $\beta$ with $|\beta| \leq n$ we have
\begin{equation}
\left| \partial_z^{\beta} \left( \frac{g(z,\tau)-g(z,0)}{\tau} - \partial_{\tau} g(z,0) \right)\right| \leq |\tau| \sup_{Y \times [-t_k,t_k]} \left| \partial_z^{\beta} \partial_{\tau}^2 g \right|, 
\end{equation}
so $\tau^{-1}(g(z,\tau)-g(z,0))$ converges to $\partial_{\tau} g(\cdot,0)$ in every $C^n$ norm, and hence in $C^{\infty}(Y,\R^m)$. By Definition \ref{def_derivative} this means that $D^kf(\rho)\{\eta_1, \ldots, \eta_k\}$ exists and equals $\partial_{\tau}g(\cdot,0)$, which is \eqref{eq_smoothtamederivs}. 

Next we prove \eqref{eq_smoothtameests}. By \eqref{eq_smoothtamederivs}, the chain rule, and the fact that $f_0$ does not depend on $\lambda$, we have
\begin{equation}
D^kf(\rho)\{\eta_1, \ldots, \eta_k\} = \left( \prod_{j=1}^k t_j \right)^{-1} \left. \frac{\partial^k}{\partial \lambda_1 \cdots \partial \lambda_k} \right|_{\lambda=0} (G-f_0). 
\end{equation}
Therefore
\begin{equation}
\left| D^kf(\rho)\{\eta_1, \ldots, \eta_k\} \right|_n \leq \left( \prod_{j=1}^k t_j \right)^{-1} |G-f_0|_{n+k} \leq C \left( \prod_{j=1}^k t_j \right)^{-1} \left( |\rho|_{n+s+k} + \sum_{i=1}^k t_i |\eta_i|_{n+s+k} \right)
\end{equation}
which, since $t_j^{-1} = \frac{2k}{\delta-\delta'} |\eta_j|_4$, is \eqref{eq_smoothtameests}. 

Applying \eqref{eq_smoothtamederivs} and the chain rule to families with parameters, we see that $D^kf(\rho)$ is symmetric and $k$-linear. We now prove that $D^kf : \Ucal_{\delta} \times C^{\infty}(\S)^k \to C^{\infty}(Y,\R^m)$ is continuous for each $k \in \Nset_0$. Let $\eta=(\eta_1, \ldots, \eta_k)$, $\eta'=(\eta_1', \ldots, \eta_k') \in C^{\infty}(\S)^k$, and let $\rho, \rho' \in C^{\infty}(\S)$ with $|\rho|_4, |\rho'|_4 \leq \delta'$. By multilinearity, 
\begin{equation}\label{eq_smoothtamecont}
D^kf(\rho)\eta - D^kf(\rho')\eta' = \left( D^kf(\rho)\eta - D^kf(\rho')\eta \right) + \sum_{i=1}^k D^kf(\rho')\{ \eta_1', \ldots, \eta_{i-1}', \eta_i - \eta_i', \eta_{i+1}, \ldots, \eta_k\}. 
\end{equation}
By \eqref{eq_smoothtameests}, the $C^n$ norm of each term of the sum on the right-hand side tends to $0$ as $\eta' \to \eta$ in $C^{\infty}(\S)^k$, uniformly with respect to $\rho'$ in a neighbourhood of $\rho$. As for the first term, let $\rho_{\tau} = \rho'+\tau(\rho-\rho')$ for $\tau \in [0,1]$, so that $|\rho_{\tau}|_4 \leq \delta'$. Applying the hypothesis to the family $\rho_{\tau}+\sum_j \lambda_j t_j \eta_j$, with the $k+1$ parameters $(\lambda,2\tau-1) \in E_{k+1}$, we see as above that $D^kf(\rho_{\tau})\eta(z)$ is smooth in $(z,\tau)$, and by \eqref{eq_smoothtamederivs} its derivative with respect to $\tau$ is $D^{k+1}f(\rho_{\tau})\{\eta_1, \ldots, \eta_k, \rho-\rho'\}$. Therefore, by \eqref{eq_smoothtameests},
\begin{align}
\left| D^kf(\rho)\eta - D^kf(\rho')\eta \right|_n \leq{}& \sup_{\tau \in [0,1]} \left| D^{k+1}f(\rho_{\tau})\{\eta_1, \ldots, \eta_k, \rho-\rho'\} \right|_n \\
\leq{}& C \bigg( |\rho_{\tau}|_{n+s+k+1} |\rho-\rho'|_4 \prod_{j=1}^k |\eta_j|_4 + |\rho-\rho'|_{n+s+k+1} \prod_{j=1}^k |\eta_j|_4 \\
& \quad + |\rho-\rho'|_4 \sum_{i=1}^k |\eta_i|_{n+s+k+1} \prod_{j \neq i} |\eta_j|_4 \bigg), 
\end{align}
which tends to $0$ as $\rho' \to \rho$ in $C^{\infty}(\S)$. It follows from \eqref{eq_smoothtamecont} that $D^kf$ is continuous. 

It remains to prove that $f$ and its derivatives are tame. By \eqref{eq_tamefamily} with $k=0$ we have $|f_{\rho}|_n \leq |f_0|_n + C_{n,0} |\rho|_{n+s} \leq C_n (1+|\rho|_{n+s})$ for all $\rho \in \Ucal_{\delta}$, so $f$ is tame. Let $k \in \Nset$, and fix $(\rho_0,\eta_0) \in \Ucal_{\delta} \times C^{\infty}(\S)^k$. Choose $\delta' \in (|\rho_0|_4,\delta)$, and consider the neighbourhood of $(\rho_0,\eta_0)$ consisting of all $(\rho,\eta)$ such that $|\rho|_4<\delta'$ and $|\eta_j|_4 < |\eta_{0,j}|_4+1$ for each $j$. In this neighbourhood, \eqref{eq_smoothtameests} implies 
\begin{equation}
\left| D^k f(\rho)\eta \right|_n \leq C \left( 1+ |\rho|_{n+s+k} + \sum_{j=1}^k |\eta_j|_{n+s+k} \right), 
\end{equation}
which is a tame estimate of degree $s+k$ for $D^kf$ with respect to the grading $|\rho|_n + \sum_j |\eta_j|_n$ of $C^{\infty}(\S) \times C^{\infty}(\S)^k$. Therefore $f$ is smooth tame. 
\end{proof}

\subsection{Tame Estimates on $b_{\rho}$}\label{section_theorembrho}

In this section we prove part (\textit{\ref{item_tame1i}}) of Theorem \ref{theorem_tame1}. Throughout the rest of Section \ref{sec_tame1} we use the following convention. Unless stated otherwise, $\rho$ denotes an element of $C^{\infty}(\S \times E_k)$ for some $k \in \Nset_0$, with $|\rho|_4<\delta$, where $\delta>0$ is a constant. All objects depending on $\rho$ (such as $K_{\rho}$, $\phi_{K_{\rho}}$, $\g_{\rho}$, and $b_{\rho}$) are constructed as in the previous sections for each fixed value of the parameter $\lambda \in E_k$, and are regarded as functions of their usual variables together with $\lambda$; all norms include derivatives with respect to $\lambda$; and the constants $C$, $C_n$, etc.\ may depend on $k$, but not on $\rho$. With this convention, an estimate of the form $|f_{\rho}-f_0|_n \leq C_n |\rho|_{n+s}$ with $s \leq 3$ says precisely that $f_{\rho}$ depends tamely on $\rho$ with loss $s$, in the sense of Definition \ref{def_tamefamily}. The case $k=0$ is the case of a single function $\rho \in C^{\infty}(\S)$. The smoothness of all objects in all variables, including $\lambda$, follows from the smooth dependence on parameters of solutions of ordinary differential equations and of zeros given by the implicit function theorem.

\subsubsection{Tame Estimates on the Arcs $\gamma_{\rho}$}

\begin{lemma}\label{lemma_flowtame}
Suppose $\delta>0$ is sufficiently small. Then the following estimates hold. 
\begin{enumerate}
\item
The Hamiltonian $K_{\rho}$ defined implicitly by \eqref{eq_Krhodef} and \eqref{eq_Krhodef1} satisfies 
\begin{equation}\label{eq_lemmaests1}
|K_{\rho} +1|_{n} \leq C_n |\rho |_{n}. 
\end{equation}
\item
The Hamiltonian vector field $X_{\rho}$ of $K_{\rho}$ satisfies
\begin{equation}\label{eq_lemmaests2}
|X_{\rho}|_{n} \leq C_n | \rho |_{n+1}. 
\end{equation}
\item
For $\e>0$ sufficiently small, we denote by \new{$\phi_{K_{\rho}} : U \times [0,2\pi+\e] \to \R^2$} the map $:(x,y,\t) \mapsto \phi_{K_{\rho}}^{\t}(x,y;0)$\new{; together with $\t$, its values are coordinates of points of $\Gamma_{\rho}$, the subset of $S_{\rho} T^* \S$ where the coordinates $(x,y,\t,\T)$ and the isoenergetic reduction make sense.} Then
\begin{equation}\label{eq_lemmaests3}
| \phi_{K_{\rho}} - \mathrm{id} |_{n} \leq C_n | \rho |_{{n+1}}
\end{equation}
where the derivatives on the left-hand side are taken with respect to $x, y$, and $\t$. 
\end{enumerate}
\end{lemma}

\begin{proof}
Fix an open disc $U'$ with $U \Subset U' \Subset \Sigma_0$ and $\kappa_0 \in (0,1)$ such that $r_{U'} < 1-\kappa_0$, where $r_{U'}$ is the radius of $U'$. Write $\tilde q(x,y,\t,\T)=q(x,y/\T,\t)$, where $q$ is defined by \eqref{eq_pqdelaunay}; then $\tilde q$ is smooth on the set where $(x,y) \in \overline{U'}$, $\t \in \Tset$, and $|\T-1| \leq \kappa_0$. By \eqref{eq_Krhodef1}, $K_{\rho}(x,y;\t)$ is the zero close to $-1$ of the function
\begin{equation}
G_{\rho}(x,y,\t,\kappa) = \kappa + e^{\rho(\tilde q(x,y,\t,-\kappa))}, 
\end{equation}
which we consider as a function of $p=(x,y,\t) \in \overline{U'} \times \Tset$ (together with the parameter $\lambda$) and $\kappa \in [-1-\kappa_0,-1+\kappa_0]$. When $\rho=0$ we have $G_0(p,\kappa)=\kappa+1$, whose zero is $w_0=-1$, and $\partial_{\kappa}G_0=1$. Since $\tilde q$ is a fixed smooth function, \eqref{eq_lemmahamiltontame2} gives $|\rho \circ \tilde q|_n \leq C_n \left( |\rho|_n + |\rho|_1 |\tilde q|_n \right) \leq C_n |\rho|_n$, where we write $\rho \circ \tilde q$ for the function $(p,\kappa) \mapsto \rho(\tilde q(p,-\kappa))$. Therefore part (\textit{\ref{item_tamedifference2}}) of Lemma \ref{lemma_tamedifference}, applied with $f=f_0=\exp$, $g=\rho \circ \tilde q$, and $g_0=0$, implies that 
\begin{equation}
|G_{\rho}-G_0|_n = \left| e^{\rho \circ \tilde q} - 1\right|_n \leq C_n |\rho|_n
\end{equation}
for all $n \in \Nset_0$. It follows that if $\delta$ is sufficiently small then Lemma \ref{lemma_implicit} applies to $G_{\rho}$ (with $Z=\overline{U'} \times \Tset$, or $Z = \overline{U'} \times \Tset \times E_k$ in the presence of the parameter $\lambda$, and $W=\R$), so that $K_{\rho}=w_{G_{\rho}}$, and part (\textit{\ref{item_implicitb}}) of Lemma \ref{lemma_implicit} gives
\begin{equation}
|K_{\rho}+1|_n \leq C_n |G_{\rho}-G_0|_n \leq C_n |\rho|_n, 
\end{equation}
which is \eqref{eq_lemmaests1}. (Here the norm is taken on $\overline{U'} \times \Tset$; we use $\overline{U'}$ rather than $U$ so that $K_{\rho}$ and $X_{\rho}$ are controlled along the orbits of the flow starting in $U$, which remain in $U'$ for $\t \in [0,2\pi+\e]$ if $\delta$ is small.)

Note that \eqref{eq_lemmaests2} follows immediately from \eqref{eq_lemmaests1} because
\begin{equation}
|X_{\rho}|_{n} = | \Omega \nabla K_{\rho} |_{n} = | \Omega \nabla (K_{\rho}+1) |_{n} \leq 2 |K_{\rho}+1|_{{n+1}}
\end{equation}
where $\Omega$ is the standard $2 \times 2$ symplectic matrix. 

We now prove \eqref{eq_lemmaests3}. We will use the following integral form of Gronwall's inequality: if $f:[0,2\pi+\e] \to [0,\infty)$ is a continuous function satisfying 
\begin{equation}
f(\t) \leq \a + \beta \int_0^{\t} f(\vartheta) \, d \vartheta
\end{equation}
then
\begin{equation}
f(\t) \leq \a e^{\beta \t}
\end{equation}
for all $\t \in [0,2\pi+\e]$ (this is completely standard; see for example Lemma 2.7 of \cite{teschl2012ordinary}). We use Gronwall's inequality here, rather than absorbing terms into the left-hand side of an estimate, because the constants in the estimates below depend on $n$, whereas $\rho$ is only assumed to be small in a fixed norm.

Now, differentiating the integral equation
\begin{equation}\label{eq_phikrhointegeq}
\phi^{\t}_{K_{\rho}} (x,y;0) = (x,y) + \int_0^{\t} X_{\rho} \left( \phi^{\vartheta}_{K_{\rho}} (x,y;0);\vartheta \right) \, d \vartheta
\end{equation}
with respect to $x,y$ we obtain
\begin{equation}
D \phi^{\t}_{K_{\rho}} (x,y;0) = \mathrm{id} + \int_0^{\t} DX_{\rho} \left( \phi^{\vartheta}_{K_{\rho}} (x,y;0); \vartheta \right)\, D \phi^{\vartheta}_{K_{\rho}} (x,y;0) \, d \vartheta. 
\end{equation}
Therefore Gronwall's inequality implies that 
\begin{equation}
\left| D \phi^{\t}_{K_{\rho}} (x,y;0) \right| \leq e^{\beta (2\pi+\e)} \eqqcolon M
\end{equation}
for all $(x,y) \in U$ and $\t \in [0,2\pi+\e]$, where $\beta = |DX_{\rho}|_0 \leq 1$. This means that $\left| D \phi^{\t}_{K_{\rho}} (x,y;0) \right|$ is bounded in a way that allows us to apply \eqref{eq_lemmahamiltontame2}. 

We first obtain estimates on the $(x,y)$-derivatives of $\phi_{K_{\rho}} - \mathrm{id}$. Indeed, fix some $n \in \Nset_0$ and let
\begin{equation}
f(\t) = \left| \phi_{K_{\rho}}^{\t}(\cdot;0) - \mathrm{id} \right|_{n}
\end{equation}
where on the right-hand side $\t$ is treated as a parameter, and we take the $C^n$ norm only with respect to $x, y$. Differentiating \eqref{eq_phikrhointegeq}, we obtain
\begin{equation}
f(\t) \leq \int_0^{\t} \left| X_{\rho} (\cdot;\vartheta) \circ \phi^{\vartheta}_{K_{\rho}} ( \cdot;0)\right|_{n} \, d\vartheta. 
\end{equation}
By \eqref{eq_lemmahamiltontame2} we have
\begin{equation}
\left| X_{\rho} (\cdot;\vartheta) \circ \phi^{\vartheta}_{K_{\rho}} ( \cdot;0)\right|_{n} \leq C_n \left( |X_{\rho}|_{n} + |X_{\rho}|_{1} \left| \phi^{\vartheta}_{K_{\rho}} (\cdot;0) \right|_{n} \right). 
\end{equation}
Since $| \mathrm{id} |_{n} \leq C_0$ on $U$ we have
\begin{equation}
\left| \phi^{\vartheta}_{K_{\rho}} (\cdot;0) \right|_{n} \leq C_0 + f(\t). 
\end{equation}
Using both $|X_{\rho}|_{1} \leq 1$ and $|X_{\rho}|_{1} \leq |X_{\rho}|_{n}$ we thus find that
\begin{equation}
f(\t) \leq C_n (1+C_0)(2\pi+\e) |X_{\rho}|_{n} + C_n \int_0^{\t} f (\vartheta) \, d \vartheta. 
\end{equation}
Therefore Gronwall's inequality gives
\begin{equation}\label{eq_lemmaflowtamenotimederiv}
\left| \phi_{K_{\rho}}^{\t} (\cdot;0) - \mathrm{id} \right|_{n} = f (\t) \leq C_n (1+C_0)(2\pi+\e) |X_{\rho}|_{n} e^{(2\pi+\e) C_n} = \tilde C_n |X_{\rho}|_{n}
\end{equation}
which is the estimate we require in $(x,y)$-derivatives only. 

We now prove the estimate for all derivatives in $x,y,\t$; indeed, we prove 
\begin{equation}\label{eq_lemmaflowtamevfbound}
\left| \phi_{K_{\rho}} - \mathrm{id} \right|_{n} \leq C_n |X_{\rho}|_{n}
\end{equation}
by induction on $n$. The case $n=0$ is included in \eqref{eq_lemmaflowtamenotimederiv} since we do not take derivatives in $\t$. Suppose $n \geq 1$, and suppose 
\begin{equation}\label{eq_lemmaflowtameindhyp}
\left| \phi_{K_{\rho}} - \mathrm{id} \right|_{{n-1}} \leq C_{n-1} |X_{\rho}|_{{n-1}}. 
\end{equation}
By \eqref{eq_lemmaflowtamenotimederiv} it remains to bound derivatives of the form $\partial_{\t}^k \partial_x^{m_1} \partial_y^{m_2}( \phi_{K_{\rho}} - \mathrm{id})$ where $k \geq 1$ and $k+m_1+m_2 \leq n$. Derivatives of this type are
\begin{equation}
\partial_{\t}^k \partial_x^{m_1} \partial_y^{m_2}( \phi_{K_{\rho}} - \mathrm{id}) = \partial_{\t}^{k-1} \partial_x^{m_1} \partial_y^{m_2} \left( X_{\rho} \circ \phi_{K_{\rho}} \right). 
\end{equation}
The latter is a derivative of order (at most) $n-1$ of $X_{\rho} \circ \phi_{K_{\rho}}$. By \eqref{eq_lemmahamiltontame2} we have
\begin{equation}
|X_{\rho} \circ \phi_{K_{\rho}}|_{{n-1}} \leq C_{n-1} \left( |X_{\rho}|_{{n-1}} + |X_{\rho}|_{1} |\phi_{K_{\rho}}|_{{n-1}} \right).
\end{equation}
Moreover 
\begin{equation}
|\phi_{K_{\rho}}|_{{n-1}} \leq | \mathrm{id} |_{{n-1}} + \left| \phi_{K_{\rho}} - \mathrm{id} \right|_{{n-1}} \leq C_0 + C_{n-1} |X_{\rho}|_{{n-1}}
\end{equation}
by the inductive hypothesis \eqref{eq_lemmaflowtameindhyp}. Therefore
\begin{equation}
\left|\partial_{\t}^k \partial_x^{m_1} \partial_y^{m_2}( \phi_{K_{\rho}} - \mathrm{id}) \right| \leq |X_{\rho} \circ \phi_{K_{\rho}}|_{{n-1}} \leq C_n |X_{\rho}|_{{n-1}} \leq C_n |X_{\rho}|_{n}
\end{equation}
which is \eqref{eq_lemmaflowtamevfbound}. Combining \eqref{eq_lemmaflowtamevfbound} with \eqref{eq_lemmaests2} yields \eqref{eq_lemmaests3}, as required. 
\end{proof}

\begin{remark}
When $\rho$ depends on the parameter $\lambda \in E_k$, the proof of \eqref{eq_lemmaests3} is the same, with the variables $(x,y)$ replaced by $(x,y,\lambda)$ throughout: the integral equation \eqref{eq_phikrhointegeq} holds for each $\lambda$, the inner function in the composition $X_{\rho} \circ \phi_{K_{\rho}}$ is $(x,y,\lambda) \mapsto (\phi^{\vartheta}_{K_{\rho}}(x,y;0),\vartheta,\lambda)$, and the bound on the derivative of $\phi_{K_{\rho}}$ with respect to $(x,y,\lambda)$ follows from Gronwall's inequality applied to the equation obtained by differentiating \eqref{eq_phikrhointegeq} with respect to $(x,y,\lambda)$. 
\end{remark}

Recall the parametrisation $\g_{\rho}(x,y;\t)$ of the $g_{\rho}$-geodesic determined by $x,y$ with the parameter $\t$ from Definition \ref{def_gammarho}. In the following lemma, we bound the difference between these parametrisations for different values of $\rho$. 

\begin{lemma}\label{lemma_arcstame}
There is a positive constant $C_n$ for each $n\in \Nset$ for which
\begin{equation}\label{eq_gammarhominusgamma0}
|\g_{\rho} - \g_0|_{n} \leq C_n | \rho|_{{n+1}}. 
\end{equation}
\end{lemma}

\begin{proof}
Note that $\gamma_{\rho}(x,y;\t)=q(\tilde x, -\tilde y / K_{\rho}(\tilde x, \tilde y;\t),\t)$ where $q(x,\cos i,\t)$ is defined by \eqref{eq_pqdelaunay}. Write $Q(\tilde x, \tilde y, \t,\T) = q(\tilde x, \tilde y/\T,\t)$, and $\Psi_{\rho}(x,y,\t) = (\phi_{K_{\rho}}^{\t}(x,y;0),\t,-K_{\rho} (\phi_{K_{\rho}}^{\t}(x,y;0);\t))$. It follows that $\g_{\rho} = Q \circ \Psi_{\rho}$ and $\Psi_0(x,y,\t)=(x,y,\t,1)$. Note that $Q$ is a fixed function, independent of $\rho$. Then we get 
\begin{equation}\label{eq_PsirhominusPsi0}
|\Psi_{\rho} - \Psi_0|_{n} \leq | \phi_{K_{\rho}} - \id|_{n}  + |(1+K_{\rho}) \circ \phi_{K_{\rho}}|_{n} \leq C_n |\rho|_{{n+1}}
\end{equation}
by \eqref{eq_lemmahamiltontame2}, \eqref{eq_lemmaests1}, and \eqref{eq_lemmaests3}. Now, we can write
\begin{equation}\label{eq_gammarhominusgamma0int}
\g_{\rho} - \g_0 = (\Psi_{\rho} - \Psi_0) \int_0^1 DQ(\Psi_0+t(\Psi_{\rho} - \Psi_0)) \, dt. 
\end{equation}
For all $t \in [0,1]$ we have
\begin{equation}\label{eq_lemmagammarhominusgamma0DQ}
| DQ(\Psi_0+t(\Psi_{\rho} - \Psi_0))|_{0} \leq C_0, \quad | DQ(\Psi_0+t(\Psi_{\rho} - \Psi_0))|_{n} \leq \tilde C_n (1 + |\rho|_{{n+1}})
\end{equation}
by \eqref{eq_lemmahamiltontame2} and \eqref{eq_PsirhominusPsi0}. Applying the $C^n$ norm to \eqref{eq_gammarhominusgamma0int}, and using \eqref{eq_lemmahamiltontame1} and \eqref{eq_lemmagammarhominusgamma0DQ} yields \eqref{eq_gammarhominusgamma0}, as required. 
\end{proof}

Since $K_0 \equiv -1$, we have $X_0=0$ and $\phi_{K_0}=\id$. Therefore, in the terminology of Definition \ref{def_tamefamily} and with the convention described at the beginning of Section \ref{section_theorembrho}, Lemmas \ref{lemma_flowtame} and \ref{lemma_arcstame} say that $K_{\rho}$, $X_{\rho}$, $\phi_{K_{\rho}}$, and $\g_{\rho}$ depend tamely on $\rho$ with losses $0$, $1$, $1$, and $1$ respectively.

\subsubsection{Crossings of Arcs Near Great Circles}

In this section we analyse the crossings of $g_{\rho}$-geodesics for $\rho$ small. First, in the following lemma, we state some important properties of the great circles themselves. 

\begin{lemma}\label{lemma_greatcircs}
The unperturbed great circles $\g_0$ satisfy the following properties. 
\begin{enumerate}[(i)]
\item \label{item_lemmagreatcircs1}
Let $T_0(x,y;\t)=\partial_{\t} \g_0(x,y;\t)$. Then $| T_0|=1$, and $N_0(x,y) = \g_0(x,y;\t) \times T_0(x,y;\t)$ is independent of $\t$. 
\item \label{item_lemmagreatcircs2}
The set $\s_0(x,y,x',y')$ contains exactly two points for all $(x,y), (x',y') \in U$ with $(x,y) \neq (x',y')$, where $\s_0$ is the set defined by \eqref{eq_sigmaset}. In addition, there is a constant $c>0$ such that
\begin{equation}\label{eq_lemmagreatcircssinf}
| \sin \f_0 (q;x,y,x',y')| \geq c |(x,y)-(x',y')|
\end{equation}
for all $q \in \s_0(x,y,x',y')$ and all $(x,y), (x',y') \in U$ with $(x,y) \neq (x',y')$. 
\item \label{item_lemmagreatcircs3}
We have 
\begin{equation}\label{eq_jacobi0}
j_{\a}^0(\t) \coloneqq D_{x,y} \g_0(x,y;\t) \left( \begin{matrix} \cos \a \\ \sin \a\end{matrix}\right) \cdot N_0(x,y) = A(\a,y) \sin (\t - \t_0(\a,y))
\end{equation}
with 
\begin{equation}\label{eq_Aalphayestimates}
\sqrt{1-r_U^2} \leq A(\a,y) \leq \frac{1}{\sqrt{1-r_U^2}}
\end{equation}
where $r_U$ is the radius of $U$. 
\end{enumerate}
\end{lemma}

\begin{proof}
Part (\textit{\ref{item_lemmagreatcircs1}}) of the lemma is immediate, because $\g_0$ is the arclength parametrisation of the great circles, and $\t$ is the arclength parameter (see Section \ref{sec_coordinates}). The independence of $N_0$ from $\t$ is clear, since each great circle lies in a plane. As for (\textit{\ref{item_lemmagreatcircs2}}), write $N=N_0(x,y)$ and $N'=N_0(x',y')$ where $(x,y) \neq (x',y') \in U$. Denote by $P$, $P'$ the planes in which the great circles $\g_0(x,y;[0,2\pi))$ and $\g_0(x',y';[0,2\pi))$ lie, respectively. Obviously $P=P'$ if and only if $(x,y)=(x',y')$ or $\mathcal I (x,y)=(x',y')$, where $\mathcal I (x,y)=(x+\pi,-y)$. The first case is ruled out by assumption, and the second is impossible because $(x,y), (x',y') \in U$ and $\overline U \cap \mathcal I (\overline U) = \emptyset$. Therefore $P \neq P'$, but both $P$ and $P'$ contain the origin, so they meet along a line. The points of intersection of this line with $\S$ are $\pm N \times N' / |N \times N'|$, which are exactly the intersections of the great circles $\g_0(x,y;[0,2\pi))$ and $\g_0(x',y';[0,2\pi))$. It follows that $\s_0(x,y,x',y')$ indeed contains exactly two points. 

Next we prove \eqref{eq_lemmagreatcircssinf}. Write $\f = \f_0 (q;x,y,x',y')$. Since $|\sin \f| = | N \times N'|$, and $|N|, |N'| = 1$, we calculate that $\sin^2 \f = 1-(N \cdot N')^2$, and so
\begin{equation}
| \sin \f| = \frac{1}{2} | N-N'||N+N'|. 
\end{equation}
Since $N=-N'$ if and only if $(x',y')=\mathcal I(x,y)$, and since $\overline U \cap \mathcal I (\overline U) = \emptyset$, there is a constant $c_1>0$ such that $|N+N'| \geq c_1$. Therefore it remains to be proved that there is a constant $c_2 >0$ such that $|N-N'| \geq c_2|(x,y)-(x',y')|$. As was pointed out in Section \ref{sec_coordinates}, $N_0$ is in fact well-defined and injective on all of $\Sigma_0$, and maps it onto $\S$ without the north and south poles. Its inverse is defined by \eqref{eq_normalinverse}. It follows that $N_0^{-1}$ is uniformly Lipschitz on any set bounded away from the poles. Since $U \Subset \Sigma_0$, there is a constant $c_2>0$ such that $| N_0^{-1}(q)-N_0^{-1}(q')| \leq c_2^{-1} |q-q'|$ for all $q, q' \in N_0(U)$. It follows that $|N_0(x,y) - N_0(x',y')| \geq c_2|(x,y)-(x',y')|$ for all $(x,y), (x',y') \in U$, so the proof of (\textit{\ref{item_lemmagreatcircs2}}) is complete. 

The proof of part (\textit{\ref{item_lemmagreatcircs3}}) is a direct computation. By \eqref{eq_qpmunu1} we have $\g_0(x,y;\t)=q(x,y;\t)=\nu \, \cos \t+ \mu \, \sin \t$ where $\nu$ and $\mu$ are defined by \eqref{eq_nodes}. Differentiating \eqref{eq_nodes} with respect to $x,y$ we find that
\begin{equation}\label{eq_muderivs}
\frac{\partial \mu}{\partial x} = (-y  \cos x, -y  \sin x, 0), \quad \frac{\partial \mu}{\partial y} = \left(-  \sin x,   \cos x, -\frac{y}{\sqrt{1-y^2}}\right)
\end{equation}
and
\begin{equation}\label{eq_nuderivs}
\frac{\partial \nu}{\partial x} = (- \sin x,  \cos x, 0), \quad \frac{\partial \nu}{\partial y} = (0,  0, 0). 
\end{equation}
We have
\begin{equation}
M \coloneqq D_{x,y} \g_0(x,y;\t) \left( \begin{matrix} \cos \a \\ \sin \a\end{matrix}\right) = \cos \a \cos \t \, \frac{\partial \nu}{\partial x} + \cos \a \sin \t \, \frac{\partial \mu}{\partial x} + \sin \a \sin \t \, \frac{\partial \mu}{\partial y}. 
\end{equation}
Now, \eqref{eq_normal}, \eqref{eq_muderivs}, and \eqref{eq_nuderivs} imply that
\begin{equation}
\frac{\partial \nu}{\partial x} \cdot N_0 = - \sqrt{1-y^2}, \quad \frac{\partial \mu}{\partial x} \cdot N_0 = 0, \quad \frac{\partial \mu}{\partial y} \cdot N_0 = -\frac{1}{\sqrt{1-y^2}}. 
\end{equation}
It follows that
\begin{equation}
j_{\a}^0(\t) = M \cdot N_0 = - \sqrt{1-y^2} \, \cos \a \, \cos \t - \frac{1}{\sqrt{1-y^2}} \, \sin \a \, \sin \t. 
\end{equation}
Now, any expression of the form $a \cos \t + b \sin \t$ can be written in the form $A \, \sin(\t-\t_0)$ with $A=\sqrt{a^2+b^2}$, where $\t_0$ is determined by the equations $A \cos \t_0 =b$ and $A \sin \t_0 = -a$. Therefore, in this case, we obtain \eqref{eq_jacobi0}, with the constant $A$ satisfying 
\begin{equation}
A^2 = \frac{1}{1-y^2} \sin^2 \a + (1-y^2) \, \cos^2 \a 
\end{equation}
from which we obtain the estimates \eqref{eq_Aalphayestimates}, as required. 
\end{proof}

Next we study the crossings of perturbed arcs; that is, the points $(x,y;\t) \neq (x',y';\t')$ for which $\g_{\rho}(x,y;\t) = \g_{\rho}(x',y';\t')$. This is crucial in understanding the behaviour of the kernel $k_{\rho}$. We must consider two different cases separately: the case where $(x,y)$ is close to $(x',y')$, and the case where they are farther apart. The first case is considered in Lemma \ref{lemma_neardiagonal}, and the second in Lemma \ref{lemma_offdiagonal}. 

We now fix the constants and the modified arcs used in this section. Fix an open disc $U_0$ such that $\operatorname{supp} \psi_0 \subset U_0 \Subset U$. The function $\chi$ vanishes on a neighbourhood of the closure of the set $\frak B$ defined by \eqref{eq_badset}, and $\g_0(x,y;0)=\nu(x) \in \frak B$ for $(x,y) \in U$. Since $\g_0$ is uniformly continuous, there are $\delta_1>0$ and $\eta_1>0$ such that $\chi(q)=0$ whenever $|q-\g_0(x,y;\t)|<\eta_1$ for some $(x,y) \in \overline{U}$ and $\t \in \Tset$ with $|\t| \leq 3\delta_1$. Define
\begin{equation}\label{eq_Jintsdef}
J_0 = [2\delta_1, 2\pi-2\delta_1] \subset J_1 =[\delta_1,2\pi-\delta_1].
\end{equation}
Fix a function $\zeta_1 \in C^{\infty}(\Tset)$ such that $0 \leq \zeta_1 \leq 1$, $\zeta_1 \equiv 1$ on $J_1$, and $\zeta_1 \equiv 0$ on $[-\frac{\delta_1}{2},\frac{\delta_1}{2}]$. Denote by $\Pi(v)=v/|v|$ the radial projection of $\R^3 \setminus \{0\}$ onto $\S$. For $(x,y) \in \overline{U}$ and $\t \in \Tset$ we define the \emph{modified arcs}
\begin{equation}\label{eq_hatgammadef}
\hat \g_{\rho}(x,y;\t) = \Pi \left( \g_0(x,y;\t) + \zeta_1(\t) \left( \g_{\rho}(x,y;\t) - \g_0(x,y;\t) \right) \right), 
\end{equation}
where $\g_{\rho}(x,y;\t)$ is evaluated with $\t \in [\frac{\delta_1}{2},2\pi-\frac{\delta_1}{2}]$ whenever $\zeta_1(\t) \neq 0$. Thus $\hat \g_{\rho}(x,y;\cdot)$ is a closed curve on $\S$ that agrees with the $g_{\rho}$-geodesic arc $\g_{\rho}(x,y;\cdot)$ on $J_1$, and with the great circle $\g_0(x,y;\cdot)$ near $\t=0$. We write
\begin{equation}
T_{\rho} = \frac{\partial_{\t} \hat \g_{\rho}}{|\partial_{\t} \hat\g_{\rho}|}, \quad N_{\rho} = \hat\g_{\rho} \times T_{\rho}. 
\end{equation}
Note that $\hat\g_0=\g_0$, so that at $\rho=0$ these definitions of $T_0$ and $N_0$ agree with those of Lemma \ref{lemma_greatcircs}. 

\begin{lemma}\label{lemma_hatarcs}
If $\delta>0$ is sufficiently small then the following hold for all $(x,y) \in \overline{U}$. 
\begin{enumerate}[(i)]
\item \label{item_hatarcs1}
$\hat \g_{\rho}$ is a well-defined smooth function on $\overline{U} \times \Tset$ taking values in $\S$, and $\hat\g_{\rho}(x,y;\t)=\g_{\rho}(x,y;\t)$ for $\t \in J_1$. For each $(x,y,\t)$ the vectors $\hat\g_{\rho}$, $T_{\rho}$, $N_{\rho}$ form an orthonormal basis of $\R^3$. 
\item \label{item_hatarcs2}
$\hat\g_{\rho}$ depends tamely on $\rho$ with loss $1$, and $T_{\rho}$ and $N_{\rho}$ depend tamely on $\rho$ with loss $2$. 
\item \label{item_hatarcs3}
$\chi(\hat\g_{\rho}(x,y;\t))=0$ for all $\t \in \Tset \setminus J_0$, and $\chi(\g_{\rho}(x,y;\t))=0$ for all $\t \in [0,2\pi] \setminus J_0$. 
\item \label{item_hatarcs4}
For all $\t,\t' \in \Tset$ we have $|\hat\g_{\rho}(x,y;\t)-\hat\g_{\rho}(x,y;\t')| \geq \frac{1}{\pi} |\t-\t'|$, where $|\t-\t'| \in [0,\pi]$ denotes the distance in $\Tset$. In particular $\hat\g_{\rho}(x,y;\cdot)$ is injective. 
\end{enumerate}
\end{lemma}

\begin{proof}
Write $h_{\rho} = \g_0 + \zeta_1 (\g_{\rho}-\g_0)$. By Lemma \ref{lemma_arcstame}, $|h_{\rho}-\g_0|_n \leq C_n |\rho|_{n+1}$, so $h_{\rho}$ depends tamely on $\rho$ with loss $1$, and $|h_{\rho}| \geq 1 - |\g_{\rho}-\g_0|_0 \geq \frac{1}{2}$ for $\delta$ small. The same lower bound holds on the segments between $\g_0$ and $h_{\rho}$, since $|\g_0|=1$. Therefore part (\textit{\ref{item_tameclosure2}}) of Lemma \ref{lemma_tameclosure}, applied to the fixed function $\Pi$ on the set $\{\frac{1}{2} \leq |v| \leq 2\}$ as explained \new{in Remark \ref{remark_fixedfunctions}}, implies that $\hat\g_{\rho} = \Pi \circ h_{\rho}$ depends tamely on $\rho$ with loss $1$. If $\t \in J_1$ then $h_{\rho} = \g_{\rho} \in \S$, so $\hat\g_{\rho}=\g_{\rho}$ there. By part (\textit{\ref{item_tameclosure3}}) of Lemma \ref{lemma_tameclosure}, $\partial_{\t} \hat\g_{\rho}$ depends tamely on $\rho$ with loss $2$. Since $|\partial_{\t}\g_0|=1$, the same argument with $\Pi$ shows that $T_{\rho}$ depends tamely on $\rho$ with loss $2$, and part (\textit{\ref{item_tameclosure1}}) of Lemma \ref{lemma_tameclosure} gives the same for $N_{\rho}$. Since $|\hat\g_{\rho}|=1$ we have $\partial_{\t}\hat\g_{\rho} \cdot \hat\g_{\rho}=0$, so $\hat\g_{\rho}$ and $T_{\rho}$ are orthonormal, and so $\hat\g_{\rho}$, $T_{\rho}$, $N_{\rho}$ form an orthonormal basis. This proves parts (\textit{\ref{item_hatarcs1}}) and (\textit{\ref{item_hatarcs2}}). 

If $\t \in \Tset \setminus J_0$, or $\t \in [0,2\pi] \setminus J_0$, then $|\t| < 2\delta_1$ as an element of $\Tset$. Since $|\hat\g_{\rho}-\g_0|_0$ and $|\g_{\rho}-\g_0|_0$ are at most $C\delta<\eta_1$, part (\textit{\ref{item_hatarcs3}}) follows from the choice of $\delta_1$ and $\eta_1$. 

As for part (\textit{\ref{item_hatarcs4}}), since $\g_0(x,y;\cdot)$ is the arclength parametrisation of a great circle, $|\g_0(x,y;\t)-\g_0(x,y;\t')| = 2 |\sin \frac{\t-\t'}{2}| \geq \frac{2}{\pi}|\t-\t'|$. Moreover $|(\hat\g_{\rho}-\g_0)(x,y;\t) - (\hat\g_{\rho}-\g_0)(x,y;\t')| \leq |\hat\g_{\rho}-\g_0|_1 |\t-\t'| \leq \frac{1}{\pi} |\t-\t'|$ if $\delta$ is small, by part (\textit{\ref{item_hatarcs2}}). Part (\textit{\ref{item_hatarcs4}}) follows. 
\end{proof}

The following lemma expresses the kernel $k_{\rho}$ in terms of the modified arcs. 

\begin{lemma}\label{lemma_kernelhat}
Let $(x,y),(x',y') \in \overline{U}$ with $(x,y) \neq (x',y')$, and denote by $\mathcal C_{\rho}(x,y,x',y')$ the set of $(\t,\t') \in \Tset^2$ such that $\hat\g_{\rho}(x,y;\t)=\hat\g_{\rho}(x',y';\t')$ and $\chi(\hat\g_{\rho}(x,y;\t)) \neq 0$. If $\delta$ is sufficiently small then $\mathcal C_{\rho}(x,y,x',y') \subset J_0^2$, the map $(\t,\t') \mapsto \hat\g_{\rho}(x,y;\t)$ is a bijection from $\mathcal C_{\rho}(x,y,x',y')$ onto the set of $q \in \s_{\rho}(x,y,x',y')$ with $\chi(q) \neq 0$, and 
\begin{equation}\label{eq_kernelhat}
k_{\rho}(x,y,x',y') = \psi_0(x,y) \, \psi_0(x',y') \sum_{(\t,\t') \in \mathcal C_{\rho}(x,y,x',y')} \frac{\chi(\hat\g_{\rho}(x,y;\t))}{|T_{\rho}(x',y';\t') \cdot N_{\rho}(x,y;\t)|}, 
\end{equation}
where $\s_{\rho}$ and $k_{\rho}$ are defined in Theorem \ref{theorem_normalop}. 
\end{lemma}

\begin{proof}
Let $(\t,\t') \in \mathcal C_{\rho}(x,y,x',y')$ and $q=\hat\g_{\rho}(x,y;\t)=\hat\g_{\rho}(x',y';\t')$. Since $\chi(q) \neq 0$, part (\textit{\ref{item_hatarcs3}}) of Lemma \ref{lemma_hatarcs}, applied at $(x,y)$ and at $(x',y')$, implies that $\t,\t' \in J_0$. Part (\textit{\ref{item_hatarcs1}}) of Lemma \ref{lemma_hatarcs} implies that $q=\g_{\rho}(x,y;\t)=\g_{\rho}(x',y';\t')$, so $q \in \s_{\rho}(x,y,x',y')$. Conversely, if $q \in \s_{\rho}(x,y,x',y')$ with $\chi(q)\neq0$ then $q=\g_{\rho}(x,y;\t)=\g_{\rho}(x',y';\t')$ with $\t,\t' \in [0,2\pi)$, and part (\textit{\ref{item_hatarcs3}}) of Lemma \ref{lemma_hatarcs} implies $\t,\t' \in J_0$, so $(\t,\t') \in \mathcal C_{\rho}(x,y,x',y')$. Injectivity of the map follows from part (\textit{\ref{item_hatarcs4}}) of Lemma \ref{lemma_hatarcs}: $q$ determines $\t$ and $\t'$. Finally, since $J_0$ is contained in the interior of $J_1$, $\hat\g_{\rho}$ agrees with $\g_{\rho}$ in neighbourhoods of $\t$ and $\t'$, so $T_{\rho}(x,y;\t)$ and $T_{\rho}(x',y';\t')$ are the unit tangent vectors at $q$ of the two geodesic arcs, and $N_{\rho}(x,y;\t)=q \times T_{\rho}(x,y;\t)$ is a unit normal to the first arc in $T_q\S$. Therefore $|\sin \f_{\rho}(q;x,y,x',y')| = |T_{\rho}(x',y';\t') \cdot N_{\rho}(x,y;\t)|$, and \eqref{eq_kernelhat} follows from \eqref{eq_normalkernel}. 
\end{proof}

We first consider $(x',y')$ close to $(x,y)$. Let $r_1>0$ be sufficiently small; it will be fixed in the proof of Lemma \ref{lemma_neardiagonal}, and we assume from the outset that $r_1$ is less than the distance from $U_0$ to the boundary of $U$. Let $C_1=|\g_0|_1+1$, so that $|\hat\g_{\rho}|_1 \leq C_1$ for $\delta$ small, and let $\varrho_0 = \max\{ \pi C_1, 2C_1\}$. To reduce clutter we write
\begin{equation}
\tilde \s_{\rho}(x,y,r,\a) = \s_{\rho}(x,y,x+r\cos \a,y+r\sin\a), \quad \tilde \f_{\rho}(q;x,y,r,\a) = \f_{\rho}(q;x,y,x+r\cos \a,y+r\sin\a)
\end{equation}
where $\s_{\rho}$ and $\f_{\rho}$ are defined in Theorem \ref{theorem_normalop}. Denote by $P$ the compact domain $\overline{U_0} \times [0,r_1] \times \Tset$, whose points we denote by $p=(x,y,r,\a)$. For $p \in P$, $\t \in \Tset$, and $\varrho \in \R$ define 
\begin{equation}\label{eq_W0W1}
W_0(p,\t,\varrho) = (x,y;\t), \quad W_1(p,\t,\varrho) = (x+r\cos\a,y+r\sin\a;\t+r\varrho), 
\end{equation}
both of which take values in $\overline{U} \times \Tset$. In addition we define
\begin{align}\label{Frhotildearhotildedefs}
\begin{dcases}
\widetilde{\mathcal F}_{\rho} (x,y,r,\a,\t,\varrho) ={}& \int_0^1 \partial_r (\hat\g_{\rho} \circ W_1 - \hat\g_{\rho} \circ W_0)(x,y,rt,\a,\t,\varrho) \, dt \\
 \tilde a_{\rho} (x,y,r,\a,\t,\varrho) ={}& \int_0^1 \partial_r (T_{\rho} \circ W_1 - T_{\rho} \circ W_0)(x,y,rt,\a,\t,\varrho) \, dt
\end{dcases}
\end{align}
so that 
\begin{equation}\label{eq_Ftildeatilde}
r \widetilde{\mathcal F}_{\rho} = \hat\g_{\rho} \circ W_1 - \hat\g_{\rho} \circ W_0, \quad r \tilde a_{\rho} = T_{\rho} \circ W_1 - T_{\rho} \circ W_0. 
\end{equation}
Finally, we put
\begin{equation}\label{eq_Frhoarhodef}
\mathcal{F}_{\rho} = \left( \widetilde{\mathcal{F}}_{\rho} \cdot (N_{\rho} \circ W_0), \widetilde{\mathcal{F}}_{\rho} \cdot (T_{\rho} \circ W_0) \right), \quad a_{\rho} = \tilde a_{\rho} \cdot (N_{\rho} \circ W_0), 
\end{equation}
so that $\mathcal F_{\rho}$ and $a_{\rho}$ are smooth $\R^2$-valued and real-valued functions respectively on $P \times \Tset \times \R$. Recall from Lemma \ref{lemma_greatcircs} that $j^0_{\a}(\t) = A(\a,y) \sin(\t-\t_0(\a,y))$, where we suppress the dependence of $j^0_{\a}$ on $(x,y)$. Define also 
\begin{equation}
k_{\a}(\t) = D_{x,y} \g_0(x,y;\t) \left( \begin{matrix} \cos \a \\ \sin \a\end{matrix}\right) \cdot T_0(x,y;\t), 
\end{equation}
and note that $|k_{\a}(\t)| \leq |\g_0|_1 < C_1$. 

\begin{lemma}\label{lemma_neardiagonal}
If $r_1>0$ and $\delta>0$ are sufficiently small then the following hold. 
\begin{enumerate}[(a)]
\item \label{item_neardiagonala}
Let $p=(x,y,r,\a) \in P$ with $r>0$, and $(\t,\t') \in \Tset^2$ with $\hat\g_{\rho}(x,y;\t) = \hat\g_{\rho}(x+r\cos\a,y+r\sin\a;\t')$. Then there is exactly one $\varrho \in [-\varrho_0,\varrho_0]$ such that $\t'=\t+r \varrho$. 
\item \label{item_neardiagonalb}
Let $p=(x,y,r,\a) \in P$ with $r>0$, $\t \in \Tset$, and $\varrho \in [-\varrho_0,\varrho_0]$. Then $\hat\g_{\rho}(x,y;\t)=\hat\g_{\rho}(x+r\cos\a,y+r\sin\a;\t+r\varrho)$ if and only if $\mathcal F_{\rho}(p,\t,\varrho)=0$. 
\item \label{item_neardiagonalc}
$\mathcal F_{\rho}$ and $a_{\rho}$, considered as functions on $P \times \Tset \times [-\varrho_0,\varrho_0]$, depend tamely on $\rho$ with losses $2$ and $3$ respectively. 
\item \label{item_neardiagonald}
There are functions $w_1^{\rho}, w_2^{\rho} \in C^{\infty}(P,\Tset \times [-\varrho_0,\varrho_0])$, depending tamely on $\rho$ with loss $2$, such that for each $p \in P$ the zeros of $\mathcal F_{\rho}(p,\cdot)$ in $\Tset \times [-\varrho_0,\varrho_0]$ are exactly the two distinct points $w_1^{\rho}(p)$ and $w_2^{\rho}(p)$. Moreover, at $r=0$ and $\rho=0$ we have
\begin{equation}\label{eq_neardiagzeros0}
w_1^0(x,y,0,\a) = (\t_0(\a,y),-k_{\a}(\t_0(\a,y))), \quad w_2^0(x,y,0,\a) = (\t_0(\a,y)+\pi,-k_{\a}(\t_0(\a,y)+\pi)). 
\end{equation}
\item \label{item_neardiagonale}
For all $p \in P$ and $i=1,2$ we have $|a_{\rho}(p,w_i^{\rho}(p))| \geq \frac{1}{2} \sqrt{1-r_U^2}$, and $|a_0(x,y,0,\a,w_i^0(x,y,0,\a))|=A(\a,y)$. If $r>0$, $w_i^{\rho}(p)=(\t,\varrho)$, and $q=\hat\g_{\rho}(x,y;\t)$ satisfies $\chi(q) \neq 0$, then $q \in \tilde \s_{\rho}(x,y,r,\a)$ and 
\begin{equation}\label{eq_sinraformula}
|\sin \tilde\f_{\rho}(q;x,y,r,\a)| = r \, |a_{\rho}(p,w_i^{\rho}(p))|. 
\end{equation}
\end{enumerate}
\end{lemma}

\begin{proof}
For part (\textit{\ref{item_neardiagonala}}), write $x'=x+r\cos\a$ and $y'=y+r\sin\a$. By part (\textit{\ref{item_hatarcs4}}) of Lemma \ref{lemma_hatarcs}, 
\begin{equation}
|\t-\t'| \leq \pi \left| \hat\g_{\rho}(x,y;\t) - \hat\g_{\rho}(x,y;\t')\right| = \pi \left| \hat\g_{\rho}(x',y';\t') - \hat\g_{\rho}(x,y;\t')\right| \leq \pi C_1 r. 
\end{equation}
Therefore $\t'=\t+r\varrho$ with $|\varrho| \leq \pi C_1 \leq \varrho_0$. Any other $\varrho'$ with $\t'=\t+r\varrho'$ satisfies $|\varrho-\varrho'| \geq \frac{2\pi}{r} \geq \frac{2\pi}{r_1}>2\varrho_0$ for $r_1$ small, so $\varrho$ is unique. 

As for part (\textit{\ref{item_neardiagonalb}}), by \eqref{eq_Ftildeatilde} the equation $\hat\g_{\rho}(x,y;\t)=\hat\g_{\rho}(x',y';\t+r\varrho)$ holds if and only if $\widetilde{\mathcal F}_{\rho}(p,\t,\varrho)=0$, which implies $\mathcal F_{\rho}(p,\t,\varrho)=0$. Conversely, if $\mathcal F_{\rho}(p,\t,\varrho)=0$ then $\widetilde{\mathcal F}_{\rho}$ is orthogonal to $N_{\rho} \circ W_0$ and $T_{\rho} \circ W_0$, so by part (\textit{\ref{item_hatarcs1}}) of Lemma \ref{lemma_hatarcs} we have $\widetilde{\mathcal F}_{\rho} = \mu \, \hat\g_{\rho} \circ W_0$ for some $\mu \in \R$. Then $\hat\g_{\rho} \circ W_1 = (1+r\mu) \hat\g_{\rho} \circ W_0$, and since both are unit vectors, $\hat\g_{\rho} \circ W_1 = \pm \hat\g_{\rho} \circ W_0$. The minus sign is impossible since $|\hat\g_{\rho} \circ W_1 - \hat\g_{\rho} \circ W_0| \leq C_1 r (1+\varrho_0) < 2$ for $r_1$ small. 

For part (\textit{\ref{item_neardiagonalc}}), note that $\partial_r(\hat\g_{\rho} \circ W_0)=0$ and 
\begin{equation}
\partial_r(\hat\g_{\rho} \circ W_1)(x,y,rt,\a,\t,\varrho) = \left( D\hat\g_{\rho} \circ W_1(x,y,rt,\a,\t,\varrho) \right) (\cos\a,\sin\a,\varrho), 
\end{equation}
where $D \hat\g_{\rho}$ is the derivative with respect to $(x,y,\t)$; similarly for $T_{\rho}$. Since $(x,y,r,\a,\t,\varrho,t) \mapsto W_1(x,y,rt,\a,\t,\varrho)$ is a fixed smooth map, and $D\hat\g_{\rho}$ and $DT_{\rho}$ depend tamely on $\rho$ with losses $2$ and $3$ by Lemma \ref{lemma_hatarcs} and part (\textit{\ref{item_tameclosure3}}) of Lemma \ref{lemma_tameclosure}, Lemma \ref{lemma_tameclosure} implies that the integrands in \eqref{Frhotildearhotildedefs} depend tamely on $\rho$ with losses $2$ and $3$, as functions of $(x,y,r,\a,\t,\varrho,t)$. Integration with respect to $t \in [0,1]$ does not increase the $C^n$ norms, so $\widetilde{\mathcal F}_{\rho}$ and $\tilde a_{\rho}$ depend tamely on $\rho$ with losses $2$ and $3$. Part (\textit{\ref{item_neardiagonalc}}) now follows from \eqref{eq_Frhoarhodef} and Lemma \ref{lemma_tameclosure}. 

Next we prove part (\textit{\ref{item_neardiagonald}}). \new{At} $r=0$ and $\rho=0$ we have
\begin{equation}\label{eq_F0jacobi}
\mathcal{F}_0(x,y,0,\a,\t,\varrho) = \left( j_{\a}^0(\t), k_{\a}(\t) + \varrho \right). 
\end{equation}
Indeed, by \eqref{Frhotildearhotildedefs}, $\widetilde{\mathcal{F}}_0(x,y,0,\a,\t,\varrho) = D_{x,y} \g_0(x,y;\t) (\cos \a, \sin \a) + T_0(x,y;\t) \, \varrho$, and \eqref{eq_F0jacobi} follows from \eqref{eq_Frhoarhodef} and the definition \eqref{eq_jacobi0} of $j^0_{\a}$, since $T_0 \cdot N_0=0$. Define $\mathcal F^*(p,\t,\varrho) = \mathcal F_0(x,y,0,\a,\t,\varrho)$, which does not depend on $r$, and let $w_1^*(p)$ and $w_2^*(p)$ be the right-hand sides of \eqref{eq_neardiagzeros0}. Since $A(\a,y)>0$, these are smooth functions of $p$, and they are exactly the zeros of $\mathcal F^*(p,\cdot)$ in $\Tset \times [-\varrho_0,\varrho_0]$, because $j^0_{\a}$ vanishes only at $\t_0(\a,y)$ and $\t_0(\a,y)+\pi$, and $|k_{\a}|<\varrho_0$. Moreover
\begin{equation}
D_{\t,\varrho} \mathcal F^* = \left(
\begin{matrix}
\partial_{\t} j_{\a}^0 & 0 \\
\partial_{\t} k_{\a} & 1
\end{matrix}
\right)
\end{equation}
has determinant $\partial_{\t} j^0_{\a} = \pm A(\a,y) \neq 0$ at $w_i^*(p)$. 

First we consider the case $\rho=0$. Lemma \ref{lemma_implicit} applies to $\mathcal F^*$ and each of $w_1^*$, $w_2^*$, with $Z=P$ and $W=\Tset \times \R$; let $\kappa$ and $\e_1$ be the corresponding constants. Since $\mathcal F_0$ is a fixed smooth function and $\mathcal F_0 - \mathcal F^*$ vanishes at $r=0$, we have $|\mathcal F_0-\mathcal F^*|_0 + |D_{\t,\varrho}(\mathcal F_0-\mathcal F^*)|_0 \leq C r_1$, where the norms are taken on $P \times \Tset \times [-2\varrho_0,2\varrho_0]$. By compactness there is $c>0$ such that $|\mathcal F^*(p,w)| \geq c$ whenever $w \in \Tset \times [-\varrho_0,\varrho_0]$ and $|w-w_i^*(p)| \geq \kappa$ for $i=1,2$. Choose $r_1$ so small that $C r_1 < \min \{\e_1,c\}$, and so that the previous parts of the lemma hold. Part (\textit{\ref{item_implicita}}) of Lemma \ref{lemma_implicit} gives smooth functions $w_1^0, w_2^0$ on $P$ such that $w_i^0(p)$ is the only zero of $\mathcal F_0(p,\cdot)$ with $|w-w_i^*(p)| \leq \kappa$, and such that $D_{\t,\varrho}\mathcal F_0(p,w_i^0(p))$ is invertible. Since $|\mathcal F_0-\mathcal F^*|_0<c$, $\mathcal F_0(p,\cdot)$ has no other zeros in $\Tset \times [-\varrho_0,\varrho_0]$. When $r=0$ we have $\mathcal F_0=\mathcal F^*$, so $w_i^0=w_i^*$ there, which is \eqref{eq_neardiagzeros0}. Since $|w_1^*(p)-w_2^*(p)| \geq \pi > 2\kappa$, the two zeros are distinct. Moreover, since $|k_{\a}| \leq C_1-1 \leq \varrho_0-1$, and $|w_i^0-w_i^*|_0 \leq C r_1$ by part (\textit{\ref{item_implicita}}) of Lemma \ref{lemma_implicit}, we have $w_i^0(p) \in \Tset \times [-\varrho_0+\frac{1}{2},\varrho_0-\frac{1}{2}]$ if $r_1$ is small. 

Now we consider the case of general $\rho$. Lemma \ref{lemma_implicit} applies to $\mathcal F_0$ and each of $w_1^0$, $w_2^0$, with $Z=P$ (or $Z=P \times E_k$ in the presence of the parameter $\lambda$) and $\kappa_0=\frac{1}{2}$; let $\kappa' \leq \frac{1}{2}$ and $\e_1'$ be the corresponding constants, so that the zeros $w_i^{\rho}(p)$ found below lie in $\Tset \times [-\varrho_0,\varrho_0]$. By compactness, there is $c'>0$ such that $|\mathcal F_0(p,w)| \geq c'$ whenever $w \in \Tset \times [-\varrho_0,\varrho_0]$ and $|w-w_i^0(p)| \geq \kappa'$ for $i=1,2$. By part (\textit{\ref{item_neardiagonalc}}), $|\mathcal F_{\rho}-\mathcal F_0|_2 \leq C|\rho|_4 \leq C\delta$. Therefore, if $\delta$ is sufficiently small, $|\mathcal F_{\rho}-\mathcal F_0|_2 \leq \e_1'$ and $|\mathcal F_{\rho}-\mathcal F_0|_0<c'$, and Lemma \ref{lemma_implicit} gives smooth functions $w_i^{\rho}$ on $P$ such that $w_i^{\rho}(p)$ is the only zero of $\mathcal F_{\rho}(p,\cdot)$ with $|w-w_i^0(p)| \leq \kappa'$, and $|w_i^{\rho}-w_i^0|_n \leq C_n |\mathcal F_{\rho}-\mathcal F_0|_n \leq C_n |\rho|_{n+2}$. Thus $w_i^{\rho}$ depends tamely on $\rho$ with loss $2$. Since $|\mathcal F_{\rho}-\mathcal F_0|_0<c'$, $\mathcal F_{\rho}(p,\cdot)$ has no other zeros in $\Tset \times [-\varrho_0,\varrho_0]$. This proves part (\textit{\ref{item_neardiagonald}}). 

Finally we prove part (\textit{\ref{item_neardiagonale}}). By \eqref{Frhotildearhotildedefs} and \eqref{eq_Frhoarhodef}, 
\begin{equation}
a_0(x,y,0,\a,\t,\varrho) = \left( D_{x,y} T_0(x,y;\t) \left( \begin{matrix} \cos \a \\ \sin \a\end{matrix}\right) + \partial_{\t} T_0(x,y;\t) \, \varrho\right) \cdot N_0(x,y) = \partial_{\t} j_{\a}^0(\t)
\end{equation}
\sloppy because $\partial_{\t} T_0=-\g_0$ is orthogonal to $N_0$, and $N_0$ does not depend on $\t$ (so that $\partial_{\t} j^0_{\a} = \partial_{\t} (D_{x,y}\g_0 (\cos\a,\sin\a)) \cdot N_0 = D_{x,y} T_0 (\cos\a,\sin\a) \cdot N_0$). Therefore $|a_0(x,y,0,\a,w_i^*)| = |\partial_{\t} j_{\a}^0(\t_0(\a,y)+(i-1)\pi)|=A(\a,y) \geq \sqrt{1-r_U^2}$ by \eqref{eq_Aalphayestimates}, which, by \eqref{eq_neardiagzeros0}, is the second claim. Moreover 
\begin{equation}
|a_{\rho}(p,w_i^{\rho}(p)) - a_0(x,y,0,\a,w_i^*(p))| \leq |a_{\rho}-a_0|_0 + |a_0|_1 \left( r + |w_i^{\rho}-w_i^0|_0 + |w_i^0-w_i^*|_0 \right) \leq C(\delta+r_1), 
\end{equation}
which is at most $\frac{1}{2}\sqrt{1-r_U^2}$ if $\delta$ and $r_1$ are small. This gives the lower bound on $|a_{\rho}(p,w_i^{\rho}(p))|$. Now suppose $r>0$, let $w_i^{\rho}(p)=(\t,\varrho)$, write $\t'=\t+r\varrho$, and suppose $q=\hat\g_{\rho}(x,y;\t)$ satisfies $\chi(q) \neq 0$. By part (\textit{\ref{item_neardiagonalb}}), $q=\hat\g_{\rho}(x',y';\t')$, so $(\t,\t') \in \mathcal C_{\rho}(x,y,x',y')$ and, by Lemma \ref{lemma_kernelhat} and its proof, $q \in \tilde\s_{\rho}(x,y,r,\a)$ and
\begin{equation}
|\sin \tilde \f_{\rho}(q;x,y,r,\a)| = |T_{\rho}(x',y';\t') \cdot N_{\rho}(x,y;\t)| = \left| \left( T_{\rho} \circ W_1 - T_{\rho} \circ W_0 \right) \cdot N_{\rho} \circ W_0 \right| = r |a_{\rho}(p,\t,\varrho)|, 
\end{equation}
where we have used $T_{\rho} \cdot N_{\rho}=0$, \eqref{eq_Ftildeatilde}, and \eqref{eq_Frhoarhodef}. This is \eqref{eq_sinraformula}. 
\end{proof}

Next we study the crossings of arcs away from the diagonal $(x,y)=(x',y')$. Let $Q,Q' \subset \overline{U}$ be closed discs such that $|(x,y)-(x',y')| \geq \frac{r_1}{8}$ for all $(x,y) \in Q$ and $(x',y') \in Q'$, and define $\widetilde{\G}_{\rho}, \G_{\rho}$ on $Q \times Q' \times \Tset^2$ by 
\begin{equation}
\widetilde{\G}_{\rho}(x,y,x',y';\t,\t') = \hat\g_{\rho}(x',y';\t')-\hat\g_{\rho}(x,y;\t)
\end{equation}
and
\begin{equation}
\G_{\rho}(x,y,x',y';\t,\t') = \left( \widetilde{\G}_{\rho}(x,y,x',y';\t,\t') \cdot N_{\rho}(x,y;\t), \widetilde{\G}_{\rho}(x,y,x',y';\t,\t') \cdot T_{\rho}(x,y;\t) \right). 
\end{equation}
Obviously zeros of $\widetilde{\G}_{\rho}$ correspond to crossings of the closed curves $\hat\g_{\rho}(x,y;\cdot)$ and $\hat\g_{\rho}(x',y';\cdot)$. However $\G_{\rho}$ is more useful for the implicit function theorem, since it takes values in $\R^2$. We also write
\begin{equation}
\mathcal S_{\rho}(x,y,x',y';\t,\t') = T_{\rho}(x',y';\t') \cdot N_{\rho}(x,y;\t). 
\end{equation}

\begin{lemma}\label{lemma_offdiagonal}
\sloppy If $\delta>0$ is sufficiently small then there are functions $v_1^{\rho},v_2^{\rho} \in C^{\infty}(Q \times Q',\Tset^2)$ depending tamely on $\rho$ with loss $2$, and $\tilde c>0$, such that for each $(x,y,x',y') \in Q \times Q'$ the zeros of $\widetilde{\G}_{\rho}(x,y,x',y';\cdot)$ are exactly the two distinct points $v_1^{\rho}(x,y,x',y')$ and $v_2^{\rho}(x,y,x',y')$, and $|\mathcal S_{\rho}(x,y,x',y';v_i^{\rho}(x,y,x',y'))| \geq \tilde c$ for $i=1,2$. Moreover $\G_{\rho}$ and $\mathcal S_{\rho}$ depend tamely on $\rho$ with loss $2$. 
\end{lemma}

\begin{proof}
By Lemma \ref{lemma_hatarcs} and Lemma \ref{lemma_tameclosure}, $\widetilde \G_{\rho}$ depends tamely on $\rho$ with loss $1$, and $\G_{\rho}$ and $\mathcal S_{\rho}$ depend tamely on $\rho$ with loss $2$. Let $(x,y,x',y') \in Q \times Q'$. By Lemma \ref{lemma_greatcircs}, the great circles $\g_0(x,y;\cdot)$ and $\g_0(x',y';\cdot)$ meet at exactly two points $\pm q^*$, where $q^*=N \times N'/|N \times N'|$ with $N=N_0(x,y)$ and $N'=N_0(x',y')$. Since $\g_0(x,y;\cdot)$ is the arclength parametrisation of a great circle, there are unique $\t_1^*, \t_2^* \in \Tset$ such that $\g_0(x,y;\t_i^*)=(-1)^{i+1} q^*$, and these depend smoothly on $(x,y,x',y')$ (indeed $\t \mapsto \g_0(x,y;\t)$ is a diffeomorphism onto its image, and $q^*$ depends smoothly on $(x,y,x',y')$ because $N \times N' \neq 0$). Similarly for $\t_1'^*, \t_2'^*$. Thus the zeros of $\widetilde \G_0(x,y,x',y';\cdot)$ are exactly $v_i^*=(\t_i^*,\t_i'^*)$, $i=1,2$, which are smooth functions on $Q \times Q'$ with $|v_1^*-v_2^*| \geq \pi$. They are zeros of $\G_0$, and by direct computation 
\begin{equation}
D_{\t,\t'} \G_0(x,y,x',y';v_i^*) = \left(
\begin{matrix}
0 & \pm \sin \f_0(q;x,y,x',y') \\
-1 & \pm \cos \f_0(q;x,y,x',y')
\end{matrix}
\right)
\end{equation}
where $q=(-1)^{i+1}q^*$, and where the signs come from the orientation of $\f_0$. Since $|(x,y)-(x',y')| \geq \frac{r_1}{8}$ on $Q \times Q'$, part (\textit{\ref{item_lemmagreatcircs2}}) of Lemma \ref{lemma_greatcircs} gives $|\det D_{\t,\t'} \G_0| = |\sin \f_0| \geq \frac{c r_1}{8} \eqqcolon 2\tilde c$ at $v_i^*$. In particular, $|\mathcal S_0(x,y,x',y';v_i^*)| = |\sin \f_0| \geq 2\tilde c$. 

Therefore Lemma \ref{lemma_implicit} applies to $\G_0$ and each of $v_1^*$, $v_2^*$ (with $Z=Q \times Q'$, or $Q \times Q' \times E_k$, and $W=\Tset^2$). Let $\kappa$ and $\e_1$ be the corresponding constants; decreasing $\kappa$ we may assume $\kappa \leq \frac{1}{2C_1}$. If $\delta$ is small then $|\G_{\rho}-\G_0|_2 \leq C|\rho|_4 \leq \e_1$, so there are smooth functions $v_i^{\rho}$ such that $v_i^{\rho}(x,y,x',y')$ is the only zero of $\G_{\rho}(x,y,x',y';\cdot)$ within distance $\kappa$ of $v_i^*(x,y,x',y')$, and $|v_i^{\rho}-v_i^*|_n \leq C_n |\G_{\rho}-\G_0|_n \leq C_n |\rho|_{n+2}$. Since $\widetilde \G_0$ vanishes at $v_i^*$ we have $|\widetilde \G_{\rho}(v_i^{\rho})| \leq |\widetilde \G_{\rho}-\widetilde\G_0|_0 + |\widetilde \G_0|_1 |v_i^{\rho}-v_i^*| \leq C\delta + 2C_1\kappa<2$, where we have suppressed the variables $(x,y,x',y')$. Since $\G_{\rho}(v_i^{\rho})=0$, $\widetilde\G_{\rho}(v_i^{\rho})$ is parallel to $\hat\g_{\rho}(x,y;\t)$ by part (\textit{\ref{item_hatarcs1}}) of Lemma \ref{lemma_hatarcs}, so as in the proof of part (\textit{\ref{item_neardiagonalb}}) of Lemma \ref{lemma_neardiagonal}, $|\widetilde \G_{\rho}(v_i^{\rho})| \in \{0,2\}$; hence $\widetilde \G_{\rho}(v_i^{\rho})=0$. Conversely, by compactness there is $c'>0$ such that $|\widetilde \G_0(x,y,x',y';v)| \geq c'$ whenever $|v-v_i^*(x,y,x',y')| \geq \kappa$ for $i=1,2$. If $\delta$ is small then $|\widetilde\G_{\rho}-\widetilde\G_0|_0<c'$, so every zero of $\widetilde\G_{\rho}(x,y,x',y';\cdot)$ lies within distance $\kappa$ of $v_1^*$ or $v_2^*$; since it is also a zero of $\G_{\rho}$, it equals $v_1^{\rho}$ or $v_2^{\rho}$. The two zeros are distinct since $|v_1^*-v_2^*| \geq \pi > 2\kappa$. Finally, $|\mathcal S_{\rho}(v_i^{\rho}) - \mathcal S_0(v_i^*)| \leq |\mathcal S_{\rho}-\mathcal S_0|_0 + |\mathcal S_0|_1 |v_i^{\rho}-v_i^*|_0 \leq C\delta \leq \tilde c$ for $\delta$ small, which gives $|\mathcal S_{\rho}(v_i^{\rho})| \geq \tilde c$. 
\end{proof}

\subsubsection{Proof of Part (\textit{\ref{item_tame1i}}) of Theorem \ref{theorem_tame1}}

We first combine Lemmas \ref{lemma_kernelhat}, \ref{lemma_neardiagonal}, and \ref{lemma_offdiagonal} to obtain formulas for $b_{\rho}$. Define
\begin{equation}
\Psi_0(x,y,r,\a) = \psi_0(x,y) \, \psi_0(x+r\cos\a,y+r\sin\a). 
\end{equation}

\begin{lemma}\label{lemma_brhoformula}
Let $r_1$ and $\delta$ be as in Lemma \ref{lemma_neardiagonal}, and let $w_i^{\rho}=(\t_i^{\rho},\varrho_i^{\rho})$, $i=1,2$, be the functions given by part (\textit{\ref{item_neardiagonald}}) of that lemma. 
\begin{enumerate}[(i)]
\item \label{item_brhoformula1}
For all $(x,y) \in \overline{U_0}$, $r \in (0,r_1]$, and $\a \in \Tset$ we have 
\begin{equation}\label{eq_brhonear}
b_{\rho}(x,y,r,\a) = \Psi_0(x,y,r,\a) \sum_{i=1}^2 \frac{\chi \left( \hat\g_{\rho}\left(x,y;\t_i^{\rho}(x,y,r,\a)\right)\right)}{\left|a_{\rho}\left(x,y,r,\a,w_i^{\rho}(x,y,r,\a)\right)\right|}. 
\end{equation}
The right-hand side of \eqref{eq_brhonear} is a smooth function on $P=\overline{U_0} \times [0,r_1] \times \Tset$, and so $b_{\rho}$ extends smoothly to $r=0$. 
\item \label{item_brhoformula2}
For $(x,y) \in U$ we have
\begin{equation}\label{eq_b0r0}
b_0(x,y,0,\a) = \psi_0(x,y)^2 \, \frac{\chi(\g_0(x,y;\t_0(\a,y)))+\chi(-\g_0(x,y;\t_0(\a,y)))}{A(\a,y)}, 
\end{equation}
where $A(\a,y)$ and $\t_0(\a,y)$ are as in Lemma \ref{lemma_greatcircs}. 
\item \label{item_brhoformula3}
Let $Q,Q'$ and $v_i^{\rho}=(\t_i^{\rho},\t_i'^{\rho})$ be as in Lemma \ref{lemma_offdiagonal}. For all $(x,y,x',y') \in Q \times Q'$ we have
\begin{equation}\label{eq_krhofar}
k_{\rho}(x,y,x',y') = \psi_0(x,y) \, \psi_0(x',y') \sum_{i=1}^2 \frac{\chi \left( \hat\g_{\rho}\left(x,y;\t_i^{\rho}(x,y,x',y')\right)\right)}{\left|\mathcal S_{\rho}\left(x,y,x',y';v_i^{\rho}(x,y,x',y')\right)\right|}. 
\end{equation}
\end{enumerate}
\end{lemma}

\begin{proof}
For part (\textit{\ref{item_brhoformula1}}), let $(x,y) \in \overline{U_0}$, $r \in (0,r_1]$, $\a \in \Tset$, and write $p=(x,y,r,\a)$, $x'=x+r\cos\a$, $y'=y+r\sin\a$. By parts (\textit{\ref{item_neardiagonala}}), (\textit{\ref{item_neardiagonalb}}), and (\textit{\ref{item_neardiagonald}}) of Lemma \ref{lemma_neardiagonal}, the map $(\t,\varrho) \mapsto (\t,\t+r\varrho)$ is a bijection from $\{w_1^{\rho}(p),w_2^{\rho}(p)\}$ onto the set of $(\t,\t') \in \Tset^2$ with $\hat\g_{\rho}(x,y;\t)=\hat\g_{\rho}(x',y';\t')$. Therefore, by \eqref{eq_krhosingularity}, Lemma \ref{lemma_kernelhat}, and part (\textit{\ref{item_neardiagonale}}) of Lemma \ref{lemma_neardiagonal}, 
\begin{equation}
b_{\rho}(p) = r k_{\rho}(x,y,x',y') = \Psi_0(p) \sum_{i=1}^2 \frac{r \, \chi(\hat\g_{\rho}(x,y;\t_i^{\rho}(p)))}{r \, |a_{\rho}(p,w_i^{\rho}(p))|}
\end{equation}
where the terms with $\chi(\hat\g_{\rho}(x,y;\t_i^{\rho}(p)))=0$ contribute nothing to either side. This is \eqref{eq_brhonear}. The right-hand side is smooth on $P$ because $w_i^{\rho}$, $a_{\rho}$, and $\hat\g_{\rho}$ are smooth, and $|a_{\rho}(p,w_i^{\rho}(p))| \geq \frac{1}{2}\sqrt{1-r_U^2}$ by part (\textit{\ref{item_neardiagonale}}) of Lemma \ref{lemma_neardiagonal}. 

For part (\textit{\ref{item_brhoformula2}}), set $\rho=0$ and $r=0$ in \eqref{eq_brhonear}. By \eqref{eq_neardiagzeros0}, $\t_1^0=\t_0(\a,y)$ and $\t_2^0=\t_0(\a,y)+\pi$, and $\hat\g_0(x,y;\t_0+\pi)=\g_0(x,y;\t_0+\pi)=-\g_0(x,y;\t_0)$. By part (\textit{\ref{item_neardiagonale}}) of Lemma \ref{lemma_neardiagonal}, $|a_0(x,y,0,\a,w_i^0)|=A(\a,y)$. Since $\Psi_0(x,y,0,\a)=\psi_0(x,y)^2$, \eqref{eq_b0r0} follows for $(x,y) \in \overline{U_0}$; for $(x,y) \in U \setminus \overline{U_0}$ both sides vanish. 

Part (\textit{\ref{item_brhoformula3}}) follows directly from Lemma \ref{lemma_kernelhat} and Lemma \ref{lemma_offdiagonal}, since the set $\mathcal C_{\rho}(x,y,x',y')$ consists of those $v_i^{\rho}(x,y,x',y')$ for which $\chi(\hat\g_{\rho}(x,y;\t_i^{\rho}))\neq 0$. 
\end{proof}

\begin{proof}[Proof of part (\textit{\ref{item_tame1i}}) of Theorem \ref{theorem_tame1}]
Let $r_1$ and $\delta$ be as in Lemmas \ref{lemma_neardiagonal} and \ref{lemma_offdiagonal}, decreased if necessary so that all the lemmas of this section hold. Fix a function $\zeta_2 \in C^{\infty}([0,\infty))$ such that $0 \leq \zeta_2 \leq 1$, $\zeta_2 \equiv 1$ on $[0,\frac{r_1}{2}]$, and $\zeta_2 \equiv 0$ on $[r_1,\infty)$. Write
\begin{equation}
b_{\rho} = b_{\rho}^{\textrm{near}} + b_{\rho}^{\textrm{far}}, \quad b_{\rho}^{\textrm{near}}(x,y,r,\a) = \zeta_2(r) \, b_{\rho}(x,y,r,\a), \quad b_{\rho}^{\textrm{far}}(x,y,r,\a) = (1-\zeta_2(r)) \, b_{\rho}(x,y,r,\a). 
\end{equation}
Recall that $b_{\rho}(x,y,r,\a)=0$ unless $(x,y)$ and $(x+r\cos\a,y+r\sin\a)$ belong to $\operatorname{supp} \psi_0 \subset U_0$. 

First consider $b_{\rho}^{\textrm{near}}$, which vanishes for $r \geq r_1$, and for $(x,y) \notin \operatorname{supp}\psi_0$. On $P$ it is given by $\zeta_2(r)$ times the right-hand side of \eqref{eq_brhonear}. By Lemmas \ref{lemma_hatarcs} and \ref{lemma_neardiagonal}, $\hat\g_{\rho}$ and $w_i^{\rho}$ depend tamely on $\rho$ with losses $1$ and $2$, so part (\textit{\ref{item_tameclosure2}}) of Lemma \ref{lemma_tameclosure}, applied first with the inner function $p \mapsto (x,y;\t_i^{\rho}(p))$ and then with the fixed outer function $\chi$, implies that $\chi(\hat\g_{\rho}(x,y;\t_i^{\rho}))$ depends tamely on $\rho$ with loss $2$. Similarly, since $a_{\rho}$ depends tamely on $\rho$ with loss $3$, $a_{\rho}(p,w_i^{\rho}(p))$ depends tamely on $\rho$ with loss $3$; here the segments between $w_i^0(p)$ and $w_i^{\rho}(p)$ lie in $\Tset \times [-\varrho_0,\varrho_0]$ by the proof of Lemma \ref{lemma_neardiagonal}. Applying part (\textit{\ref{item_tameclosure2}}) of Lemma \ref{lemma_tameclosure} with the fixed function $s \mapsto 1/|s|$ on the set $\{ |s| \geq \frac{1}{4}\sqrt{1-r_U^2}\}$ \new{(see Remark \ref{remark_fixedfunctions})} (which contains the segments between $a_0(p,w_i^0(p))$ and $a_{\rho}(p,w_i^{\rho}(p))$ when $\delta$ is small, by the proof of part (\textit{\ref{item_neardiagonale}}) of Lemma \ref{lemma_neardiagonal}), and then part (\textit{\ref{item_tameclosure1}}) of the same lemma, we see that the restriction of $b_{\rho}^{\textrm{near}}$ to $P$ depends tamely on $\rho$ with loss $3$. Since $b_{\rho}^{\textrm{near}}$ vanishes for $(x,y)$ in a neighbourhood of $\Tset^2 \setminus U_0$ and for $r \geq r_1$, its $C^n$ norms on $\Tset^2 \times [0,r_0] \times \Tset$ equal those on $P$, so $b_{\rho}^{\textrm{near}}$ depends tamely on $\rho$ with loss $3$, as a function on $\Tset^2 \times [0,r_0] \times \Tset$. 

Now consider $b_{\rho}^{\textrm{far}}$, which vanishes for $r \leq \frac{r_1}{2}$. Let $\Lambda$ be the set of $(x,y,x',y') \in \overline{U_0}^2$ such that $|(x,y)-(x',y')| \geq \frac{r_1}{4}$. Since $\Lambda$ is compact and disjoint from the diagonal, it is covered by finitely many sets of the form $Q \times Q'$, where $Q,Q' \subset U$ are closed discs such that $|(x,y)-(x',y')| \geq \frac{r_1}{8}$ on $Q \times Q'$. By Lemmas \ref{lemma_offdiagonal} and \ref{lemma_tameclosure}, and part (\textit{\ref{item_brhoformula3}}) of Lemma \ref{lemma_brhoformula}, the restriction of $k_{\rho}$ to each of these sets depends tamely on $\rho$ with loss $2$ (the argument is the same as for $b_{\rho}^{\textrm{near}}$, using the lower bound $|\mathcal S_{\rho}(v_i^{\rho})| \geq \tilde c$). Since there are finitely many such sets, $|k_{\rho}-k_0|_{C^n(\Lambda)} \leq C_n |\rho|_{n+2}$, where $|\cdot|_{C^n(\Lambda)}$ denotes the supremum over $\Lambda$ of all partial derivatives of order at most $n$. Now 
\begin{equation}
b_{\rho}^{\textrm{far}}(x,y,r,\a) = (1-\zeta_2(r)) \, r \, k_{\rho}(x,y,x+r\cos\a,y+r\sin\a), 
\end{equation}
and if this is nonzero then $(x,y,x+r\cos\a,y+r\sin\a) \in \Lambda$. Since $(x,y,r,\a) \mapsto (x,y,x+r\cos\a,y+r\sin\a)$ is a fixed smooth map, the chain rule shows that each partial derivative of $b_{\rho}^{\textrm{far}}-b_0^{\textrm{far}}$ of order at most $n$ is a linear combination, with bounded smooth coefficients independent of $\rho$, of partial derivatives of $k_{\rho}-k_0$ of order at most $n$ evaluated on $\Lambda$. Therefore $|b_{\rho}^{\textrm{far}}-b_0^{\textrm{far}}|_n \leq C_n |\rho|_{n+2}$, so $b_{\rho}^{\textrm{far}}$ depends tamely on $\rho$ with loss $2$. 

It follows that $b_{\rho}$ extends to a smooth function on $\Tset^2 \times [0,r_0] \times \Tset$ which depends tamely on $\rho$ with loss $3$. With $k=0$ this gives \eqref{eq_tame1bests1}. Let $\delta_0=\delta$, where we decrease $\delta$ if necessary so that the results of Section \ref{sec_tamePhi} also hold. Then Lemma \ref{lemma_smoothtame}, with $s=3$, implies that $\rho \mapsto b_{\rho}$ is smooth tame on $\Ucal_0 = \Ucal_{\delta_0}$, and \eqref{eq_smoothtameests} with $k=1$ and $\delta'=\frac{\delta_0}{2}$ gives \eqref{eq_tame1bests2}. 
\end{proof}

\subsection{Tame Estimates on $\Phi$}\label{sec_tamePhi}

In this section we prove part (\textit{\ref{item_tame1ii}}) of Theorem \ref{theorem_tame1}. We continue to use the convention described at the beginning of Section \ref{section_theorembrho}. Recall from \eqref{eq_returnmap0} that the return map is given by $F_{\rho}(x,y) = \phi^{2\pi}_{K_{\rho}}(x,y;0)$ for $(x,y) \in U$. Denote by $r_D$ the radius of $D$. Fix $\kappa_0 \in (0,1)$ such that the closed disc $D_1$ of radius $r_D+\kappa_0$ centred at the origin is contained in $U$. 

\begin{lemma}\label{lemma_returnmaptame}
We have the following. 
\begin{enumerate}[(i)]
\item \label{item_returnmaptame1}
The return map $F_{\rho}$, considered as a function on $D_1$, depends tamely on $\rho$ with loss $1$. 
\item \label{item_returnmaptame2}
The function $\upsilon_{F_{\rho}}$, defined in Lemma \ref{lemma_genfun} and considered as a function on $D$, depends tamely on $\rho$ with loss $1$. 
\end{enumerate}
\end{lemma}

\begin{proof}
Since $K_0 \equiv -1$ we have $F_0=\id$. By \eqref{eq_lemmaests3} we have $|F_{\rho}-\id|_n \leq |\phi_{K_{\rho}}-\id|_n \leq C_n |\rho|_{n+1}$, which is part (\textit{\ref{item_returnmaptame1}}). 

As for part (\textit{\ref{item_returnmaptame2}}), write $F_{\rho}=(F_{\rho,1},F_{\rho,2})$, and define 
\begin{equation}
G_{\rho}(x,\bar y,\upsilon) = F_{\rho,2}(x,\upsilon) - \bar y
\end{equation}
for $(x,\bar y) \in D$ and $|\upsilon-\bar y| \leq \kappa_0$, so that $(x,\upsilon) \in D_1$. When $\rho=0$ we have $G_0(x,\bar y,\upsilon) = \upsilon - \bar y$, whose zero is $w_0(x,\bar y) = \bar y$, and $\partial_{\upsilon} G_0=1$. By part (\textit{\ref{item_returnmaptame1}}) and \eqref{eq_lemmahamiltontame2} we have $|G_{\rho}-G_0|_n \leq C_n |F_{\rho}-\id|_n \leq C_n |\rho|_{n+1}$. Therefore, if $\delta$ is sufficiently small, Lemma \ref{lemma_implicit} applies (with $Z=D$, or $Z=D \times E_k$ in the presence of the parameter $\lambda$, and $W=\R$), and gives a function $\upsilon_{\rho}=w_{G_{\rho}}$ such that $F_{\rho,2}(x,\upsilon_{\rho}(x,\bar y))=\bar y$ for all $(x,\bar y) \in D$, and $|\upsilon_{\rho}-\bar y|_n \leq C_n |\rho|_{n+1}$. By the definition of $\Upsilon_{F_{\rho}}^{-1}$ in Lemma \ref{lemma_genfun}, we have $\Upsilon_{F_{\rho}}^{-1}(x,\upsilon_{\rho}(x,\bar y))=(x,\bar y)$. Since $\Upsilon_{F_{\rho}}^{-1}$ is injective, it follows that $\upsilon_{\rho}=\upsilon_{F_{\rho}}$ on $D$. Since $\upsilon_{F_0}(x,\bar y)=\bar y$, this proves part (\textit{\ref{item_returnmaptame2}}). 
\end{proof}

\begin{proof}[Proof of part (\textit{\ref{item_tame1ii}}) of Theorem \ref{theorem_tame1}]
By Lemma \ref{lemma_genfun} and the definition \eqref{eq_Phidef} of $\Phi$ we have $\Phi(\rho)=S_{\rho}$, where 
\begin{equation}\label{eq_Srhotame}
S_{\rho}(x,\bar y) = \int_0^x \upsilon_{F_{\rho}}(s,0) \, ds + \int_0^{\bar y} h_{\rho}(x,t) \, dt, \quad h_{\rho}(x,t) = F_{\rho,1}(x,\upsilon_{F_{\rho}}(x,t))-x
\end{equation}
for $(x,\bar y) \in D$. Note that the integrals in \eqref{eq_Srhotame} are over segments contained in $D$, since $D$ is a disc centred at the origin. When $\rho=0$ we have $\upsilon_{F_0}(x,\bar y)=\bar y$ and $F_{0,1}(x,y)=x$, so $h_0=0$ and $S_0=0$. 

We claim that $h_{\rho}$ depends tamely on $\rho$ with loss $1$. Indeed, $h_{\rho}=f_{\rho} \circ g_{\rho}$, where $f_{\rho}(x,y) = F_{\rho,1}(x,y)-x$ for $(x,y) \in D_1$ and $g_{\rho}(x,t)=(x,\upsilon_{F_{\rho}}(x,t))$ for $(x,t) \in D$. By Lemma \ref{lemma_returnmaptame}, $f_{\rho}$ and $g_{\rho}$ depend tamely on $\rho$ with loss $1$. Moreover $g_0(x,t)=(x,t)$, and by the proof of Lemma \ref{lemma_returnmaptame} we have $|\upsilon_{F_{\rho}}(x,t)-t| < \kappa_0$, so the segment between $g_0(x,t)$ and $g_{\rho}(x,t)$ is contained in $D_1$. The claim thus follows from part (\textit{\ref{item_tameclosure2}}) of Lemma \ref{lemma_tameclosure}. 

For a function $h$ on $D$ (possibly depending on the parameter $\lambda$) define 
\begin{equation}
I_1 h (x,\bar y) = \int_0^x h(s,0) \, ds, \quad I_2 h (x,\bar y) = \int_0^{\bar y} h(x,t) \, dt. 
\end{equation}
Then $\partial_x I_1 h (x,\bar y) = h(x,0)$, $\partial_{\bar y} I_1 h=0$, $\partial_{\bar y} I_2 h (x,\bar y) = h(x,\bar y)$, and the derivatives of $I_1h$ with respect to $\lambda$, and of $I_2 h$ with respect to $x$ and $\lambda$, may be taken under the integral sign. It follows that every partial derivative of $I_j h$ of order $m \geq 1$ is either a partial derivative of $h$ of order $m-1$ evaluated at $(x,0)$ or at $(x,\bar y)$, or $I_j$ applied to a partial derivative of $h$ of order $m$. Therefore $|I_j h|_n \leq (1+r_D) |h|_n$ for $j=1,2$ and all $n \in \Nset_0$. Since $S_{\rho} = I_1(\upsilon_{F_{\rho}}-\upsilon_{F_0}) + I_2 h_{\rho}$ (recall $\upsilon_{F_0}(s,0)=0$), Lemma \ref{lemma_returnmaptame} and the claim imply
\begin{equation}
|S_{\rho}-S_0|_n = |S_{\rho}|_n \leq C_n \left( |\upsilon_{F_{\rho}}-\upsilon_{F_0}|_n + |h_{\rho}|_n \right) \leq C_n |\rho|_{n+1}. 
\end{equation}
Thus $S_{\rho}$ depends tamely on $\rho$ with loss $1$, and so Lemma \ref{lemma_smoothtame} implies that $\Phi: \Ucal_{\delta} \to C^{\infty}(D)$ is smooth tame. The map $\Phi$ takes values in the closed subspace $C^{\infty}_0(D)$ of $C^{\infty}(D)$, whose grading is the restriction of that of $C^{\infty}(D)$, and so do its derivatives, which are limits of difference quotients. The constant $\delta_0$ of Theorem \ref{theorem_tame1} is chosen so that $\delta_0 \leq \delta$, where $\delta$ is as in this section. Since $\Ucal \subset \Ucal_0 \subset \Ucal_{\delta}$, it follows that $\Phi: \Ucal \to C^{\infty}_0(D)$ is smooth tame. 
\end{proof}

\section{Analysis of $\A_{\rho}$}\label{sec_Arho}

In Section \ref{sec_Arhointro} we introduced the operator $\A_{\rho}$, whose invertibility would imply the existence of a right inverse of $L_{\rho}$. The following is the main result of this section. 

\begin{theorem}\label{theorem_Arho}
The operator $\A_{\rho} : H^{\s}(\Tset^2) \to H^{\s+1}(\Tset^2)$ defined by \eqref{eq_Arhodef} is an isomorphism for all $\s \geq -1$, and all $\rho \in \Ucal$\new{, where $\Ucal \subset \{ \rho \in C^{\infty}(\S) : |\rho|_{11} \leq \delta\}$ with $\delta>0$ as in Lemma \ref{lemma_Neumann}}.
\end{theorem}

The strategy of the proof is first to invert $\A_0$ and then to use the Neumann series to invert $\A_{\rho}$ for $\rho \in \Ucal$.

\subsection{Injectivity of $\A_0$}

In this section we use the spherical geometry and the Funk transform to establish the injectivity of $\A_0$, which is the content of the following proposition. 

\begin{proposition}\label{prop_A0inj}
If $u \in C^{\infty}(\Tset^2)$ such that $\A_0u=0$ then $u=0$. 
\end{proposition}

In the following lemma we use the usual inner product on $L^2(\Tset^2)$, which we denote by 
\begin{equation}\label{eq_L2ip}
\langle u,v \rangle = \int_{\Tset^2} u(x,y) \, \overline{v(x,y)} \, dx \, dy. 
\end{equation}
In general since we work with real-valued functions the complex conjugate is not necessary; however we will need it when we apply Parseval's theorem in the proof of Lemma \ref{lemma_L2ip}, which establishes symmetry and positive semi-definiteness of $\A_0$ with respect to the $L^2$ inner product. Recall moreover that $H^{-\s}(\Tset^2)$ is the dual space of $H^{\s}(\Tset^2)$, so the inner product \eqref{eq_L2ip} extends continuously to $H^{\s}(\Tset^2) \times H^{-\s}(\Tset^2)$. 

\begin{lemma}\label{lemma_L2ip}
For $u,v \in C^{\infty}(\Tset^2)$ we have
\begin{equation}\label{eq_A0L2}
\langle \A_0u,v\rangle = \int_{\S} \chi \cdot L_0^* \left( \psi_0 \cdot u \right) \, L_0^* \left( \psi_0 \cdot v \right) \, \dvol_0 + (2\pi)^2 \sum_{k \in \Z^2} \langle k \rangle^{-1} \widehat{\psi_1 \cdot u} (k) \, \new{\overline{\widehat{\psi_1 \cdot v} (k)}}. 
\end{equation}
In particular $\langle \A_0 u,v \rangle=\langle \A_0 v,u \rangle$ and $\langle \A_0u,v\rangle \geq 0$. Both of these statements extend to $u \in H^{\s}(\Tset^2)$ and $v \in H^{-\s-1}(\Tset^2)$.
\end{lemma}

\begin{proof}
Since $\A_0=\N_0+\psi_1 \B \psi_1$, we consider $\langle \N_0u,v\rangle$ and $\langle \psi_1 \cdot \B (\psi_1 \cdot u),v\rangle$ separately. Write $\eta=\chi \cdot L_0^*(\psi_0 \cdot u)$, so that $\N_0u=\psi_0 \cdot L_0 \eta$. Then
\begin{equation}
\langle \N_0u,v\rangle = \int_U L_0 \eta(x,y) \, (\psi_0 \cdot v)(x,y) \, dx \, dy = \int_{\S} \eta \, L_0^*(\psi_0 \cdot v) \, \dvol_0 = \int_{\S} \chi \cdot L_0^* (\psi_0 \cdot u) \, L_0^*(\psi_0 \cdot v) \, \dvol_0 
\end{equation}
where we have used Lemma \ref{lemma_adjoint}. On the other hand we have 
\begin{equation}
\langle \psi_1 \cdot \B (\psi_1 \cdot u), v \rangle = \langle \B ( \psi_1 \cdot u), \psi_1 \cdot v \rangle = (2\pi)^2 \sum_{k \in \Z^2} \langle k \rangle^{-1} \widehat{\psi_1 \cdot u} (k) \, \new{\overline{\widehat{\psi_1 \cdot v} (k)}}
\end{equation}
by Parseval's theorem. The last two equations together imply \eqref{eq_A0L2}, from which follow immediately the statements regarding symmetry and positivity. If $ u \in H^{\s}(\Tset^2)$ then $\A_0u \in  H^{\s+1}(\Tset^2)$ by \eqref{eq_Arhodef}. Then the inner product $\langle \A_0u,v\rangle$ extends continuously to $u \in H^{\s}(\Tset^2)$ and $v \in H^{-\s-1}(\Tset^2)$, and the statements regarding symmetry and positivity follow from denseness. 
\end{proof}

Recall that the \emph{Funk transform} sends a function $f$ of $\S$ to a another function $\mathscr F f$ that returns the average value of $f$ over the great circles of $\S$. More precisely, for $q \in \S$ we denote by $\mathcal C(q)$ the great circle perpendicular to $q$; that is, $\mathcal C(q)$ is the intersection of $\S$ with the plane perpendicular to $q$ passing through the origin. Then the Funk transform sends $f \in C^0(\S)$ to
\begin{equation}\label{eq_funk}
\mathscr F f (q) = \int_{q' \in \mathcal C(q)} f(q') \, ds(q')
\end{equation}
where $s$ is the arclength parameter on $\mathcal C(q)$. This bears resemblance to the adjoint of $L_{\rho}$; the following lemma formalises this. Recall in Section \ref{sec_coordinates} we defined the ascending node $\nu(x)$ and the normalised ascending momentum $\mu(x,y)$ of the unit speed geodesic defined by $(x,y)$. We recall from \eqref{eq_normal} that $N_0(x,y)=\nu(x) \times \mu(x,y)$ is unit normal to the plane of the geodesic defined by $(x,y)$. 

\begin{lemma}\label{lemma_adjointfunk}
For $u \in C^{\infty}_c(U)$ there is a well-defined function $h \in C^{\infty}(\S)$ such that $h(N_0(x,y))=u(x,y)$ if $(x,y) \in U$, and $h=0$ otherwise. Moreover
\begin{equation}\label{eq_adjointfunk}
L_0^*u = -\mathscr F h
\end{equation}
where the Funk transform $\mathscr F h$ of $h$ is defined by \eqref{eq_funk}. 
\end{lemma}

\begin{proof}
The existence and smoothness of $h$ is clear, since the restriction of $N_0$ to $U$ is a diffeomorphism onto its image. Indeed, recall $\nu(x)=(\cos x, \sin x,0)$ and $\mu(x,y)=(-y \sin x, y \cos x, \sqrt{1-y^2})$. Then $N_0(x,y)=(\sqrt{1-y^2} \,\sin x, \new{-}\sqrt{1-y^2} \,\cos x, y)$. This is clearly smooth since $|y|<1$ on $U$. Moreover it is invertible with smooth inverse \new{given by \eqref{eq_normalinverse}.} We thus define $h=u \circ N_0^{-1}$, so $h \in C^{\infty}(\S)$. As for \eqref{eq_adjointfunk}, if $\beta_0(p,q)=(x,y) \in \operatorname{supp} u \subset U$, then $N_0(x,y)=q \times p$. It follows that
\begin{equation}
u(\beta_0(p,q)) = u(x,y) = h(N_0(x,y)\new{)} = h(q \times p). 
\end{equation}
Therefore
\begin{equation}
L_0^* u (q) = - \int_{|p|_{g_0}=1} h(q \times p) \, dp = - \mathscr F h(q)
\end{equation}
as required. 
\end{proof}

The following lemma recounts some basic facts about the Funk transform that we will use in the proof of Proposition \ref{prop_A0inj}. 

\begin{lemma}[Funk's Theorem]\label{lemma_funk}
The Funk transform annihilates odd functions. It is linear, and sends even functions to even functions. In fact, it is invertible on the space of even functions.
\end{lemma}

\begin{proof}
The original proof can be found in \cite{funk1913flachen,funk1915geometrische}. See Theorem 1.17 in §III of \cite{helgason2011integral} for a modern proof. In fact, Theorem 1.22 in §III of \cite{helgason2011integral} even contains an explicit formula for the inverse; however it is not required in this work. 
\end{proof}

\begin{proof}[Proof of Proposition \ref{prop_A0inj}.]
Suppose $u \in C^{\infty}(\Tset^2)$ such that $\A_0u=0$. By \eqref{eq_A0L2} of Lemma \ref{lemma_L2ip} we have
\begin{equation}
0 = \langle \A_0u,u\rangle = \int_{\S} \chi \cdot L_0^* \left( \psi_0 \cdot u \right)^2 \, \dvol_0 + (2\pi)^2 \sum_{k \in \Z^2} \langle k \rangle^{-1} \left|\widehat{\psi_1 \cdot u} (k) \right|^2
\end{equation}
which implies that 
\begin{equation}\label{eq_chiadjpsiu0}
\chi \cdot L_0^*(\psi_0 \cdot u) = 0 = \psi_1 \cdot u. 
\end{equation}
We claim in fact that $f \coloneqq L_0^*(\psi_0 \cdot u) \equiv 0$. Note that $f$ is an even function of $\S$ by Lemmas \ref{lemma_adjointfunk} and \ref{lemma_funk}. Let $q \in \S$. By the construction of $\chi$ we have $\chi(q)+\chi(-q)>0$. Therefore either $\chi(q)>0$ or $\chi(-q)>0$, or both. If $\chi(q)>0$ then $f(q)=0$ since $\chi \cdot f \equiv 0$. On the other hand, if $\chi(-q)>0$ then $f(-q)=0$. But $f$ is even so $f(q) = f(-q)=0$ in this case too. Thus $f$ vanishes identically, as claimed. 

Lemma \ref{lemma_adjointfunk} implies that there is a function $h\in C^{\infty}(\S)$ such that $h \circ N_0 = \psi_0 \cdot u$. Since $L_0^*(\psi_0 \cdot u) \equiv 0$, Lemma \ref{lemma_adjointfunk} also implies that $\mathscr F h=0$. Therefore $h$ is an odd function by Lemma \ref{lemma_funk}. Define $\mathcal I(x,y) = (x+\pi,-y)$. It can be checked by direct computation that $N_0 \circ \mathcal I = -N_0$. Since $U$ is a disc of radius less than 1 centred at $(x,y)=(0,0)$ we have $\mathcal I (x,y) \notin U$ for all $(x,y) \in U$. Now, $\psi_0 \cdot u$ is supported inside $U$ since $\psi_0$ is, so $(\psi_0 \cdot u) (x,y)=0$ if $(x,y) \notin U$. If $(x,y) \in U$ then $\mathcal I (x,y) \notin U$ and we have
\begin{equation}
(\psi_0 \cdot u) (x,y)=h(N_0(x,y))=-h(-N_0(x,y)) = -h(N_0(x+\pi,-y)) = -(\psi_0 \cdot u)(x+\pi,-y)=0,
\end{equation}
so $\psi_0 \cdot u \equiv 0$. 

We have thus established that $\psi_0 \cdot u \equiv 0$, and also $\psi_1 \cdot u \equiv 0$ by \eqref{eq_chiadjpsiu0}. Since $\psi_0+\psi_1>0$ by construction we have $u=0$, as required. 
\end{proof}

\subsection{Abstract Operators on $\Tset^2$}

For a (complex- or real-valued) function $q$ defined on $\Tset^2 \times \Z^2$ or $\Tset^2 \times \R^2$ we define the operator $\L(q)$ on the space of smooth functions on $\Tset^2$ by 
\begin{equation}\label{eq_abop}
\L(q)u(x,y) = \sum_{k \in \Z^2} q(x,y,k) \,\hat u(k) \, e^{ik \cdot (x,y)}
\end{equation}
for $u \in C^{\infty}(\Tset^2)$ where $\hat u(k)$ is the $k^{\mathrm{th}}$ Fourier coefficient of $u$, defined by \eqref{eq_ufourier}. We extend $\L(q)$ continuously to each $H^{\s}(\Tset^2)$ by denseness. 

\begin{lemma}\label{eq_abopscomp}
Fix $\s, s_1, s_2 \in \R$ and fix an integer $M>|\s+s_1+s_2+1|+|s_1+1|+3$. Let $p \in C^{\infty}(\Tset^2 \times \R^2,\mathbb C)$ and $q: \Tset^2 \times \Z^2 \to \mathbb C$ such that $q(\cdot,k) \in C^{\infty}(\Tset^2,\mathbb C)$ for all $k \in \Z^2$. Suppose in addition that for all $m=(m_1,m_2) \in \Nset_0^2$ satisfying $|m|\leq M$ we have 
\begin{equation}\label{eq_lemmaabop1}
| \partial_x^{m_1} \partial_y^{m_2} p(x,y,\xi)| \leq A \langle \xi \rangle^{-s_1}, \quad | \nabla_{\xi} \partial_x^{m_1} \partial_y^{m_2} p(x,y,\xi)| \leq A \langle \xi \rangle^{-s_1-1}
\end{equation}
for all $(x,y,\xi) \in \Tset^2 \times \R^2$, and
\begin{equation}\label{eq_lemmaabop2}
| \partial_x^{m_1} \partial_y^{m_2} q(x,y,k)| \leq B \langle k \rangle^{-s_2}
\end{equation}
for all $(x,y,k) \in \Tset^2 \times \Z^2$. Then
\begin{equation}\label{eq_lemmaabopineq}
\|( \L(p) \L(q) - \L(p \cdot q))u\|_{\s+s_1+s_2+1} \leq ABC\|u\|_{\s}
\end{equation}
for all $u \in H^{\s}(\Tset^2)$. 
\end{lemma}

\begin{proof}
We prove the lemma for $u \in C^{\infty}(\Tset^2)$; the general case follows by denseness. As in the proof of Lemma \ref{lemma_normalsobolev2}, we will use the inequalities of Peetre and Young. In addition we will use the mean value theorem on the second argument of $p$, which is why we require that argument to belong to $\R^2$ rather than $\Z^2$. The $j^{\mathrm{th}}$ Fourier coefficients of $\L(p)\L(q)u$ and $\L(p \cdot q)u$, respectively, are
\begin{equation}
\sum_{k,\ell \in \Z^2} \hat p(j-\ell,\ell) \, \hat q(\ell-k,k) \, \hat u(k), \quad \sum_{k,\ell \in \Z^2} \hat p(j-\ell,k) \, \hat q(\ell-k,k) \, \hat u(k). 
\end{equation}
Write $R(p,q)u = ( \L(p) \L(q) - \L(p \cdot q))u$, so that
\begin{equation}\label{eq_lemmaaboprhatj}
\widehat{R(p,q)u}(j) = \sum_{k,\ell \in \Z^2} (\hat p(j-\ell,\ell) - \hat p(j-\ell,k)) \, \hat q(\ell-k,k) \, \hat u(k). 
\end{equation}
Since 
\begin{equation}
\nabla_{\xi} \hat p(n,\xi) = \frac{1}{(2\pi)^2} \int_{\Tset^2} \nabla_{\xi} p(x,y,\xi) \, e^{in \cdot (x,y)} \, dx \, dy,
\end{equation}
we can integrate by parts $m_1,m_2$ times in $x,y$ respectively and use \eqref{eq_lemmaabop1} to find that 
\begin{equation}\label{eq_lemmaabopproof1}
| \nabla_{\xi} \hat p(n,\xi) | \leq n_1^{-m_1} n_2^{-m_2} \sup_{(x,y,\xi)} | \nabla_{\xi} \partial_x^{m_1} \partial_y^{m_2} p(x,y,\xi) | \leq A \widetilde C_M \langle n \rangle^{-M} \langle \xi \rangle^{-s_1-1}. 
\end{equation}
Recall that Peetre's inequality says $\langle v \rangle^{\tau} \leq 2^{|\tau|/2} \langle v - v'\rangle^{|\tau|} \langle v' \rangle^{\tau}$ for all $\tau \in \R$ and $v,v' \in \R^d$. Define $\xi(t) = k+t(\ell-k)$ for $t \in [0,1]$, and apply Peetre to $v=\xi(t)$ and $v'=k$ with $\tau = -s_1-1$. The result is
\begin{equation}\label{eq_lemmaabopproof2}
\sup_{t\in[0,1]}\langle \xi(t) \rangle^{-s_1-1}  \leq 2^{|s_1+1|/2} \langle\ell-k\rangle^{|s_1+1|} \langle k \rangle^{-s_1-1}. 
\end{equation}
Now, 
\begin{align}
\left| \hat p(j-\ell,\ell) - \hat p(j-\ell,k) \right| ={}& \left| \int_0^1 \nabla_{\xi} \hat p(j-\ell,\xi(t)) \cdot (\ell-k) \, dt\right| \leq \left|  \nabla_{\xi} \hat p(j-\ell,\xi(t)) \right| \left| (\ell-k) \right| \\
\leq{}& A \widetilde C_M \langle j-\ell \rangle^{-M} \sup_{t\in [0,1]} \langle \xi(t) \rangle^{-s_1-1} |\ell-k| \\
\leq{}& A \widetilde C_{M,s_1} \langle j-\ell \rangle^{-M} \langle\ell-k\rangle^{|s_1+1|+1} \langle k \rangle^{-s_1-1} \label{eq_lemmaabopmvt}
\end{align}
where we have used \eqref{eq_lemmaabopproof1} and \eqref{eq_lemmaabopproof2}. Moreover integrating the formula for the Fourier coefficients of $q$ by parts $m_1,m_2$ times in $x,y$ and using \eqref{eq_lemmaabop2}, we obtain
\begin{equation}\label{eq_lemmaabopqhat}
|\hat q (\ell-k,k)| \leq B \widehat C_M \langle \ell-k \rangle^{-M} \langle k \rangle^{-s_2}. 
\end{equation}
Write $\tilde\tau=\s+s_1+s_2+1$. Applying Peetre's inequality first to $v=j$, $v'=k$, $\tau=\tilde\tau$ and then to $v=j-k$, $v'=\ell-k$, $\tau=1$, we obtain
\begin{equation}\label{eq_lemmaaboppeetre}
\langle j \rangle^{\tilde\tau} \leq 2^{|\tilde\tau|} \langle j - \ell \rangle^{|\tilde\tau|} \langle \ell-k \rangle^{|\tilde\tau|} \langle k \rangle^{\tilde\tau}. 
\end{equation}
Define the sequences $a=\{a_j\}_{j\in\Z^2}$, $b=\{b_{\ell}\}_{\ell\in\Z^2}$, $c=\{c_k\}_{k\in\Z^2}$ by $a_j=\langle j \rangle^{|\tilde\tau|-M}$, $b_{\ell} = \langle\ell\rangle^{|\tilde\tau|+|s_1+1|+1-M}$, and $c_k=k^{\s}|\hat u(k)|$. 
This notation, combined with \eqref{eq_lemmaaboprhatj}, \eqref{eq_lemmaabopmvt}, \eqref{eq_lemmaabopqhat}, and \eqref{eq_lemmaaboppeetre} implies 
\begin{equation}
\langle j \rangle^{\tilde\tau}\left| \widehat{R(p,q)u} (j) \right| \leq 2^{|\tilde\tau|}  AB\widehat C_M \widetilde C_{M,s_1} \sum_{k,\ell \in \Z^2} \langle j-\ell \rangle^{|\tilde\tau|-M} \langle\ell-k\rangle^{|\tilde\tau|+|s_1+1|+1-M} \langle k \rangle^{\s} |\hat u(k)| = AB \widetilde C (a \ast (b \ast c))_j. 
\end{equation}
Note that $c \in \ell^2$ because $\| c \|_{\ell^2} = \| u \|_{\s} < \infty$. Moreover $a, b \in \ell^1$ because $M>|\s+s_1+s_2+1|+|s_1+1|+3$ by assumption. Therefore, applying Young's inequality twice to $a \ast(b \ast c)$ we find that
\begin{align}
\| R(p,q)u \|_{\tilde\tau}^2 ={}& \sum_{j \in \Z^2} \langle j \rangle^{2\tilde\tau}\left| \widehat{R(p,q)u} (j) \right|^2 \leq A^2 B^2 \widetilde C^2 \| a \ast (b \ast c) \|_{\ell^2}^2 \leq A^2B^2 \widetilde C^2 \|a\|_{\ell^1}^2 \| b \ast c \|_{\ell^2}^2 \\
 \leq{}& A^2B^2 \widetilde C^2 \|a\|_{\ell^1}^2 \| b\|_{\ell^1}^2 \| c \|_{\ell^2}^2 = A^2 B^2 C^2 \| u \|_{\s}^2
\end{align}
which is \eqref{eq_lemmaabopineq}, as required. 
\end{proof}

\begin{lemma}\label{lemma_Lqbdd}
Let $\s, s \in \R$ and let $M \in \Nset$ with $M>|\s+s|+2$. If $|\partial_x^{m_1} \partial_y^{m_2} q(x,y,k)| \leq C_q \langle k \rangle^{-s}$ for all $m_1, m_2 \in \Nset_0$ with $m_1+m_2 \leq M$ then $\| \L(q) u \|_{\s+s} \leq C(\s,s,M) C_q \| u \|_{\s}$. 
\end{lemma}

\begin{proof}
\new{Since $\L(q)$ has the form \eqref{eq_lemmaNdef} with $B=q$, this is Lemma \ref{lemma_normalsobolev2}.} 
\end{proof}

\subsection{An Approximate Inverse of $\A_0$}

In this section we construct an approximate inverse of $\A_0$ and identify some important consequences of its existence. In this instance what we call an approximate inverse of $\A_0$ is an operator $\Q_0$ such that $\Q_0 \A_0$ differs from the identity by an error term that gains half a derivative. This is proved in the following proposition. 

\begin{proposition}\label{prop_approxinv}
There is a bounded operator $\Q_0: H^{\s+1}(\Tset^2) \to H^{\s}(\Tset^2)$ for all $\s \in \R$ such that
\begin{equation}\label{eq_approxinv}
\Q_0 \A_0 u = u + \Rot_0 u, \quad \| \Rot_0 u\|_{\s+1/2} \leq C_{\s} \| u \|_{\s}
\end{equation}
for all $u \in H^{\s}(\Tset^2)$. 
\end{proposition}

Before proceeding to the proof of Proposition \ref{prop_approxinv}, we first consider the following corollary which is essential for the proof of Theorem \ref{theorem_Arho}. 

\begin{corollary}\label{corollary_aproxinv}
$\A_0$ has the following properties:
\begin{enumerate}
\item\label{item_aproxinvcor1}
If $u \in H^{\s} (\Tset^2)$ for some $\s \in \R$ and $\A_0 u=0$ then $u \in C^{\infty}(\Tset^2)$. 
\item\label{item_aproxinvcor2}
$\A_0 : H^{\s} \to H^{\s+1}$ has finite-dimensional kernel and closed image for all $\s \in \R$. 
\end{enumerate}
\end{corollary}

\begin{proof}
Let $u \in H^s(\Tset^2)$ for some $s \in \R$ such that $\A_0 u \in H^{\s+1}(\Tset^2)$. We claim that \new{$u$} $\in H^{\s}(\Tset^2)$. Indeed, if $s\geq\s$ there is nothing to prove. Suppose $s<\s$. By \eqref{eq_approxinv} of Proposition \ref{prop_approxinv} we have $u=\Q_0 \A_0 u - \Rot_0 u$, where $\Rot_0 u \in H^{s+1/2}(\Tset^2)$, and $\Q_0 \A_0 u \in H^{\s}(\Tset^2)$ by Proposition \ref{prop_approxinv} and the hypothesis that $\A_0 u \in H^{\s+1}(\Tset^2)$. It follows that \new{$u$} $\in H^{s_1}(\Tset^2)$ with  $s_1=\min \{ \s, s+1/2\}$. Repeating this argument with $s_1$ instead of $s$ we find in fact that \new{$u$} $\in H^{s_2}(\Tset^2)$ with $s_2=\min \{ \s, s_1+1/2\}$. Repeating the argument $n$ times until $s_n=\min \{ \s, s_{n-1}+1/2\}=\s$ completes the proof of part \ref{item_aproxinvcor1} of the corollary. 

As for part \ref{item_aproxinvcor2}, we require two ingredients. The first is the fact that if $s>t$ then the inclusion $\imath: H^s(\Tset^2) \hookrightarrow H^t(\Tset^2)$ is a compact operator. This is an elementary case of the Rellich-Kondrachov theorem. The second is Peetre's lemma (see Lemma 3 of \cite{peetre1961another}) which says: if $H$, $K$, $H_0$ are Hilbert spaces with norms $\| . \|$, $\tnorm{.}$, $\|.\|_0$ respectively, such that $H \subset H_0$, the inclusion $\imath:H \hookrightarrow H_0$ is compact, and $T:H\to K$ is continuous then $T$ has closed range and finite-dimensional kernel if and only if there is a constant $C$ such that $\| u \| \leq C(\tnorm{Tu}+\| u\|_0)$. 

In our case, note that $\A_0: H^{\s}(\Tset^2) \to H^{\s+1}(\Tset^2)$ is a bounded linear operator, and is therefore continuous. Indeed, $\A_0=\N_0+\psi_1 \B \psi_1$ where $\N_0:H^{\s}(\Tset^2) \to H^{\s+1}(\Tset^2)$ is a bounded linear operator by Theorem \ref{theorem_normalsobolev}, and the Bessel potential is an isometry from $H^{\s}(\Tset^2)$ to $H^{\s+1}(\Tset^2)$. In addition the inclusion $\imath: H^{\s}(\Tset^2) \hookrightarrow H^{\s-1/2}(\Tset^2)$ is a compact operator. Moreover
\begin{align}
\| u\|_{\s} \leq \| \Q_0 \A_0 u \|_{\s} + \| \Rot_0 u\|_{\s} \leq C \| \A_0 u \|_{\s+1} +C_{\s-1/2} \| u \|_{\s-1/2}
\end{align}
for all $u \in H^{\s}(\Tset^2)$ by \eqref{eq_approxinv} and the boundedness of $\Q_0$. Therefore Peetre's lemma implies part \ref{item_aproxinvcor2} of the corollary. 
\end{proof}

We now turn our attention to the proof of Proposition \ref{prop_approxinv}. We require several lemmas. 
\begin{lemma}\label{lemma_brhokernelAalphay}
We have $b_0(x,y,0,\a+\pi)=b_0(x,y,0,\a)$, and $b_0(x,y,0,\a) \geq \psi_0(x,y)^2 \sqrt{1-r_U^2}$. 
\end{lemma}
\begin{proof}
Equation \eqref{eq_b0r0} gives us a formula for $b_0$. By \eqref{eq_jacobi0}, $j^0_{\a}$ depends linearly on $(\cos\a,\sin\a)$, so $j^0_{\a+\pi}=-j^0_{\a}$. Hence $A(\a+\pi,y)=A(\a,y)$ and $\t_0(\a+\pi,y)=\t_0(\a,y)+\pi$. Since $\g_0(x,y;\t_0+\pi)=-\g_0(x,y;\t_0)$, the two terms in the numerator are interchanged, so $b_0(x,y,0,\a+\pi)=b_0(x,y,0,\a)$. Finally $A(\a,y) \leq (1-r_U^2)^{-1/2}$ by \eqref{eq_Aalphayestimates}, and $\chi(q)+\chi(-q) \geq 1$ for all $q \in \S$ by the choice of $\chi$, which gives the lower bound.
\end{proof}

Define
\begin{equation}\label{eq_n0def}
\n_0(x,y,k) = \int_0^{2\pi} \int_0^{r_0} b_0(x,y,r,\a) \, e^{irk \cdot(\cos \a, \sin \a)} \, dr \, d\a
\end{equation}
so that $\L(\n_0)=\N_0$, where $\L$ is defined by \eqref{eq_abop}. For $k \in \Z^2 \setminus \{0\}$ write $k=|k|(\cos \a_k, \sin \a_k)$, and define
\begin{equation}
\m(x,y,0)=0, \quad \m(x,y,k)=2\pi |k|^{-1} b_0\left(x,y,0,\a_k+\frac{\pi}{2}\right). 
\end{equation}
Let 
\begin{equation}\label{eq_qn0minusm}
\q = \n_0-\m. 
\end{equation}

\begin{lemma}\label{lemma_qests}
We have
\begin{equation}\label{eq_qestslemma}
|\partial_x^{m_1} \partial_y^{m_2} \q(x,y,k)| \leq C |b_0|_{m_1+m_2+3} \log(1+\langle k \rangle) \langle k \rangle^{-2}
\end{equation}
for each $m_1, m_2 \in \Nset_0$. 
\end{lemma}

\begin{proof}
Note that $\partial_x^{m_1} \partial_y^{m_2} \n_0$, $\partial_x^{m_1} \partial_y^{m_2} \m$, $\partial_x^{m_1} \partial_y^{m_2} \q$ are obtained upon replacing $b_0$ by $\partial_x^{m_1} \partial_y^{m_2} b_0$, so it is enough to prove the lemma for $m_1=m_2=0$ as the other cases follow analogously. At $k=0$ we have $|\q(x,y,0)|=|\n_0(x,y,0)| \leq 2\pi r_0 |b_0|_0$. Suppose $k \in \Z^2 \setminus \{0\}$, so $|k| \geq 1$, and fix a bump function $\xi \in C^{\infty}(\R)$ such that $0\leq\xi\leq1$, $\xi \equiv 1$ on $|r| \leq \frac{r_0}{4}$, $\xi \equiv 0$ on $|r| \geq \frac{r_0}{2}$, and $\xi$ is even: $\xi(-r)=\xi(r)$. We write
\begin{equation}
b_0(x,y,r,\a) = \xi(r) \, b_0(x,y,0,\a) + r \tilde b_0(x,y,r,\a)
\end{equation}
with
\begin{equation}\label{eq_b0tildedef}
\tilde b_0(x,y,r,\a) = \int_0^1 \partial_r \left(  b_0(x,y,rt,\a) - \xi(rt) b_0(x,y,0,\a)\right) \, dt. 
\end{equation}
It follows that $\n_0 = \tilde \m_0 + \tilde\n_0$ where
\begin{align}
\begin{dcases}\label{eq_monofrak}
\tilde\m_0(x,y,k) ={}& \int_0^{2\pi} \int_0^{r_0} \xi(r) \, b_0(x,y,0,\a) \, e^{irk \cdot(\cos\a,\sin\a)} \, dr \, d\a \\
\tilde\n_0(x,y,k) ={}& \int_0^{2\pi} \int_0^{r_0} r \, \tilde b_0(x,y,r,\a) \, e^{irk \cdot(\cos\a,\sin\a)} \, dr \, d\a.
\end{dcases}
\end{align}
We claim that
\begin{equation}\label{eq_qestslemmaclaim}
| \tilde\m_0 - \m| \leq C |b_0|_1 |k|^{-2}, \quad |\tilde\n_0| \leq C |b_0|_3 \, \log(1+\langle k \rangle) \, |k|^{-2}. 
\end{equation}
Note that \eqref{eq_qestslemmaclaim} implies \eqref{eq_qestslemma} with $m_1=m_2=0$, because $|\q| =|\n_0-\m|\leq|\tilde\m_0-\m|+|\tilde\n_0|$. 

We turn our attention to the first inequality of \eqref{eq_qestslemmaclaim}. We write
\begin{equation}
\hat \xi(s) = \int_{\R} \xi(r) \, e^{irs} \, dr, \quad \xi(r) = \frac{1}{2\pi} \int_{\R} \hat \xi(s) \, e^{-irs} \, ds. 
\end{equation}
In particular, $\int_{\R} \hat \xi(s) \, ds = 2\pi \xi(0) = 2\pi$, and upon integrating the formula for $\hat \xi$ three times, we obtain $|\hat \xi (s)| \leq C \langle s \rangle^{-3}$. Define $s_k(\a) = k \cdot (\cos \a, \sin\a) = |k| \, \cos(\a-\a_k)$ where $k=|k| (\cos\a_k,\sin\a_k)$. Obviously $s_k(\a+\pi)=-s_k(\a)$, and moreover $b_0(x,y,0,\a+\pi)=b_0(x,y,0,\a)$ by Lemma \ref{lemma_brhokernelAalphay}. It follows that
\begin{equation}
\int_{\Tset} \int_0^{\infty} \xi(r) \, b_0(x,y,0,\a) \, e^{-ir s_k(\a)} \, dr \, d\a = \int_{\Tset} \int_0^{\infty} \xi(r) \, b_0(x,y,0,\a+\pi) \, e^{ir s_k(\a+\pi)} \, dr \, d(\a+\pi) = \tilde\m_0(x,y,k)
\end{equation}
Averaging the latter expression with the original formula \eqref{eq_monofrak} for $\tilde\m_0$, we obtain
\begin{equation}
\tilde\m_0(x,y,k) = \frac{1}{2} \int_{\Tset} b_0(x,y,0,\a) \, \hat \xi(s_k(\a)) \, d\a, 
\end{equation}
where we have used the evenness of $\xi$. In order to estimate this expression of $\tilde\m_0$ we separate $\Tset$ into regions near the zeros of $s_k(\a)$ and regions far from the zeros. Obviously the zeros are $\a_k \pm\pi/2$. We write $I_1=[(\a_k+\pi/2)-\pi/4,(\a_k+\pi/2)+\pi/4]$, $I_2=[(\a_k-\pi/2)-\pi/4,(\a_k-\pi/2)+\pi/4]$, and denote by $I_3$, $I_4$ the connected components of $\Tset \setminus (I_1 \cup I_2)$. Then
\begin{equation}\label{eq_m0tildedecomp}
\tilde\m_0=\sum_{j=1}^4 \tilde\m_0^j, \quad \tilde\m_0^j(x,y,k) = \frac{1}{2} \int_{I_j} b_0(x,y,0,\a) \, \hat \xi(s_k(\a)) \, d\a. 
\end{equation}
Suppose $\a \in I_1$, and write $\a=\a_k+\pi/2+\tilde\a$ so that $s_k(\a)=|k| \cos(\tilde\a+\pi/2)=-|k| \sin\tilde\a$. The variable $v=|k| \sin\tilde\a$ belongs to $V=\{|v| \leq |k|/\sqrt{2}\}$. We have
\begin{align}
\tilde\m_0^1 ={}& \frac{1}{2} \int_{I_1} b_0(x,y,0,\a) \, \hat\xi(s_k(\a)) \, d\a = \frac{1}{2} \int_{-\pi/4}^{\pi/4} b_0\left(x,y,0,\a_k+\pi/2+\tilde\a\right) \, \hat\xi(s_k(\a_k+\pi/2+\tilde\a)) \, d\tilde\a \\
={}& \frac{1}{2|k|} \int_V \Xi \left( \frac{v}{|k|} \right) \, \hat\xi(-v) \, dv
\end{align}
where
\begin{equation}
\Xi(u) = \frac{b_0(x,y,0,\a_k +\frac{\pi}{2} + \arcsin u)}{\sqrt{1-u^2}}. 
\end{equation}
Note that $\Xi$ is smooth on $[-1/\sqrt{2},1/\sqrt{2}]$, and if $|u|\leq 1/\sqrt{2}$ we have
\begin{equation}\label{eq_XiMVT}
| \Xi(u)-\Xi(0)| \leq C|b_0|_1 |u|. 
\end{equation}
In addition, $\Xi (0)=b_0(x,y,0,\a_k+\pi/2)$. We write $\tilde\m_0^1=\p_0^1+\p_1^1$ with
\begin{equation}
\p_0^1= \frac{1}{2|k|} \int_V \Xi(0) \, \hat\xi(-v) \, dv, \quad \p_1^1= \frac{1}{2|k|} \int_V \left( \Xi \left( \frac{v}{|k|}\right)-\Xi(0) \right) \, \hat\xi(-v) \, dv. 
\end{equation}
Then
\begin{align}
\p_0^1 ={}& \frac{\Xi(0)}{2|k|} \left( \int_{\R} \hat \xi(-v) \, dv - \int_{\R \setminus V} \hat\xi(-v) \, dv \right) = \frac{\pi \, b_0(x,y,0,\a_k+\pi/2)}{|k|} + \Ocal \left(|b_0|_0 |k|^{-3} \right) \\
={}& \frac{\m}{2}+ \Ocal \left(|b_0|_0 |k|^{-3} \right). 
\end{align}
On the other hand \eqref{eq_XiMVT} implies
\begin{equation}
|\p_1^1| \leq \frac{C |b_0|_1}{2|k|^2} \int_{\R} |v| |\hat\xi(-v)| \, dv \leq \frac{C' |b_0|_1}{2|k|^2} \int_{\R} |v| \langle v \rangle^{-3} \, dv \leq \frac{\widetilde C |b_0|_1}{|k|^2}. 
\end{equation}
We have proved that \new{$\tilde\m_0^1$}$=\frac{\m}{2}+\Ocal \left( |b_0|_1 |k|^{-2}\right)$. An analogous argument implies that \new{$\tilde\m_0^2$}$=\frac{\m}{2}+\Ocal \left( |b_0|_1 |k|^{-2}\right)$ also. If $\a \in I_j$ for $j=3,4$ we get $|s_k(\a)| \geq |k|/\sqrt{2}$, and so $|\hat \xi (s_k(\a))| \leq C |k|^{-3}$. Therefore \new{$|\tilde\m_0^j|$}$ \leq C|b_0|_0 |k|^{-3}$ for $j=3,4$. Putting all of this together via \eqref{eq_m0tildedecomp} we obtain $\tilde\m_0=\m+\Ocal \left( |b_0|_1 |k|^{-2}\right)$, which is the first inequality of \eqref{eq_qestslemmaclaim}. 

It remains to prove the second inequality of \eqref{eq_qestslemmaclaim}. As in the proof of Lemma \ref{lemma_normalsobolev1} we fix a bump function $\zeta \in C^{\infty}([0,\infty))$ such that $0 \leq \zeta \leq 1$, $\zeta \equiv 0$ on $[0,1]$, and $\zeta \equiv 1$ on $[2,\infty)$. Let $\zeta_k(r) = \zeta(r|k|)$, and write $\tilde\n_0=\tilde\n_0^0+\tilde\n_0^1$ with
\begin{equation}
\begin{dcases}
\tilde\n_0^0 ={}& \int_0^{2\pi} \int_0^{r_0} \left( 1 - \zeta_k(r) \right) r \, \tilde b_0 (x,y,r,\a) \, e^{irk \cdot(\cos\a,\sin\a)} \, dr \, d\a \\
\tilde\n_0^1 ={}& \int_0^{2\pi} \int_0^{r_0} \zeta_k(r) \, r \, \tilde b_0 (x,y,r,\a) \, e^{irk \cdot(\cos\a,\sin\a)} \, dr \, d\a. \\
\end{dcases}
\end{equation}
From \eqref{eq_b0tildedef} we obtain $|\tilde b_0| \leq C|b_0|_1$. Since $1-\zeta_k(r)=0$ whenever $r \geq 2/|k|$ we can replace the upper limit $r_0$ in the inner integral of $\tilde\n_0^0$ by $2/|k|$ to find that
\begin{equation}
|\tilde\n_0^0| \leq |\tilde b_0| \int_0^{2\pi} \int_0^{2/|k|} r \, dr \, d\a \leq C |b_0|_1 |k|^{-2}. 
\end{equation}
As for $\tilde\n_0^1$, we write $f_k(r,\a)=e^{irk\cdot (\cos\a,\sin\a)}$, and $g(r,\a)=\zeta_k(r) \, \tilde b_0(x,y,r,\a)$. Proceeding as in the proof of Lemma \ref{lemma_normalsobolev1}, we find that
\begin{equation}
\tilde\n_0^1 = -|k|^{-2} \int_0^{2\pi} \int_{1/|k|}^{r_0} f_k(r,\a) \, \Delta g(r,\a) \, r \, dr \, d\a,
\end{equation}
so we must bound $\Delta g$. Since $1 \leq \frac{r_0}{r}$ we have $|\Delta g| \leq C |b_0|_3 r^{-2}$. Therefore
\begin{equation}
|\tilde\n_0^1| \leq \frac{C |b_0|_3}{|k|^2} \int_{1/|k|}^{r_0} r^{-1} \, dr \, d\a \leq \frac{C' |b_0|_3}{|k|^2} \log(1+\langle  k\rangle).
\end{equation}
This implies the second inequality of \eqref{eq_qestslemmaclaim}, as required. 
\end{proof}

Choose a bump function $\zeta_{\ast} \in C^{\infty}(\R^2)$ with $0 \leq \zeta_{\ast} \leq 1$ with $\zeta_{\ast}(\xi)=0$ if $|\xi| \leq \frac{1}{2}$, and $\zeta_{\ast}(\xi) = 1$ if $|\xi| \geq 1$. Define \new{$\afrak$}$ : \Tset^2 \times \R^2 \to \R$ by
\begin{equation}\label{eq_asymbdef}
\afrak (x,y,\xi) =  \zeta_*(\xi) \frac{2 \pi \, b_0(x,y,0,\a_{\xi}+\pi/2)}{|\xi|} + \psi_1(x,y)^2 \langle \xi \rangle^{-1} + 1 - \zeta_*(\xi)
\end{equation}
with $\xi = |\xi| (\cos \a_{\xi}, \sin\a_{\xi})$ for $\xi \neq 0$. Note that the term $1 - \zeta_*(\xi)$ is added simply to guarantee that \new{$\afrak$ is nonzero near $\xi=0$.}

\begin{lemma}\label{lemma_asymbprops}
For the function $\afrak$ defined by \eqref{eq_asymbdef}, the following hold:
\begin{enumerate}
\item\label{item_lemmaasymb1}
There is $c_0 >0$ such that $\afrak \geq c_0 \langle \xi \rangle^{-1}$. 
\item\label{item_lemmaasymb2}
$p=\afrak$ satisfies the estimates \eqref{eq_lemmaabop1} with $s_1=1$ for all $m_1,m_2 \in \Nset_0$.
\item\label{item_lemmaasymb3}
$p=1/\afrak$ satisfies the estimates \eqref{eq_lemmaabop1} with $s_1=-1$ for all $m_1,m_2 \in \Nset_0$.
\end{enumerate}
\end{lemma}

\begin{proof}
\sloppy Write $\afrak=\afrak_1+\afrak_2+\afrak_3$ with $\afrak_1=2\pi\zeta_*(\xi)|\xi|^{-1} b_0(x,y,0,\a_{\xi}+\pi/2)$, $\afrak_2=\psi_1(x,y)^2 \langle\xi\rangle^{-1}$, and $\afrak_3 = 1 - \zeta_*(\xi)$. Note that $\afrak_j \geq 0$ for all $j=1,2,3$. By Lemma \ref{lemma_brhokernelAalphay} we have $b_0(x,y,0,\a) \geq \psi_0(x,y)^2 \sqrt{1-r_U^2}$ for all $\a$, and so $\afrak_1 \geq 2 \pi \zeta_* (\xi) \psi_0(x,y)^2 \sqrt{1-r_U^2}|\xi|^{-1}\geq 2 \pi \zeta_* (\xi) \psi_0(x,y)^2 \sqrt{1-r_U^2}\langle\xi\rangle^{-1}$. Moreover $\afrak_2 \geq \zeta_*(\xi) \psi_1(x,y)^2 \langle \xi \rangle^{-1}$ because $\zeta_* \leq 1$. Therefore $\afrak_1+\afrak_2 \geq \zeta_*(\xi) c_1 \langle\xi\rangle^{-1}$ with $c_1=\min\{1,2\pi \sqrt{1-r_U^2}\}\min_{(x,y)\in \Tset^2}(\psi_0(x,y)^2+\psi_1(x,y)^2)>0$. Let $c_0 = \min\{1,c_1\}$. Then
\begin{equation}
\afrak \geq \zeta_*(\xi) c_1 \langle\xi\rangle^{-1} + 1-\zeta_*(\xi) \geq c_0 \langle \xi \rangle^{-1}
\end{equation}
which is part \ref{item_lemmaasymb1} of the lemma. 

As for part \ref{item_lemmaasymb2}, applying $\partial_x^{m_1} \partial_y^{m_2}$ to each $\afrak_j$ immediately gives $\partial_x^{m_1} \partial_y^{m_2} \afrak_j \leq C_j \langle \xi \rangle^{-1}$ where $C_1$ has a factor of $|b_0|_{m_1+m_2}$. Note moreover that $|\nabla_{\xi} \a_{\xi}|=|\xi|^{-1}$, and $|\nabla_{\xi} |\xi|^{-1}|=|\xi|^{-2}$, which yields the second estimate of \eqref{eq_lemmaabop1}, with $s_1=1$. 

Note that $\partial_x^{m_1} \partial_y^{m_2} (1/\afrak)$ is a sum of terms of the form $c \afrak^{-n-1} \Pi_{i=1}^n \partial_x^{m_1^i} \partial_y^{m_2^i} \afrak$ where $n \leq m_1+m_2$ and $\sum_{i=1}^n m_j^i=m_j$ for $j=1,2$. Each of these terms is indeed bounded by $C \langle \xi \rangle$ by parts \ref{item_lemmaasymb1} and \ref{item_lemmaasymb2} of the lemma. Applying $\nabla_{\xi}$ to such a term yields a sum of terms, each of which contains a $\xi$-derivative of $\afrak$. The $\xi$-derivatives of $\afrak$ gain a factor of $\langle\xi\rangle^{-1}$, and so $\nabla_{\xi} (1/\afrak)|\leq C$, as required. 
\end{proof}

\begin{proof}[Proof of Proposition \ref{prop_approxinv}]
First, we claim that
\begin{equation}\label{eq_A0opplusremain}
\A_0 = \L(\afrak)+\Rot_1, \quad \Rot_1 : H^{\s}(\Tset^2) \to H^{\s+3/2}(\Tset^2)
\end{equation}
for all $\s \in \R$. Indeed, since $\afrak(x,y,k)=\m(x,y,k)+\psi_1^2 \langle k \rangle^{-1}$ for all $k \in \Z^2 \setminus \{0\}$ and $\afrak(x,y,0)=\m(x,y,0)+\psi_1^2+1$ we have 
\begin{equation}\label{eq_Laform}
\L(\afrak)=\L(\m)+\L\left(\psi_1^2 \langle k \rangle^{-1}\right)+\Pi_0, \quad \Pi_0 u = \hat u(0). 
\end{equation}
Define the operator $\Rot_2$ on $H^{\s}(\Tset^2)$ by $\Rot_2 u = \B (\psi_1 \cdot u ) - \psi_1 \cdot \B u$. Observe that $\Rot_2=\L(p)\L(q)-\L(p \cdot q)$ where $p=\langle \xi \rangle^{-1}$ satisfies \eqref{eq_lemmaabop1} with $s_1=1$ and $q=\psi_1$ satisfies \eqref{eq_lemmaabop2} with $s_2=0$. Then Lemma \ref{eq_abopscomp} implies that $\Rot_2$ maps $H^{\s}(\Tset^2)$ into $H^{\s+2}(\Tset^2)$. 

Now, \eqref{eq_n0def}, \eqref{eq_qn0minusm}, \eqref{eq_Laform}, and the definition of $\Rot_2$ imply that
\begin{equation}
\A_0 = \N_0 + \psi_1 \B \psi_1=\L(\n_0)+ \psi_1^2 \B + \psi_1 \Rot_2 = \L(\m) +\L(\q) + \L(\psi_1^2 \langle k \rangle^{-1}) + \psi_1 \Rot_2 = \L(\afrak)+\Rot_1
\end{equation}
where $\Rot_1 = \L(\q)+\psi_1 \Rot_2 - \Pi_0$. By Lemma \ref{lemma_qests} we have $|\partial_x^{m_1} \partial_y^{m_2} \q| \leq C \langle k \rangle^{-3/2}$ for all $m_1, m_2 \in \Nset_0$. Therefore Lemma \ref{lemma_Lqbdd} implies \new{$\L(\q)$}$: H^{\s}(\Tset^2)\to H^{\s+3/2}(\Tset^2)$ for all $\s \in \R$. We have already established that $\Rot_2$ gains two derivatives, and multiplication by the fixed function $\psi_1$ as an operation is bounded from $H^{\s+2}(\Tset^2)$ to itself. Finally $\Pi_0$ maps $H^{\s}(\Tset^2)$ into constants so it gains arbitrary derivatives. Therefore indeed $\Rot_1 : H^{\s}(\Tset^2) \to H^{\s+3/2}(\Tset^2)$, which completes the proof of the claim \eqref{eq_A0opplusremain}. 

Define $\Q_0=\L(1/\afrak)$. Then \eqref{eq_A0opplusremain} implies that $\Q_0 \A_0=\id+\Rot_0$ where $\Rot_0=\L(1/\afrak)\L(\afrak)-\L(1)+\Q_0 \Rot_1$. By Lemma \ref{lemma_asymbprops} $1/\afrak$ satisfies \eqref{eq_lemmaabop1} with \new{$s_1=-1$}. Lemma \ref{lemma_Lqbdd} thus implies that $\Q_0$ is a bounded operator from $H^{\s}(\Tset^2)$ to $H^{\s-1}(\Tset^2)$. In addition, Lemma \ref{lemma_asymbprops} implies that $\afrak$ satisfies \eqref{eq_lemmaabop1} (and therefore \eqref{eq_lemmaabop2}) with $s_1=1$. Lemma \ref{eq_abopscomp} thus tells us that $\|(\L(1/\afrak) \L(\afrak)-\L(1))u \|_{\s+1} \leq C\| u \|_{\s}$ for all $u \in H^{\s}(\Tset^2)$. Moreover $\Q_0 \Rot_1$ gains half a derivative, which completes the proof of the proposition. 
\end{proof}

\subsection{Proof of Theorem \ref{theorem_Arho}}

\begin{lemma}\label{lemma_A0inverse}
The operator $\A_0: H^{\s}(\Tset^2) \to H^{\s+1}(\Tset^2)$ is an isomorphism for all $\s \in \R$. 
\end{lemma}

\begin{proof}
Let $u \in H^{\s}(\Tset^2)$ such that $\A_0 u=0$. Then $u \in C^{\infty}(\Tset^2)$ by part \ref{item_aproxinvcor1} of Corollary \ref{corollary_aproxinv}. Proposition \ref{prop_A0inj} thus implies that $u=0$. Therefore $\A_0$ is injective on $H^{\s}(\Tset^2)$ for all $\s \in \R$. As for surjectivity, write $V= \A_0(H^{\s}(\Tset^2))$, and suppose for contradiction that $V \subsetneq H^{\s+1}(\Tset^2)$. By part \ref{item_aproxinvcor2} of Corollary \ref{corollary_aproxinv}, $V$ is closed, so it is a closed proper subspace of the Hilbert space $H^{\s+1}(\Tset^2)$. It follows that $H^{\s+1}(\Tset^2)= V \oplus V^{\perp}$ where \new{$V^{\perp} \neq \{0\}$}. Let $w \in V^{\perp} \setminus \{0\}$, so $(\A_0u,w)_{\s+1}=0$ for all $u \in H^{\s}(\Tset^2)$. Define
\begin{equation}
v =(1-\Delta)^{\s+1} w =  \sum_{k\in\Z^2} \hat v(k) \, e^{i k \cdot (x,y)}, \quad \hat v(k) = \langle k \rangle^{2 \s+2} \hat w(k).
\end{equation}
Then $\| v \|_{-\s-1}^2 = \| w \|_{\s+1}^2$, so $v \in H^{-\s-1}(\Tset^2) \setminus\{0\}$. Moreover
\begin{equation}
(u,w)_{\s+1} = \sum_{k \in \Z^2} \langle k \rangle^{2\s+2} \hat u(k) \, \overline{\hat w (k)} = \sum_{k \in \Z^2}  \hat u(k) \, \overline{\hat v (k)} = (2 \pi)^{-2} \langle u, v \rangle
\end{equation}
for all $u \in H^{\s+1}(\Tset^2)$ by Parseval's theorem, with $\langle u, v\rangle$ defined by \eqref{eq_L2ip}. For all $u \in H^{\s}(\Tset^2)$ we have
\begin{equation}
0 = \langle \A_0 u, v \rangle = \langle u, \A_0 v \rangle
\end{equation}
by Lemma \ref{lemma_L2ip}. In particular, for each $k \in \Z^2$, $e^{-ik \cdot (x,y)} \in H^{\s}(\Tset^2)$, and
\begin{equation}
0 = \langle e^{-ik \cdot (x,y)}, \A_0 v \rangle = (2 \pi)^2 \widehat{\A_0 v}(k),
\end{equation}
and so $\A_0 v=0$. We have already proved that $\A_0: H^{-\s-1}(\Tset^2) \to H^{-\s}(\Tset^2)$ is injective. Therefore $v=0$, which is a contradiction. It follows that $\A_0$ is surjective. 

Thus $\A_0: H^{\s}(\Tset^2) \to H^{\s+1}(\Tset^2)$ is a continuous bijective map for all $\s \in \R$. The open mapping theorem implies that the inverse is also bounded, so $\A_0$ is indeed an isomorphism, as required. 
\end{proof}

\begin{lemma}\label{lemma_Neumann}
There is $\delta>0$ such that if $\rho \in C^{\infty}(\S)$ with $| \rho|_{11} \leq \delta$ then $\A_{\rho}$ is invertible with inverse $\A_{\rho}^{-1}: H^{\s+1}(\Tset^2) \to H^{\s}(\Tset^2)$ for all $\s \in [-1,1]$. 
\end{lemma}

\begin{proof}
The idea of the proof is to use the inverse $\A_0^{-1}:H^{\s+1}(\Tset^2) \to H^{\s}(\Tset^2)$ provided by Lemma \ref{lemma_A0inverse} and the Neumann series to construct the inverse of $\A_{\rho}$. Write
\begin{equation}
\A_{\rho} = \A_0 ( \id + \mathcal K_{\rho}), \quad \mathcal K_{\rho} = \A_0^{-1} (\A_{\rho} - \A_0)
\end{equation}
For $u \in H^{\s}(\Tset^2)$ we have
\begin{equation}
\| (\new{\A_{\rho}} - \A_0) \, u \|_{\s+1} = \| (\N_{\rho} - \N_0) \, u\|_{\s+1} \leq C_{\s} |b_{\rho} - b_0|_{n_{\s}} \|u\|_{\s} \leq C_{\s} C_{n_{\s}} | \rho |_{n_{\s}+4} \| u \|_{\s}
\end{equation}
by part \ref{item_brho3} of Theorem \ref{theorem_brho}, and Theorem \ref{theorem_normalsobolev}. Since $n_{\s} = \left\lfloor |\s+1|\right\rfloor+5$, we get $n_{\s}+4 \leq 11$ whenever $\s \in [-1,1]$, in which case the operator norm of \new{$\A_{\rho} - \A_0$} satisfies \new{$\| \A_{\rho} - \A_0\| \leq C \delta$}. It follows that the operator norm of $\mathcal K_{\rho}$ satisfies $\| \mathcal K_{\rho}\| \leq C \delta \| \A_0^{-1}\| <1$ if $\delta>0$ is sufficiently small. In this case the series $\mathcal S = \sum_{n=0}^{\infty} (- \mathcal K_{\rho})^n$ converges absolutely in the operator norm. The resulting operator is the inverse of $\id+\mathcal K_{\rho}$. Proceeding inductively, we write $\mathcal S_N = \sum_{n=0}^N (- \mathcal K_{\rho})^n$, and we claim that $(\id+\mathcal K_{\rho}) \mathcal S_N=\id-(-\mathcal K_{\rho})^{N+1}$ for each $N \in \Nset_0$. Indeed, if $N=0$ then $(\id +\new{\mathcal K_{\rho}}) \mathcal S_0 = \id + \mathcal K_{\rho} = \id-(-\mathcal K_{\rho})$. Suppose for some $N \in \Nset_0$ we have $(\id+\mathcal K_{\rho}) \mathcal S_N=\id-(-\mathcal K_{\rho})^{N+1}$. Then $(\id+\mathcal K_{\rho}) \mathcal S_{N+1} = (\id+\mathcal K_{\rho})(\mathcal S_N+(-\mathcal K_{\rho})^{N+1})=\id+\mathcal K_{\rho} (- \mathcal K_{\rho})^{N+1} = \id- (- \mathcal K_{\rho})^{N+2}$, so the claim is true. Taking the limit as $N \to \infty$ yields $(\id+\mathcal K_{\rho}) \mathcal S=\id$, so indeed $\mathcal S$ is the inverse of $\id+\mathcal K_{\rho}$. It follows that $\A_{\rho}^{-1} = \mathcal S \A_0^{-1}$ is the inverse of $\A_{\rho}$. 
\end{proof}

\begin{proof}[Proof of Theorem \ref{theorem_Arho}]
If $\s \in [-1,1]$ the statement is true by Lemma \ref{lemma_Neumann}. First we prove that $\A_{\rho}:H^{\s}(\Tset^2)\to H^{\s+1}(\Tset^2)$ is injective for all $\s \geq -1$. Suppose $u \in H^{\s}(\Tset^2)$ such that $\A_{\rho}u=0$. Then $u \in H^{-1}(\Tset^2)$. But we already know that $\A_{\rho}:H^{-1}(\Tset^2)\to H^{0}(\Tset^2)$ is injective, so $u=0$. It follows that $\A_{\rho}:H^{\s}(\Tset^2)\to H^{\s+1}(\Tset^2)$ is injective for all $\s \geq -1$. 

We claim that if $u \in H^{-1} (\Tset^2)$ and $\A_{\rho} u \in H^{\s+1}(\Tset^2)$ for some $\s \geq -1$ then $u \in H^{\s}(\Tset^2)$. We prove the claim by induction on $\s$. If $\s \in [-1,1]$ then it is true by Lemma \ref{lemma_Neumann}. Suppose it is true for some \new{$\s \geq 0$}, and let $u \in H^{-1} (\Tset^2)$ such that $\A_{\rho} u \in H^{\s+2}(\Tset^2)$. Then $\A_{\rho} u \in H^{\s+1}(\Tset^2)$, and so $u \in H^{\s}(\Tset^2)$ by the inductive hypothesis. For $z=x,y$ define
\begin{equation}
\widetilde \N_z u(x,y) = \int_{\Tset} \int_0^{r_0} \partial_z b_{\rho}(x,y,r,\a) \, u(x+r\cos\a,y+r\sin\a) \, dr \, d\a. 
\end{equation}
Since $\partial_z b_{\rho}$ is smooth, Theorem \ref{theorem_normalsobolev} implies that $\widetilde \N_z u \in  H^{\s+1}(\Tset^2)$. In addition, by the definition \eqref{eq_bessel} of the Bessel potential we have $\partial_z \B = \B \partial_z$. Differentiating $\A_{\rho}$, we obtain
\begin{equation}
\A_{\rho} \partial_z u = \partial_z \A_{\rho} u - \widetilde \N_z u - \partial_z \psi_1 \cdot \B(\psi_1 \cdot u) - \psi_1 \B((\partial_z \psi_1) \cdot u) \in H^{\s+1}(\Tset^2). 
\end{equation}
Therefore $\partial_z u \in H^{\s}(\Tset^2)$ by the inductive hypothesis, and so $u \in H^{\s+1}(\Tset^2)$. This completes the proof of the claim. 

Finally, using this claim we prove surjectivity by induction. Obviously $\A_{\rho}: H^{\s}(\Tset^2) \to H^{\s+1}(\Tset^2)$ is surjective if $\s \in [-1,1]$ by Lemma \ref{lemma_Neumann}. Now suppose $\A_{\rho}: H^{\s}(\Tset^2) \to H^{\s+1}(\Tset^2)$ is surjective for some $\s \geq-1$. Let $v \in H^{\s+2}(\Tset^2)$. Then $v \in H^{\s+1}(\Tset^2)$, so there is $u \in H^{\s}(\Tset^2)$ such that $\A_{\rho} u = v$ by the inductive hypothesis. But then $\A_{\rho} u \in H^{\s+2}(\Tset^2)$, so $u \in H^{\s+1}(\Tset^2)$ by the claim. Therefore $\A_{\rho}: H^{\s+1}(\Tset^2) \to H^{\s+2}(\Tset^2)$ is surjective. Boundedness of the inverse follows from the open mapping theorem, since $\A_{\rho}: H^{\s}(\Tset^2) \to H^{\s+1}(\Tset^2)$ is an invertible bounded linear operator. The theorem is proved. 
\end{proof}

\section{Tame Estimates: Part II}\label{sec_tame2}

In this section we construct the right inverse $V\Phi$ of $D\Phi$ required by the Nash-Moser Theorem (Theorem \ref{theorem_nashmoser}), and we prove that it is a smooth tame map. Following Sections \ref{sec_normalop} and \ref{sec_Arhointro}, for $\rho \in \Ucal$ and $S \in C^{\infty}_0(D)$ we define
\begin{equation}\label{eq_VPhidef}
V\Phi(\rho)S = \chi \cdot \adj \left( \psi_0 \cdot \A_{\rho}^{-1} \left( W_{\rho} S\right) \right)
\end{equation}
where $W_{\rho}$ is defined by \eqref{eq_Wrho}, $\A_{\rho}$ is defined by \eqref{eq_Arhodef}, and $\chi$ and $\psi_0$ are the bump functions \new{defined by [B\ref{bump_chi}] and [B\ref{bump_psi0}]}. Note that $W_{\rho}S$ is supported inside $\operatorname{supp} \psi_0$, so we may regard it as an element of $C^{\infty}(\Tset^2)$.

Throughout this section we assume that $\Ucal$ is sufficiently small. More precisely, in addition to the assumption $\Ucal \subset \Ucal_0$ of Section \ref{sec_tame1}, we assume that $\Ucal \subset \{ \rho \in C^{\infty}(\S) : |\rho|_{11} < \delta_2 \}$, where $\delta_2>0$ is chosen as follows. By the proof of Lemma \ref{lemma_Neumann}, there is $\delta_2>0$ such that if $|\rho|_{11} < \delta_2$ then the operator $\mathcal K_{\rho}$ defined there satisfies $\| \mathcal K_{\rho} \| \leq \frac{1}{2}$ as an operator on $H^{\s}(\Tset^2)$ for all $\s \in [-1,1]$, and so $\A_{\rho}^{-1} = \left( \sum_{n=0}^{\infty} (-\mathcal K_{\rho})^n \right) \A_0^{-1}$ satisfies
\begin{equation}\label{eq_Arhoinvuniform}
\left\| \A_{\rho}^{-1} v \right\|_0 \leq C_* \| v \|_1
\end{equation}
for all $v \in H^1(\Tset^2)$, with $C_* = 2 \| \A_0^{-1} \|$ independent of $\rho$, where $\| \A_0^{-1}\|$ is the norm of $\A_0^{-1}: H^1(\Tset^2) \to H^0(\Tset^2)$. In particular Theorem \ref{theorem_Arho} applies to all $\rho \in \Ucal$. Further smallness conditions on $\Ucal$ are imposed in the course of this section; each is of the form $|\rho|_4<\delta$ for some $\delta>0$. The following is the main result of this section.

\begin{theorem}\label{theorem_tame2}
If $\Ucal$ is sufficiently small then the map
\begin{equation}
V\Phi: \Ucal \times C^{\infty}_0(D) \to C^{\infty}(\S)
\end{equation}
defined by \eqref{eq_VPhidef} is well-defined and smooth tame, and $D\Phi(\rho) V\Phi(\rho) S = S$ for all $\rho \in \Ucal$ and $S \in C_0^{\infty}(D)$.
\end{theorem}

We prove that $V\Phi$ is a right inverse of $D\Phi$ in Section \ref{sec_rightinverse}. In Section \ref{sec_tametools2} we add some tools to those of Section \ref{sec_tametools}, which we use to deal with maps that depend linearly on a function. The operator $\A_{\rho}$ and its inverse are studied in Section \ref{sec_tameArho}, and the adjoint $\adj$ in Section \ref{sec_tameadjoint}. The proof of Theorem \ref{theorem_tame2} is completed in Section \ref{sec_prooftame2}.

\subsection{The Right Inverse}\label{sec_rightinverse}

\begin{lemma}\label{lemma_rightinverse}
If $\Ucal$ is sufficiently small then for all $\rho \in \Ucal$ and $S \in C^{\infty}_0(D)$, the function $\eta=V\Phi(\rho)S$ is a well-defined element of $C^{\infty}(\S)$, and $D\Phi(\rho)\eta = S$.
\end{lemma}

\begin{proof}
Write $v=W_{\rho}S \in C^{\infty}(\Tset^2)$. Since $v \in H^{\s+1}(\Tset^2)$ for all $\s \geq -1$, Theorem \ref{theorem_Arho} implies that $u=\A_{\rho}^{-1} v \in H^{\s}(\Tset^2)$ for all $\s \geq -1$, and so $u \in C^{\infty}(\Tset^2)$. Therefore $\psi_0 \cdot u \in C_c^{\infty}(U)$, and $\eta = \chi \cdot \adj(\psi_0 \cdot u)$ is well-defined. By part 3 of Lemma \ref{lemma_adjoint}, $\adj(\psi_0 \cdot u)$ is smooth outside the set $\frak B$ defined by \eqref{eq_badset}, and $\chi$ vanishes in a neighbourhood of $\frak B$, so $\eta \in C^{\infty}(\S)$. (This also follows from Lemma \ref{lemma_adjointformula} below.)

Since $\psi_0 \equiv 1$ in a neighbourhood of $D$ and $\psi_1 \equiv 0$ in a neighbourhood of $D$, there is an open set $V_0$ containing $D$ such that $\psi_0 \equiv 1$ and $\psi_1 \equiv 0$ on $V_0$. By \eqref{eq_normaltorus} and \eqref{eq_Arhodef} we have
\begin{equation}
\psi_0 \cdot L_{\rho} \eta = \N_{\rho} u = \A_{\rho} u - \psi_1 \B (\psi_1 \cdot u) = v - \psi_1 \B (\psi_1 \cdot u),
\end{equation}
and so $L_{\rho} \eta = v = W_{\rho} S$ on $V_0$. Recall from Lemma \ref{lemma_genfun} that $\Upsilon_{\rho}(x,\bar y) = (x,\upsilon_{F_{\rho}}(x,\bar y))$. By Lemma \ref{lemma_returnmaptame} we have $|\upsilon_{F_{\rho}}(x,\bar y)-\bar y| \leq C |\rho|_2$, so if $\Ucal$ is sufficiently small then $\Upsilon_{\rho}(D) \subset V_0$. Therefore, for $(x,\bar y) \in D$, \eqref{eq_Wrho} gives
\begin{equation}
L_{\rho} \eta \circ \Upsilon_{\rho}(x,\bar y) = W_{\rho} S \circ \Upsilon_{\rho}(x,\bar y) = \psi_0(\Upsilon_{\rho}(x,\bar y)) \, (\E S)(x,\bar y) = S(x,\bar y).
\end{equation}
Since $S(0,0)=0$, Lemma \ref{lemma_Phideriv} implies that $D\Phi(\rho)\eta = L_{\rho} \eta \circ \Upsilon_{\rho} - L_{\rho} \eta \circ \Upsilon_{\rho}(0,0) = S$, as required.
\end{proof}

\subsection{Tame Maps Depending Linearly on a Function}\label{sec_tametools2}

In this section we use two gradings on $C^{\infty}(\Tset^2)$: the $C^n$ norms $|\cdot|_n$ of Section \ref{sec_tametools}, and the Sobolev norms $\| \cdot \|_n$, $n \in \Nset_0$, defined by \eqref{eq_sobnorm}. We have $\| u \|_n \leq C_n |u|_n$, and, since $\sum_{k \in \Z^2} \langle k \rangle^{-4}<\infty$, the Cauchy-Schwarz inequality gives $|u|_n \leq C_n \| u\|_{n+2}$. Therefore the identity map of $C^{\infty}(\Tset^2)$ is a tame linear map from either grading to the other. Since a composition of tame maps is tame (Theorem 2.1.6 in § II of \cite{hamilton1982inverse}), a map into or out of $C^{\infty}(\Tset^2)$ is tame (respectively smooth tame) with respect to one of these gradings if and only if it is tame (respectively smooth tame) with respect to the other. We use this fact without further comment.

We will also use the following consequence of interpolation inequalities, which is Corollary 2.2.2 in § II of \cite{hamilton1982inverse}: if $f$ and $g$ are functions on compact domains, and $0 \leq j \leq n$, then
\begin{equation}\label{eq_interpolation}
|f|_j |g|_{n-j} \leq C_n \left( |f|_0 |g|_n + |f|_n |g|_0 \right).
\end{equation}
The proof in \cite{hamilton1982inverse} uses only the interpolation inequality $|f|_j \leq C |f|_0^{1-j/n} |f|_n^{j/n}$ for each of the two functions separately, so it applies when $f$ and $g$ are defined on different domains, and when the norms of one or both functions are replaced by Sobolev norms on $\Tset^2$, for which the interpolation inequality follows from H\"older's inequality applied to \eqref{eq_sobnorm}. More generally, applying \eqref{eq_interpolation} to derivatives of $f$ and $g$ of fixed orders, we have $|f|_{a+j} |g|_{b+n-j} \leq C_n ( |f|_a |g|_{b+n} + |f|_{a+n} |g|_b )$ for fixed $a,b \in \Nset_0$.

The following lemma is the analogue of Lemma \ref{lemma_smoothtame} for maps that depend on a function $u$ in addition to $\rho$. We use the notation of Definition \ref{def_tamefamily}; in particular $E_k=[-1,1]^k$.

\begin{lemma}\label{lemma_smoothtamelinear}
Let $X$ and $Y$ be compact domains, let $\delta>0$, and suppose that for each $\rho \in \Ucal_{\delta} = \{ \rho \in C^{\infty}(\S): |\rho|_4<\delta\}$ we are given a linear map $P_{\rho}: C^{\infty}(X) \to C^{\infty}(Y)$. For $k \in \Nset_0$, $\rho \in C^{\infty}(\S \times E_k)$ with $|\rho|_4<\delta$, and $u \in C^{\infty}(X \times E_k)$, write $(P_{\rho}u)(z,\lambda) = P_{\rho^{\lambda}} u^{\lambda} (z)$, where $u^{\lambda}=u(\cdot,\lambda)$. Suppose there are $s,t \in \Nset_0$ such that for all such $k$, $\rho$, and $u$ we have $P_{\rho}u \in C^{\infty}(Y \times E_k)$ and
\begin{equation}\label{eq_smoothtamelinearhyp}
|P_{\rho}u|_n \leq C_{n,k} \left( |u|_{n+t} + |\rho|_{n+s} |u|_t \right)
\end{equation}
for all $n \in \Nset_0$, where the constants $C_{n,k}$ do not depend on $\rho$ or $u$. Then the map
\begin{equation}
P: \Ucal_{\delta} \times C^{\infty}(X) \to C^{\infty}(Y), \quad (\rho,u) \mapsto P_{\rho}u
\end{equation}
is smooth tame.
\end{lemma}

\begin{proof}
The proof is the same as that of Lemma \ref{lemma_smoothtame}, with the following modifications. The derivatives of $P$ are given by
\begin{equation}
D^kP(\rho,u)\{(\eta_1,v_1), \ldots, (\eta_k,v_k)\} = \left. \frac{\partial^k}{\partial \lambda_1 \cdots \partial \lambda_k} \right|_{\lambda=0} P_{\rho+\lambda_1 \eta_1 + \cdots + \lambda_k \eta_k} \left( u + \lambda_1 v_1 + \cdots + \lambda_k v_k \right),
\end{equation}
which is proved exactly as \eqref{eq_smoothtamederivs}. Fix $\delta' \in (0,\delta)$, $k \in \Nset$, $\rho$ with $|\rho|_4 \leq \delta'$, $u \in C^{\infty}(X)$, and $(\eta_j,v_j) \in C^{\infty}(\S) \times C^{\infty}(X)$ for $j=1, \ldots, k$. Let $t_j = \frac{\delta-\delta'}{2k(1+|\eta_j|_4)} \leq 1$, and consider the families
\begin{equation}
\tilde\rho(q,\lambda) = \rho(q) + \sum_{j=1}^k \lambda_j t_j \eta_j(q), \quad \tilde u(z,\lambda) = u(z) + \sum_{j=1}^k \lambda_j t_j v_j(z).
\end{equation}
Then $|\tilde\rho|_4<\delta$, $|\tilde\rho|_m \leq |\rho|_m + \sum_j t_j |\eta_j|_m$, and $|\tilde u|_m \leq |u|_m + \sum_j t_j |v_j|_m$ for all $m$. Since $D^kP(\rho,u)$ is $k$-linear in the pairs $(\eta_j,v_j)$, \eqref{eq_smoothtamelinearhyp} applied to $G=P_{\tilde\rho} \tilde u$ yields
\begin{align}
& \left| D^k P(\rho,u)\{(\eta_1,v_1), \ldots, (\eta_k,v_k)\} \right|_n \leq \left( \prod_{j=1}^k t_j \right)^{-1} |G|_{n+k} \\
& \quad \leq C \prod_{j=1}^k (1+|\eta_j|_4) \left( |u|_{n+k+t} + \sum_{i=1}^k |v_i|_{n+k+t} + \left( |\rho|_{n+k+s} + \sum_{i=1}^k |\eta_i|_{n+k+s} \right) \left( |u|_t + \sum_{i=1}^k |v_i|_t \right)\right). \label{eq_smoothtamelinearests}
\end{align}
In a neighbourhood of a given point $(\rho_0,u_0,\eta_0,v_0)$ on which $|\rho|_4 < \delta'$ and the norms $|\eta_j|_4$, $|u|_t$, $|v_j|_t$ are bounded, this is a tame estimate of degree $k+\max\{s,t\}$. The same holds for $k=0$, directly from \eqref{eq_smoothtamelinearhyp}. Continuity of $D^kP$ is proved as in Lemma \ref{lemma_smoothtame}, using the family $\rho'+\tau(\rho-\rho')$, $u'+\tau(u-u')$ with $\tau \in [0,1]$ as an additional parameter, together with \eqref{eq_smoothtamelinearests} for $D^{k+1}P$, and multilinearity in the pairs $(\eta_j,v_j)$.
\end{proof}

Finally, we use the following results of Hamilton. Every continuous linear map that satisfies a tame estimate is smooth tame, since its first derivative is the map itself and its higher derivatives vanish. A composition of smooth tame maps is smooth tame; this follows from Theorem 2.1.6 in § II of \cite{hamilton1982inverse} and the chain rule. Moreover, if $P_1$ and $P_2$ are smooth tame then so is $(\rho,u) \mapsto (\rho,P_1(\rho,u))$, and so is $P_1+P_2$ when it is defined. The last ingredient is the following theorem.

\begin{theorem}[Theorem 3.1.1, § II \cite{hamilton1982inverse}]\label{theorem_hamiltoninverse}
Let $\Fcal$, $\mathcal H$, $\mathcal K$ be graded spaces, $\Ucal \subset \Fcal$ an open set, and $L : \Ucal \times \mathcal H \to \mathcal K$ a smooth tame family of linear maps. Suppose that the equation $L(f)h=k$ has a unique solution $h$ for all $f \in \Ucal$ and $k \in \mathcal K$, and that the family of inverses $V(f)k=h$ is continuous and tame as a map $V:\Ucal \times \mathcal K \to \mathcal H$. Then $V$ is a smooth tame map.
\end{theorem}

\subsection{Tame Estimates on $\A_{\rho}$ and its Inverse}\label{sec_tameArho}

Denote by $\mathscr K$ the space of $b \in C^{\infty}(\Tset^2 \times [0,r_0] \times \Tset)$ such that $b(x,y,r,\a)=0$ unless both $(x,y)$ and $(x+r\cos\a,y+r\sin\a)$ belong to $\operatorname{supp} \psi_0$. For $b \in \mathscr K$ and $u \in C^{\infty}(\Tset^2)$ define
\begin{equation}\label{eq_Nbdef}
\N[b]u(x,y) = \int_{\Tset} \int_0^{r_0} u(x+r\cos\a,y+r\sin\a) \, b(x,y,r,\a) \, dr \, d\a,
\end{equation}
so that $\N_{\rho} = \N[b_{\rho}]$ by \eqref{eq_normaloppolar}, and $b_{\rho} \in \mathscr K$ by Theorem \ref{theorem_tame1}. Note that $\partial_x b, \partial_y b \in \mathscr K$ whenever $b \in \mathscr K$. Moreover, since $\operatorname{supp}\psi_0$ is a compact subset of the disc $U$ of radius $r_U$ and $r_0=2r_U$, every $b \in \mathscr K$ is compactly supported in $U \times [0,r_0) \times \Tset$. Therefore Lemmas \ref{lemma_normalsobolev1} and \ref{lemma_normalsobolev2}, as in the proof of Theorem \ref{theorem_normalsobolev}, imply that
\begin{equation}\label{eq_Nbsobolev0}
\| \N[b] u \|_{1} \leq C |b|_6 \| u \|_0
\end{equation}
for all $b \in \mathscr K$ and $u \in C^{\infty}(\Tset^2)$.

\begin{lemma}\label{lemma_Nbtame}
We have the following.
\begin{enumerate}[(i)]
\item \label{item_Nbtame1}
Let $k \in \Nset_0$, let $b \in C^{\infty}(\Tset^2 \times [0,r_0] \times \Tset \times E_k)$ such that $b(\cdot,\lambda) \in \mathscr K$ for all $\lambda \in E_k$, and let $u \in C^{\infty}(\Tset^2 \times E_k)$. Define $(\N[b]u)(x,y,\lambda) = \N[b(\cdot,\lambda)]u(\cdot,\lambda)(x,y)$. Then
\begin{equation}\label{eq_NbtameCn}
| \N[b] u |_n \leq C_n \left( |b|_0 |u|_n + |b|_n |u|_0 \right)
\end{equation}
for all $n \in \Nset_0$.
\item \label{item_Nbtame2}
For all $b \in \mathscr K$, $u \in C^{\infty}(\Tset^2)$, and $n \in \Nset_0$ we have
\begin{equation}\label{eq_Nbtamesob}
\| \N[b] u \|_{n+1} \leq C_n \left( |b|_6 \| u \|_n + |b|_{n+6} \|u\|_0 \right).
\end{equation}
\end{enumerate}
\end{lemma}

\begin{proof}
For $z \in \{x,y\}$, differentiating \eqref{eq_Nbdef} under the integral sign gives
\begin{equation}\label{eq_NbLeibniz}
\partial_z \left( \N[b] u \right) = \N[\partial_z b] u + \N[b] \partial_z u,
\end{equation}
and the same formula holds for derivatives with respect to the parameters $\lambda$ in part (\textit{\ref{item_Nbtame1}}). Therefore, for any multi-index $\beta$ we have
\begin{equation}\label{eq_NbLeibniz2}
\partial^{\beta} \left( \N[b] u \right) = \sum_{\beta_1+\beta_2=\beta} \binom{\beta}{\beta_1} \N[\partial^{\beta_2} b] \, \partial^{\beta_1} u.
\end{equation}
Since $|\N[b']u'|_0 \leq 2\pi r_0 |b'|_0 |u'|_0$, it follows that $|\N[b]u|_n \leq C_n \sum_{j=0}^n |b|_{n-j} |u|_j$, which implies \eqref{eq_NbtameCn} by \eqref{eq_interpolation}.

As for part (\textit{\ref{item_Nbtame2}}), note that $\langle k \rangle^{2n} \leq C_n \sum_{|\beta| \leq n} |k^{\beta}|^2$ for all $k \in \Z^2$, where $k^{\beta}=k_1^{\beta_1}k_2^{\beta_2}$, so \eqref{eq_sobnorm} implies that $\| w \|_{n+1} \leq C_n \sum_{|\beta| \leq n} \| \partial^{\beta} w \|_1$. Applying this to $w=\N[b]u$, and using \eqref{eq_NbLeibniz2} and \eqref{eq_Nbsobolev0}, we find that
\begin{equation}
\| \N[b] u \|_{n+1} \leq C_n \sum_{|\beta_1|+|\beta_2| \leq n} \| \N[\partial^{\beta_2} b] \partial^{\beta_1} u \|_1 \leq C_n \sum_{j=0}^n |b|_{n-j+6} \| u\|_j.
\end{equation}
Then \eqref{eq_Nbtamesob} follows from \eqref{eq_interpolation}.
\end{proof}

\begin{lemma}\label{lemma_Arhosmoothtame}
The map $\Ucal \times C^{\infty}(\Tset^2) \to C^{\infty}(\Tset^2)$, $(\rho,u) \mapsto \A_{\rho} u$ is a smooth tame family of linear maps.
\end{lemma}

\begin{proof}
By \eqref{eq_Arhodef} we have $\A_{\rho}u = \N[b_{\rho}]u + \psi_1 \B(\psi_1 \cdot u)$. The map $u \mapsto \psi_1 \B(\psi_1 \cdot u)$ does not depend on $\rho$, and it is continuous and tame since $\|\B w\|_{n+1}=\|w\|_n$ and $\| \psi_1 \cdot w \|_n \leq C_n \| w \|_n$; therefore it is smooth tame. As for the first term, we apply Lemma \ref{lemma_smoothtamelinear} with $X=Y=\Tset^2$ and $P_{\rho} u = \N[b_{\rho}]u$. By Theorem \ref{theorem_tame1} (in the form of Definition \ref{def_tamefamily}, with the loss $3$ obtained in its proof), for $\rho \in C^{\infty}(\S \times E_k)$ with $|\rho|_4<\delta_0$, the kernel $b_{\rho}$ is smooth in all variables including $\lambda$, and $|b_{\rho}|_n \leq |b_0|_n + C_n |\rho|_{n+3}$. Therefore part (\textit{\ref{item_Nbtame1}}) of Lemma \ref{lemma_Nbtame} gives
\begin{equation}
| \N[b_{\rho}] u |_n \leq C_n \left( |b_{\rho}|_0 |u|_n + |b_{\rho}|_n |u|_0 \right) \leq C_n \left( |u|_n + |\rho|_{n+3} |u|_0 \right),
\end{equation}
which is \eqref{eq_smoothtamelinearhyp} with $s=3$ and $t=0$. Lemma \ref{lemma_smoothtamelinear} thus implies that $(\rho,u) \mapsto \N[b_{\rho}]u$ is smooth tame.
\end{proof}

We now prove a tame estimate for the inverse of $\A_{\rho}$, which exists by Theorem \ref{theorem_Arho}.

\begin{lemma}\label{lemma_Arhoinvtame}
For each $n \in \Nset_0$ there is $C_n>0$ such that
\begin{equation}\label{eq_Arhoinvtame}
\| \A_{\rho}^{-1} v \|_n \leq C_n \left( \| v\|_{n+1} + |\rho|_{n+10} \| v \|_1 \right)
\end{equation}
for all $\rho \in \Ucal$ and $v \in C^{\infty}(\Tset^2)$.
\end{lemma}

\begin{proof}
Write $\A = \A_{\rho}$. By Theorem \ref{theorem_Arho} we have $\A_{\rho}^{-1}v \in C^{\infty}(\Tset^2)$ for $v \in C^{\infty}(\Tset^2)$, so it is enough to prove that
\begin{equation}\label{eq_Arhoinvtameclaim}
\| u \|_n \leq C_n \left( \| \A u\|_{n+1} + |\rho|_{n+10} \| \A u \|_1 \right)
\end{equation}
for all $u \in C^{\infty}(\Tset^2)$. We proceed by induction on $n$. The case $n=0$ is \eqref{eq_Arhoinvuniform}. We first collect some bounds on $b_{\rho}$. By Theorem \ref{theorem_tame1} we have $|b_{\rho}|_m \leq |b_0|_m + C_m |\rho|_{m+3}$ for all $m \in \Nset_0$. In particular, since $|\rho|_{10} \leq |\rho|_{11} < \delta_2$, we have
\begin{equation}\label{eq_brhobounds}
|b_{\rho}|_7 \leq C, \quad |b_{\rho}|_{n+7} \leq C_n \left( 1 + |\rho|_{n+10} \right).
\end{equation}

Suppose \eqref{eq_Arhoinvtameclaim} holds for some $n \in \Nset_0$. Let $u \in C^{\infty}(\Tset^2)$ and $z \in \{x,y\}$. By \eqref{eq_NbLeibniz}, and since $\partial_z \B = \B \partial_z$, differentiating $\A u = \N[b_{\rho}]u + \psi_1 \B(\psi_1 \cdot u)$ yields
\begin{equation}\label{eq_Arhoderivcomm}
\A \partial_z u = \partial_z \A u - \N[\partial_z b_{\rho}] u - R_z u, \quad R_z u = (\partial_z \psi_1) \cdot \B(\psi_1 \cdot u) + \psi_1 \cdot \B((\partial_z \psi_1) \cdot u).
\end{equation}
Since $\B$ gains one derivative and multiplication by a fixed smooth function is bounded on each $H^m(\Tset^2)$, we have $\| R_z u \|_{m+1} \leq C_m \| u \|_m$ for all $m$. By part (\textit{\ref{item_Nbtame2}}) of Lemma \ref{lemma_Nbtame} and \eqref{eq_brhobounds},
\begin{equation}
\| \N[\partial_z b_{\rho}] u \|_{n+1} \leq C_n \left( |b_{\rho}|_7 \| u \|_n + |b_{\rho}|_{n+7} \|u\|_0 \right) \leq C_n \left( \| u \|_n + (1+|\rho|_{n+10}) \| u \|_0 \right).
\end{equation}
Therefore \eqref{eq_Arhoderivcomm} gives
\begin{equation}
\| \A \partial_z u \|_{n+1} \leq \| \A u \|_{n+2} + C_n \left( \| u \|_n + |\rho|_{n+10} \| u \|_0 \right), \quad \| \A \partial_z u \|_{1} \leq \| \A u \|_{2} + C \| u \|_0,
\end{equation}
where the second inequality is the case $n=0$ of the first. Applying the inductive hypothesis \eqref{eq_Arhoinvtameclaim} to $\partial_z u$, we obtain
\begin{equation}
\| \partial_z u \|_n \leq C_n \left( \| \A u \|_{n+2} + \| u \|_n + |\rho|_{n+10} \| u \|_0 + |\rho|_{n+10} \| \A u \|_2 \right).
\end{equation}
We bound the terms on the right-hand side as follows. By the inductive hypothesis and the case $n=0$,
\begin{equation}
\| u \|_n \leq C_n \left( \| \A u\|_{n+2} + |\rho|_{n+11} \| \A u \|_1 \right), \quad \| u \|_0 \leq C \| \A u \|_1.
\end{equation}
Moreover \eqref{eq_interpolation}, applied to the norms $|\rho|_{10+j}$ and $\| \A u \|_{1+(n+1)-j}$ with $j=n$, together with $|\rho|_{10} < \delta_2$, gives
\begin{equation}
|\rho|_{n+10} \| \A u \|_2 \leq C_n \left( |\rho|_{10} \| \A u \|_{n+2} + |\rho|_{n+11} \| \A u \|_1 \right) \leq C_n \left( \| \A u \|_{n+2} + |\rho|_{n+11} \| \A u \|_1 \right).
\end{equation}
Combining the last three estimates, and using $\| u \|_{n+1} \leq C_n ( \| u \|_n + \| \partial_x u \|_n + \| \partial_y u \|_n)$, we obtain
\begin{equation}
\| u \|_{n+1} \leq C_n \left( \| \A u \|_{n+2} + |\rho|_{n+11} \| \A u \|_1 \right),
\end{equation}
which is \eqref{eq_Arhoinvtameclaim} with $n+1$ in place of $n$.
\end{proof}

\begin{proposition}\label{prop_Arhoinvsmoothtame}
The map $\Ucal \times C^{\infty}(\Tset^2) \to C^{\infty}(\Tset^2)$, $(\rho,v) \mapsto \A_{\rho}^{-1}v$ is smooth tame.
\end{proposition}

\begin{proof}
We apply Theorem \ref{theorem_hamiltoninverse} with $L(\rho)u=\A_{\rho}u$, which is a smooth tame family of linear maps by Lemma \ref{lemma_Arhosmoothtame}. By Theorem \ref{theorem_Arho}, for all $\rho \in \Ucal$ and $v \in C^{\infty}(\Tset^2)$ the equation $\A_{\rho} u = v$ has a unique solution $u \in C^{\infty}(\Tset^2)$. Write $V(\rho)v=\A_{\rho}^{-1}v$. By Lemma \ref{lemma_Arhoinvtame}, $V$ satisfies a tame estimate of degree $10$ in a neighbourhood of each point (namely, any neighbourhood on which $\|v\|_1$ is bounded). It remains to prove that $V$ is continuous. Let $(\rho,v), (\rho',v') \in \Ucal \times C^{\infty}(\Tset^2)$. Then
\begin{equation}
V(\rho)v - V(\rho')v' = V(\rho)(v-v') + V(\rho) \left( \A_{\rho'} - \A_{\rho} \right) V(\rho') v' = V(\rho)(v-v') + V(\rho) \, \N[b_{\rho'}-b_{\rho}] \, V(\rho') v'.
\end{equation}
Fix $n \in \Nset_0$. By Lemma \ref{lemma_Arhoinvtame} the $H^n$ norm of the first term tends to $0$ as $v' \to v$ in $C^{\infty}(\Tset^2)$. As for the second term, Lemmas \ref{lemma_Arhoinvtame} and \ref{lemma_Nbtame} give
\begin{equation}
\left\| V(\rho) \, \N[b_{\rho'}-b_{\rho}] \, V(\rho') v' \right\|_n \leq C_n \left( 1 + |\rho|_{n+10} \right) \left( |b_{\rho'}-b_{\rho}|_6 \, \| V(\rho')v'\|_{n+1} + |b_{\rho'}-b_{\rho}|_{n+7} \, \| V(\rho')v'\|_0 \right).
\end{equation}
For $(\rho',v')$ in a neighbourhood of $(\rho,v)$, Lemma \ref{lemma_Arhoinvtame} implies that $\| V(\rho')v'\|_{n+1}$ and $\| V(\rho')v'\|_0$ are bounded. Since $\rho \mapsto b_{\rho}$ is continuous with values in $C^{\infty}(\Tset^2 \times [0,r_0] \times \Tset)$ by Theorem \ref{theorem_tame1}, the right-hand side tends to $0$ as $\rho' \to \rho$ in $C^{\infty}(\S)$. Therefore $V$ is continuous, and Theorem \ref{theorem_hamiltoninverse} implies that $V$ is smooth tame.
\end{proof}

\subsection{Tame Estimates on the Adjoint $\adj$}\label{sec_tameadjoint}

In this section we prove that $(\rho,u) \mapsto \chi \cdot \adj(\psi_0 \cdot u)$ is smooth tame. We continue to use the convention described at the beginning of Section \ref{section_theorembrho}, so that $\rho$ may depend on a parameter $\lambda \in E_k$, and $\delta>0$ is a constant that is decreased finitely many times. Recall the open disc $U_0$ of Section \ref{section_theorembrho}, which satisfies $\operatorname{supp}\psi_0 \subset U_0 \Subset U$, and fix open discs $U_3$, $U_4$, $U_5$ centred at the origin such that $U_0 \Subset U_5 \Subset U_4 \Subset U_3 \Subset U$.

First we consider the backward flow. For $(\tilde x,\tilde y) \in \overline{U_3}$ and $\t \in [0,2\pi]$ we write
\begin{equation}
\Phi^b_{\rho}(\tilde x,\tilde y,\t) = \phi^{-\t}_{K_{\rho}}(\tilde x,\tilde y;\t),
\end{equation}
which is the point at time $0$ of the orbit of the flow of $K_{\rho}$ that passes through $(\tilde x,\tilde y)$ at time $\t$. Note that $\Phi^b_0(\tilde x,\tilde y,\t)=(\tilde x,\tilde y)$, since $K_0 \equiv -1$.

\begin{lemma}\label{lemma_backwardflow}
If $\delta$ is sufficiently small then $\Phi^b_{\rho}$ is well-defined on $\overline{U_3} \times [0,2\pi]$, takes values in the disc $U'$ of Lemma \ref{lemma_flowtame}, and depends tamely on $\rho$ with loss $1$.
\end{lemma}

\begin{proof}
For fixed $\t$, the function $\xi(s) = \phi^{-s}_{K_{\rho}}(\tilde x,\tilde y;\t)$, $s \in [0,\t]$, is the point at time $\t-s$ of the orbit passing through $(\tilde x,\tilde y)$ at time $\t$. It satisfies the integral equation
\begin{equation}
\xi(s) = (\tilde x,\tilde y) + \int_0^s Y_{\rho} \left( \xi(\sigma); \sigma,\t \right) \, d\sigma, \quad Y_{\rho}(\xi;\sigma,\t) = - X_{\rho}(\xi;\t-\sigma),
\end{equation}
which is of the same form as \eqref{eq_phikrhointegeq}, with the vector field $X_{\rho}$ replaced by $Y_{\rho}$, and with $\t$ playing the role of an additional parameter. Since $(\sigma,\t) \mapsto \t-\sigma$ is a fixed linear map, \eqref{eq_lemmahamiltontame2} and \eqref{eq_lemmaests2} give $|Y_{\rho}|_n \leq C_n |X_{\rho}|_n \leq C_n |\rho|_{n+1}$. Since $|Y_{\rho}|_0$ is small, $\xi(s)$ remains in $U'$ for $s \in [0,2\pi]$ if $\delta$ is small. The proof of \eqref{eq_lemmaests3}, together with the remark following the proof of Lemma \ref{lemma_flowtame} on parameters, therefore gives $|\xi - (\tilde x,\tilde y)|_n \leq C_n |\rho|_{n+1}$, where $\xi$ is regarded as a function of $(\tilde x,\tilde y,s,\t)$ (and $\lambda$). Since $\Phi^b_{\rho}(\tilde x,\tilde y,\t)$ is the value of this function at $s=\t$, the lemma follows from \eqref{eq_lemmahamiltontame2}.
\end{proof}

Next we express $\adj$ in the coordinates of Section \ref{sec_coordinates}. Denote by $T^1 \S$ the round unit tangent bundle of $\S$, which is a compact $3$-manifold, and by $\pi:T^1 \S \to \S$ the projection. Denote by $O$ the open subset of $T^1\S$ consisting of $(q,v)$ such that the great circle through $q$ with direction $v$ is not the equator. By Section \ref{sec_coordinates}, the map
\begin{equation}
\iota : \Tset \times (-1,1) \times \Tset \to O, \quad \iota(x,c,\t) = \left( q(x,c,\t), \partial_{\t} q(x,c,\t) \right),
\end{equation}
where $q(x,\cos i,\t)$ is defined by \eqref{eq_pqdelaunay}, is a diffeomorphism. Let $(q,p) \in S_{\rho} T^* \S$, identify the covector $p$ with a tangent vector via the round metric, and write $(q,p/|p|) = \iota(x,c,\t)$. Since $|p|_{g_{\rho}} = e^{-\rho(q)} |p|$, the coordinates of Section \ref{sec_coordinates} of $(q,p)$ are
\begin{equation}\label{eq_adjcoords}
(\tilde x,\tilde y,\t,\T) = \left( x, e^{\rho(q)} c, \t, e^{\rho(q)} \right).
\end{equation}
Define $H_{\rho}$ on $\overline{U_4} \times \Tset$ by
\begin{equation}
H_{\rho}(x,c,\t) = \Phi^b_{\rho} \left( x, e^{\rho(q(x,c,\t))} c, \t \right),
\end{equation}
where $\t \in \Tset$ is represented in $[0,2\pi)$; this is well-defined if $\delta$ is small, since then $(x,e^{\rho(q(x,c,\t))}c) \in U_3$ whenever $(x,c) \in \overline{U_4}$. Note that $H_{\rho}$ is smooth on $\overline{U_4} \times J_1$, since $J_1 \subset (0,2\pi)$. Fix functions $\zeta_3 \in C^{\infty}(\Tset)$ and $\zeta_4 \in C^{\infty}(\R^2)$ such that $0 \leq \zeta_3, \zeta_4 \leq 1$; $\zeta_3 \equiv 1$ on $J_0$ and $\operatorname{supp} \zeta_3$ is contained in the interior of $J_1$, where $J_0$ and $J_1$ are defined by \eqref{eq_Jintsdef}; and $\zeta_4 \equiv 1$ on $U_5$ and $\operatorname{supp} \zeta_4 \subset U_4$. Let $Z(x,c,\t) = \zeta_4(x,c) \, \zeta_3(\t)$. Since $\operatorname{supp} \zeta_3$ does not contain $0$, the function $Z \cdot (f \circ H_{\rho})$ is smooth on $\Tset \times (-1,1) \times \Tset$ for every $f \in C^{\infty}(\Tset^2)$, if $\delta$ is small.

\begin{lemma}\label{lemma_adjointformula}
If $\delta$ is sufficiently small then for all $u \in C^{\infty}(\Tset^2)$ we have
\begin{equation}\label{eq_adjointformula}
\chi \cdot \adj (\psi_0 \cdot u) = - \chi \cdot \pi_* \left( \left( Z \cdot (\psi_0 \cdot u) \circ H_{\rho}\right) \circ \iota^{-1}\right),
\end{equation}
where the function $(Z \cdot (\psi_0 \cdot u) \circ H_{\rho}) \circ \iota^{-1}$ is extended by zero from $O$ to $T^1\S$, and $\pi_* f (q) = \int_{T^1_q \S} f \, d\f$ denotes integration over the fibres of $\pi$ with respect to the angle $\f$.
\end{lemma}

\begin{proof}
Fix $q \in \S$. As in the proof of Lemma \ref{lemma_adjoint}, the measure $dp$ in \eqref{eq_adjoint} is the angle measure on the unit circle $\{ |p|_{g_{\rho}}=1 \}$ in $T^*_q\S$, which we identify with $T^1_q\S$ via $p \mapsto v=p/|p|$; angles are the same for $g_{\rho}$ and $g_0$ since the metrics are conformal. Therefore
\begin{equation}
\chi(q) \, \adj(\psi_0 \cdot u)(q) = - \int_{T^1_q\S} \chi(q) \, (\psi_0 \cdot u)(\beta_{\rho}(p,q)) \, d\f(v).
\end{equation}
The set of $v \in T^1_q\S$ for which $(q,v) \notin O$ has measure zero, so it suffices to prove that for all $(q,v) \in O$ we have
\begin{equation}\label{eq_adjointformulaclaim}
\chi(q) \, (\psi_0 \cdot u)(\beta_{\rho}(p,q)) = \chi(q) \, Z(x,c,\t) \, (\psi_0 \cdot u)(H_{\rho}(x,c,\t))
\end{equation}
where $\iota(x,c,\t)=(q,v)$, and the coordinates of $(q,p)$ are given by \eqref{eq_adjcoords}. Recall from Definition \ref{def_adjoint} that $\beta_{\rho}(p,q) = \phi^{-\t}_{K_{\rho}}(\tilde x,\tilde y;\t)$ with $\t \in [0,2\pi)$, so that $\beta_{\rho}(p,q)=H_{\rho}(x,c,\t)$ whenever $(\tilde x,\tilde y) \in \overline{U_3}$.

Suppose first that the left-hand side of \eqref{eq_adjointformulaclaim} is nonzero. Then $\chi(q) \neq 0$ and $(x_0,y_0) = \beta_{\rho}(p,q) \in \operatorname{supp} \psi_0$. By the definition of $\beta_{\rho}$, the orbit of the flow of $K_{\rho}$ starting at $(x_0,y_0)$ at time $0$ passes through $(\tilde x,\tilde y)$ at time $\t$, so $q = \g_{\rho}(x_0,y_0;\t)$. Since $\chi(q) \neq 0$, part (\textit{\ref{item_hatarcs3}}) of Lemma \ref{lemma_hatarcs} implies $\t \in J_0$, so $\zeta_3(\t)=1$. Moreover, by Lemma \ref{lemma_flowtame}, $|(\tilde x,\tilde y)-(x_0,y_0)| \leq C \delta$, and by \eqref{eq_adjcoords}, $|(x,c)-(\tilde x,\tilde y)| \leq |\tilde y| \, | e^{-\rho(q)} - 1| \leq C \delta$. Since $\operatorname{supp}\psi_0 \subset U_0 \Subset U_5$, it follows that $(x,c) \in U_5$ and $(\tilde x,\tilde y) \in U_3$ if $\delta$ is small. Therefore $Z(x,c,\t)=1$ and $H_{\rho}(x,c,\t)=\beta_{\rho}(p,q)$, so both sides of \eqref{eq_adjointformulaclaim} are equal.

Suppose now that the left-hand side of \eqref{eq_adjointformulaclaim} vanishes, and that $Z(x,c,\t) \neq 0$. Then $(x,c) \in U_4$, so $(\tilde x,\tilde y) = (x,e^{\rho(q)}c) \in U_3$ if $\delta$ is small, and so $H_{\rho}(x,c,\t)=\beta_{\rho}(p,q)$. Therefore the right-hand side of \eqref{eq_adjointformulaclaim} equals $Z(x,c,\t)$ times the left-hand side, which vanishes. Finally, if $Z(x,c,\t)=0$ then both sides vanish, since we have already shown that the left-hand side vanishes when $Z(x,c,\t) \neq 1$. This proves \eqref{eq_adjointformulaclaim}, and hence the lemma.
\end{proof}

\begin{lemma}\label{lemma_adjointtame}
If $\delta$ is sufficiently small then the map
\begin{equation}
\Ucal_{\delta} \times C^{\infty}(\Tset^2) \to C^{\infty}(\S), \quad (\rho,u) \mapsto \chi \cdot \adj (\psi_0 \cdot u)
\end{equation}
is smooth tame.
\end{lemma}

\begin{proof}
By Lemma \ref{lemma_adjointformula} the map is the composition of $(\rho,u) \mapsto Z \cdot (\psi_0 \cdot u) \circ H_{\rho}$ with the following maps, which are continuous, linear, tame, and independent of $\rho$: composition with $\iota^{-1}$ followed by extension by zero, which maps functions on $\Tset \times (-1,1) \times \Tset$ supported in the compact set $\operatorname{supp} Z$ to $C^{\infty}(T^1\S)$; fibre integration $\pi_*: C^{\infty}(T^1 \S) \to C^{\infty}(\S)$, which satisfies $|\pi_* f|_n \leq C_n |f|_n$ since derivatives with respect to $q$ can be taken under the integral sign in local trivialisations of $T^1\S$; and multiplication by $\chi$. Therefore it suffices to prove that $(\rho,u) \mapsto Z \cdot (\psi_0 \cdot u) \circ H_{\rho}$ is smooth tame, as a map into $C^{\infty}(\overline{U_4} \times J_1)$, the norms on which control those on $\Tset \times (-1,1) \times \Tset$ since $Z \cdot (\psi_0 \cdot u) \circ H_{\rho}$ vanishes outside $\overline{U_4} \times \operatorname{supp}\zeta_3$, which is a compact subset of the interior of $\overline{U_4} \times J_1$.

We apply Lemma \ref{lemma_smoothtamelinear} with $X=\Tset^2$, $Y = \overline{U_4} \times J_1$, and $P_{\rho}u = Z \cdot (\psi_0 \cdot u) \circ H_{\rho}$. As in the proof of Lemma \ref{lemma_flowtame}, $|e^{\rho \circ q}-1|_n \leq C_n |\rho|_n$, so Lemma \ref{lemma_backwardflow} and Lemma \ref{lemma_tameclosure} imply that $H_{\rho}$ depends tamely on $\rho$ with loss $1$, and $H_0(x,c,\t)=(x,c)$. In particular $|H_{\rho}|_1 \leq M$ for a constant $M$, and $|H_{\rho}|_n \leq C_n (1+|\rho|_{n+1})$. For families $\rho \in C^{\infty}(\S \times E_k)$ with $|\rho|_4<\delta$ and $u \in C^{\infty}(\Tset^2 \times E_k)$, we apply \eqref{eq_lemmahamiltontame2} to the composition of $\psi_0 \cdot u$ with $(z,\lambda) \mapsto (H_{\rho}(z,\lambda),\lambda)$, and \eqref{eq_lemmahamiltontame1} to the product with $Z$, to obtain
\begin{equation}
|P_{\rho}u|_n \leq C_n \left( |u|_n + |u|_1 \left( 1 + |\rho|_{n+1} \right) \right) \leq C_n \left( |u|_{n+1} + |\rho|_{n+1} |u|_1 \right).
\end{equation}
This is \eqref{eq_smoothtamelinearhyp} with $s=t=1$, so Lemma \ref{lemma_smoothtamelinear} completes the proof.
\end{proof}

\subsection{Proof of Theorem \ref{theorem_tame2}}\label{sec_prooftame2}

It remains to deal with $W_{\rho}$.

\begin{lemma}\label{lemma_Wrhotame}
If $\delta$ is sufficiently small then the map
\begin{equation}
\Ucal_{\delta} \times C^{\infty}(D') \to C^{\infty}(\Tset^2), \quad (\rho,f) \mapsto \psi_0 \cdot f \circ \Upsilon_{\rho}^{-1}
\end{equation}
is smooth tame.
\end{lemma}

\begin{proof}
By Lemma \ref{lemma_genfun}, $\Upsilon_{\rho}^{-1}(x,y)=(x,F_{\rho,2}(x,y))$, where $F_{\rho}=(F_{\rho,1},F_{\rho,2})$ is the return map. Fix a closed disc $D''$ such that $\operatorname{supp}\psi_0 \subset \operatorname{int} D''$ and $D'' \subset \operatorname{int} D'$, and let $g_{\rho}$ be the restriction of $\Upsilon_{\rho}^{-1}$ to $D''$. By \eqref{eq_lemmaests3} we have $|g_{\rho}-\id|_n \leq |\phi_{K_{\rho}}-\id|_n \leq C_n |\rho|_{n+1}$, so $g_{\rho}(D'') \subset D'$ if $\delta$ is small, $|g_{\rho}|_1 \leq M$, and $|g_{\rho}|_n \leq C_n (1+|\rho|_{n+1})$; this also holds for families. Since $\psi_0 \cdot f \circ g_{\rho}$ vanishes near the boundary of $D''$, its $C^n$ norm on $\Tset^2$ equals its $C^n$ norm on $D''$. Therefore \eqref{eq_lemmahamiltontame1} and \eqref{eq_lemmahamiltontame2} imply that, for families,
\begin{equation}
\left| \psi_0 \cdot f \circ g_{\rho} \right|_n \leq C_n \left( |f|_n + |f|_1 \left(1+ |\rho|_{n+1} \right) \right) \leq C_n \left( |f|_{n+1} + |\rho|_{n+1} |f|_1 \right).
\end{equation}
This is \eqref{eq_smoothtamelinearhyp} with $s=t=1$, so the lemma follows from Lemma \ref{lemma_smoothtamelinear}.
\end{proof}

\begin{proof}[Proof of Theorem \ref{theorem_tame2}]
Let $\Ucal$ be so small that $\Ucal \subset \Ucal_0 \cap \Ucal_{\delta}$, where $\delta$ is such that Lemmas \ref{lemma_adjointtame} and \ref{lemma_Wrhotame} hold, that $|\rho|_{11}<\delta_2$ for $\rho \in \Ucal$, and that Lemma \ref{lemma_rightinverse} holds. By Lemma \ref{lemma_rightinverse}, $V\Phi$ is well-defined and $D\Phi(\rho)V\Phi(\rho)S=S$. By \eqref{eq_Wrho} and \eqref{eq_VPhidef}, $V\Phi$ is the composition of the maps
\begin{align}
(\rho,S) \mapsto{}& (\rho, \E S) \in \Ucal \times C^{\infty}(D'), \\
(\rho,f) \mapsto{}& (\rho, \psi_0 \cdot f \circ \Upsilon_{\rho}^{-1}) \in \Ucal \times C^{\infty}(\Tset^2), \\
(\rho,v) \mapsto{}& (\rho, \A_{\rho}^{-1}v) \in \Ucal \times C^{\infty}(\Tset^2), \\
(\rho,u) \mapsto{}& \chi \cdot \adj(\psi_0 \cdot u) \in C^{\infty}(\S).
\end{align}
The first map is smooth tame since $\E$ is a continuous tame linear map (see the construction of $W_{\rho}$ preceding \eqref{eq_Wrho}). The second, third, and fourth maps are smooth tame by Lemma \ref{lemma_Wrhotame}, Proposition \ref{prop_Arhoinvsmoothtame}, and Lemma \ref{lemma_adjointtame} respectively. Since a composition of smooth tame maps is smooth tame, $V\Phi$ is smooth tame.
\end{proof}

\section{Proof of the Main Theorems}

In this short section we prove Theorem \ref{theorem_main}, Theorem \ref{theorem_a}, and Theorem \ref{theorem_b}. 

\begin{proof}[Proof of Theorem \ref{theorem_main}]
In Section \ref{sec_mainresult} we defined the operator $\Phi : \Ucal \subset C^{\infty} (\S) \to C^{\infty}_0(D)$ by $\Phi(\rho) = S_{\rho}$, where $S_{\rho}$ is a generating function of the form \eqref{eq_genfun1}, and $\Ucal$ is an open neighbourhood of $0$ in $C^{\infty}(\S)$. $C^{\infty}(\S)$ and $C^{\infty}_0(D)$ are tame spaces (see Example \ref{example_tamespaces}). By Theorem \ref{theorem_tame1}, $\Phi$ is a smooth tame map. Theorem \ref{theorem_rightinverse} implies that there is a right inverse $V\Phi$ of $D\Phi$, and Theorem \ref{theorem_tame2} implies that $V\Phi$ is smooth tame. Therefore the conditions of Theorem \ref{theorem_nashmoser} are satisfied, so $\Phi$ is locally surjective. \new{Since $\Phi(0)=0$, $\Phi(\Ucal)$ contains a neighbourhood $\Vcal$ of $0$. The same argument applies with $\Ucal$ replaced by any smaller neighbourhood of $0$.}
\end{proof}

\begin{proof}[Proof of Theorem \ref{theorem_b}]
We note that Theorem \ref{theorem_b} follows from Theorem \ref{theorem_main}. Indeed, fix a closed disc $\D$ of radius less than 1 centred at the origin in $\R^2$, and choose a closed disc $D$ and an open disc $U$, both of radius less than 1 and centred at the origin, such that \new{$\D \subset \operatorname{int} D$ and $D \subset U$}. Let $f : \D \to \R^2$ be a smooth symplectic map, sufficiently close to the identity. \new{As in the proof of Lemma \ref{lemma_genfun}, $f$ admits a generating function of the form \eqref{eq_genfun1}, defined on $\Upsilon_f^{-1}(\D) \subset D$. Using an extension operator as in Section \ref{sec_reduction}, we extend it to a function $S \in C^{\infty}_0(D)$.} Since $f$ is sufficiently close to the identity, $S$ is sufficiently close to 0, and so $S \in \Phi(\Ucal)$. \new{Therefore $S=S_{\rho}$ for some $\rho \in \Ucal$, and since a generating function determines the map it generates via \eqref{eq_genfun0}, $F_{\rho}=f$ on $\D$.}
\end{proof}

\begin{proof}[Proof of Theorem \ref{theorem_a}]
Berger-Turaev proved that there is a sequence of maps $\{f_n\}_{n\in \Nset} \in \symp(\D)$ such that $f_n \to \id$ in the $C^{\infty}$ topology, and for each $n \in \Nset$ there is an $f_n$-invariant set $\Lambda_n \subset \D$ of positive measure \new{(a stochastic island) at every point of which $f_n$ has positive maximal Lyapunov exponent} \new{\cite{berger2019herman}}. Since, by Theorem \ref{theorem_b}, any sufficiently near-identity symplectic embedding of $\D$ is realised by the return map of a geodesic flow, we find that for $n$ sufficiently large there is a smooth metric $g_n$ on $\S$, with $g_n \to g_0$ in $C^{\infty}$ \new{(since Theorem \ref{theorem_main} holds for every sufficiently small neighbourhood $\Ucal$ of $0$)}, such that the return map to the equator equals $f_n$ in $\D$. \new{Therefore} $f_n$ has positive maximal Lyapunov exponent (defined by \eqref{eq_maxlyap}) in a set of positive measure. This positive maximal Lyapunov exponent passes over to the geodesic flow $\phi^t_{g_n}$ on $S T^*\S$ on a set of positive measure as can be seen, for example, by passing to flow box coordinates, since Lyapunov exponents are constant along orbits. Alternatively one could invoke Abramov's formula \cite{abramov1959entropy}. Either way, the corresponding geodesic flow has positive metric entropy, as defined by \eqref{eq_metricentropy}, as required. 
\end{proof}

\newpage
\appendix

\section{The Nash-Moser Theorem}\label{appendix_nashmoser}

We describe the version of the Nash-Moser Theorem that is applied in this paper, following the exposition of Hamilton \cite{hamilton1982inverse}. We first state the theorem, and then define all relevant objects used therein, so that an expert in the area could read the statement of the theorem and then skip the rest of the section. 

\begin{theorem}[Theorem 1.1.3, § III \cite{hamilton1982inverse}]\label{theorem_nashmoser}
Let $\Fcal,\Gcal$ be tame spaces and $\Phi:\Ucal\subset \Fcal\to \Gcal$ a smooth tame map. Suppose that for all $f\in \Ucal$ and all $k\in \Gcal$ the equation $D\Phi(f)h=k$ has a solution $h=V\Phi(f)k$, and that $V\Phi:\Ucal\times \Gcal\to \Fcal$ is a smooth tame map. Then $\Phi$ is locally surjective, with a smooth tame local right inverse.
\end{theorem}

We note that this theorem does not require injectivity of $\Phi$, which suits the purposes of this paper. Naturally there are also true Nash-Moser inverse function theorems; see for example Theorem 1.1.1 in § III of \cite{hamilton1982inverse}. 

Recall that a \emph{metrisable locally convex topological vector space} is a vector space $\Fcal$ with a topology that arises from a countable family $\{ \| \cdot \|_n \}_{n \in \Nset}$ of seminorms. The topology is \emph{Hausdorff} if and only if $f=0$ whenever $\| f \|_n=0$ for all $n$. A sequence $\{ f_j \}_{j \in \Nset} \subset \Fcal$ is \emph{Cauchy} if it is Cauchy with respect to every seminorm $\| \cdot \|_n$. The space $\Fcal$ is \emph{complete} if every Cauchy sequence converges. 

\begin{definition}
A \emph{graded Fréchet space}, or simply \emph{graded space}, is a complete Hausdorff metrisable locally convex topological vector space $\Fcal$ whose corresponding family $\{ \| \cdot \|_n \}_{n \in \Nset}$ of seminorms satisfies 
\begin{equation}
\| f \|_0 \leq \| f \|_1 \leq \| f \|_2 \leq \cdots
\end{equation}
for all $f \in \Fcal$. 
\end{definition}

\begin{definition}
Let $\Fcal$ and $\Gcal$ be graded spaces. A linear map $L: \Fcal \to \Gcal$ satisfies a \emph{tame estimate} of degree $r$ and base $b$ if
\begin{equation}
\| Lf \|_n \leq C \| f \|_{n+r}
\end{equation}
for all $n \geq b$, with a constant $C>0$ which may depend on $n$. $L$ is a \emph{tame linear map} if it satisfies a tame estimate for some $r$ and $b$. 
\end{definition}

\begin{definition}\label{def_modelspace}
Let $(X, \| \cdot \|)$ be a Banach space. We denote by $\Sigma(X)$ the space of exponentially decreasing sequences in $X$; that is, sequences $\{ f_n \}_{\Nset} \subset X$ such that
\begin{equation}\label{eq_modelspacesns}
\| f \|_n = \sum_{k=0}^{\infty} e^{nk} \| f_k \| < \infty
\end{equation}
for all $n \in \Nset$. 
\end{definition}

\begin{definition}\label{def_tamespace}
Let $\Fcal$ be a graded space. We say that $\Fcal$ is a \emph{tame space} if it is a tame direct summand of $\Sigma(X)$ for some Banach space $(X, \| \cdot \|)$, meaning there are tame linear maps $L : \Fcal \to \Sigma (X)$ and $M: \Sigma (X) \to \Fcal$ such that $ML = \textrm{id}_{\Fcal}$.
\end{definition}

\begin{example}\label{example_tamespaces}
\begin{enumerate}
\item
For any Banach space $(X, \| \cdot \|)$, the so-called \emph{model space} $\Sigma(X)$ described in Definition \ref{def_modelspace} is a tame space with seminorms defined by \eqref{eq_modelspacesns}. The Banach space itself is also a tame space, with all seminorms equal to the norm. 
\item
Let $\mathcal M$ be a compact manifold, with or without boundary. Then $C^{\infty}(\mathcal M)$ is a tame space (see Theorem 1.3.6 and Corollary 1.3.7 in § II of \cite{hamilton1982inverse}), with the seminorms given by the $C^n$ norms, or equivalently the Sobolev norms. 
\item
Let $D$ be a compact disc centred at the origin in $\R^d$. The set $C^{\infty}_0(D)$ consisting of smooth functions $f:D \to \R$ such that $f(0)=0$ is a tame space with the topology of seminorms inherited from $C^{\infty}(D)$. Indeed, since it is a closed subspace of $C^{\infty}(D)$ it is a graded Fréchet space. Since $C^{\infty}(D)$ itself is a tame space by the previous example, there are a Banach space $(X, \| \cdot \|)$ and tame linear maps $L: C^{\infty}(D) \to \Sigma(X)$ and $M: \Sigma(X) \to C^{\infty}(D)$ such that $ML=\textrm{id}_{C^{\infty}(D)}$ by Definition \ref{def_tamespace}. Denote by $\imath : C_0^{\infty}(D) \hookrightarrow C^{\infty}(D)$ the inclusion map, and by $\pi_0 : C^{\infty}(D) \to C^{\infty}_0(D)$ the projection defined by \new{$\pi_0(f)(x)$}$=f(x)-f(0)$ for $f \in C^{\infty}(D)$. The inclusion is obviously tame linear since $\| \imath f \|_n= \| f \|_n$ for all $f \in C^{\infty}_0(D)$ and $n \in \Nset$. The projection $\pi_0$ is also tame linear; indeed $\| \pi_0 f\|_n \leq 2 \| f \|_n$ for all $f \in C^{\infty}(D)$. Therefore the maps $L_0: C^{\infty}_0(D) \to \Sigma(X)$ and $M_0: \Sigma(X) \to C^{\infty}_0(D)$ defined by $L_0=L \imath$ and $M_0=\pi_0 M$ are tame linear maps. Moreover $M_0 L_0=\textrm{id}_{C^{\infty}_0(D)}$ since $ML=\textrm{id}_{C^{\infty}(D)}$ and \new{$\pi_0 \imath$}$ = \textrm{id}_{C^{\infty}_0(D)}$, so $C^{\infty}_0(D)$ is a tame space by definition. 
\end{enumerate}
\end{example}

\begin{definition}\label{def_derivative}
Let $\Fcal$ and $\Gcal$ be graded spaces, $\Ucal \subset \Fcal$ an open set, and $\Phi: \Ucal \to \Gcal$ a continuous map. The \emph{derivative} of $\Phi$ at the point $f \in \Ucal$ in the direction $h \in \Fcal$ is defined by 
\begin{equation}
D \Phi (f) h = \lim_{t \to 0} \frac{\Phi (f+th)-\Phi(f)}{t}. 
\end{equation} 
We say that $\Phi$ is \emph{differentiable} if the limit exists, and $C^1$ if in addition the map $D \Phi : \Ucal \times \Fcal \to \Gcal$ that sends $(f, h) \mapsto D \Phi (f) h$ is continuous in the product topology. The second derivative, if it exists, is 
\begin{equation}
D^2 \Phi (f) \{ h,k\} = \lim_{t \to 0} \frac{D \Phi (f+tk)h-D \Phi(f)h}{t}. 
\end{equation}
Higher derivatives $D^{\ell} \Phi (f) \{h_1, \ldots, h_{\ell}\}$ are defined analogously by iterating this definition. As usual, if \new{$k$} derivatives exist and are continuous in the product topology we say that $\Phi$ is $C^k$, and it is \emph{smooth} if all derivatives exist and are continuous in the corresponding product topology. 
\end{definition}

\begin{definition}
Let $\Fcal$ and $\Gcal$ be graded spaces, $\Ucal \subset \Fcal$ an open set, and $\Phi: \Ucal \to \Gcal$ a nonlinear map. We say that $\Phi$ satisfies a \emph{tame estimate} of degree $r$ and base $b$ if
\begin{equation}
\| \Phi(f) \|_n \leq C \left( 1+ \| f \|_{n+r} \right)
\end{equation}
for all $n \geq b$, with a constant $C>0$ which may depend on $n$. Then $\Phi$ is a \emph{tame map} if it is continuous, and satisfies a tame estimate in a neighbourhood of each point. We note that $r$, $b$, $C$ may vary from neighbourhood to neighbourhood. 
\end{definition}

\begin{definition}
Let $\Fcal$ and $\Gcal$ be graded spaces, $\Ucal \subset \Fcal$ an open set, and $\Phi: \Ucal \to \Gcal$ a nonlinear map. Then $\Phi$ is called a \emph{smooth tame} map if it is smooth and all of its derivatives are tame. 
\end{definition}

\newpage

\noindent
\textbf{Acknowledgments:} The author would like to thank Gerhard Knieper for bringing this problem to his attention. This work was partially supported by the project RACIMEL (PID2024-158570NB-I00). 

\vspace{2em}
\noindent
\textbf{AI Declaration:} The idea to solve the problem by inverting an operator using the Nash-Moser theorem and the Funk transform is the author's. AI assistance (Claude Opus 5.5 (Anthropic)) was used in the more recent work on the problem, especially in the tame estimates, to investigate various methods, and to finish or construct arguments. About half of Section \ref{sec_tame1} and all of Section \ref{sec_tame2} were written by Claude and edited by the author. The rest of the paper was written by the author. The author has checked all arguments and takes full responsibility for the contents of the paper.

\bibliographystyle{abbrv}
\bibliography{gf_refs} 

@article{chern1955elementary,
  title={An elementary proof of the existence of isothermal parameters on a surface},
  author={Chern, Shiing-Shen},
  journal={Proceedings of the American Mathematical Society},
  volume={6},
  number={5},
  pages={771--782},
  year={1955}
}

@article{guillemin1976radon,
  title={The {Radon} transform on {Zoll} surfaces},
  author={Guillemin, Victor},
  journal={Advances in Mathematics},
  volume={22},
  number={1},
  pages={85--119},
  year={1976},
  publisher={Elsevier}
}

@article{hamilton1982inverse,
  title={The inverse function theorem of {Nash} and {Moser}},
  author={Hamilton, Richard S},
  journal={Bulletin of the American Mathematical Society},
  volume={7},
  number={1},
  pages={65--222},
  year={1982}
}

@book{teschl2012ordinary,
  title={Ordinary differential equations and dynamical systems},
  author={Teschl, Gerald},
  volume={140},
  year={2012},
  publisher={American Mathematical Soc.}
}

@book{helgason2011integral,
  title={Integral geometry and Radon transforms},
  author={Helgason, Sigurdur},
  year={2010},
  publisher={Springer}
}

@article{funk1915geometrische,
  title={{Über eine geometrische Anwendung der Abelschen Integralgleichung}},
  author={Funk, Paul},
  journal={Mathematische Annalen},
  volume={77},
  number={1},
  pages={129--135},
  year={1915}
}

@article{funk1913flachen,
  title={{Über Flächen mit lauter geschlossenen geodätischen Linien}},
  author={Funk, Paul},
  journal={Mathematische Annalen},
  volume={74},
  number={2},
  pages={278--300},
  year={1913}
}

@article{pesin1977characteristic,
  title={Characteristic {Lyapunov} exponents and smooth ergodic theory},
  author={Pesin, Ya B},
  journal={Russian mathematical surveys},
  volume={32},
  number={4},
  pages={55--114},
  year={1977}
}

@book{anosov1967geodesic,
  title={Geodesic Flows on Closed {Riemannian} Manifolds of Negative Curvature},
  author={Anosov, D.V.},
  year={1967},
  publisher={Tr. Mat. Inst. Steklova},
  volume={90}
}

@article{donnay1988geodesic,
  title={Geodesic flow on the two-sphere, Part {I}: Positive measure entropy},
  author={Donnay, Victor J},
  journal={Ergodic Theory and Dynamical Systems},
  volume={8},
  number={4},
  pages={531--553},
  year={1988},
  publisher={Cambridge University Press}
}

@article{donnay1988geodesic2,
  title={Geodesic flow on the two-sphere, Part {II}: Ergodicity},
  author={Donnay, Victor J},
  journal={Dynamical Systems},
  volume={8},
  pages={112--153},
  year={1988},
  publisher={Springer Berlin}
}

@article{burns1989real,
  title={Real analytic {Bernoulli} geodesic flows on {$S^2$}},
  author={Burns, Keith and Gerber, Marlies},
  journal={Ergodic theory and dynamical systems},
  volume={9},
  number={1},
  pages={27--45},
  year={1989},
  publisher={Cambridge University Press}
}

@article{knieper2002c,
  title={{$C^{\infty}$} genericity of positive topological entropy for geodesic flows on {$S^2$}},
  author={Knieper, Gerhard and Weiss, Howard},
  journal={Journal of Differential Geometry},
  volume={62},
  number={1},
  pages={127--141},
  year={2002},
  publisher={Lehigh University}
}

@article{burns2021open,
  title={Open problems and questions about geodesics},
  author={Burns, Keith and Matveev, Vladimir S},
  journal={Ergodic Theory and Dynamical Systems},
  volume={41},
  number={3},
  pages={641--684},
  year={2021},
  publisher={Cambridge University Press}
}

@inproceedings{Herman1998,
  author    = {Herman, Michael},
  title     = {Some Open Problems in Dynamical Systems},
  booktitle = {Proceedings of the International Congress of Mathematicians, Vol. II (Berlin, 1998)},
  series    = {Documenta Mathematica, Extra Volume ICM II},
  year      = {1998},
  pages     = {797--808},
  publisher = {Deutsche Mathematiker-Vereinigung},
  address   = {Bielefeld}
}

@article{berger2019herman,
  title={On {Herman's} positive entropy conjecture},
  author={Berger, Pierre and Turaev, Dmitry},
  journal={Advances in Mathematics},
  volume={349},
  pages={1234--1288},
  year={2019},
  publisher={Elsevier}
}

@article{knieper1994surface,
  title={A surface with positive curvature and positive topological entropy},
  author={Knieper, Gerhard and Weiss, Howard},
  journal={Journal of Differential geometry},
  volume={39},
  number={2},
  pages={229--249},
  year={1994},
  publisher={Lehigh University}
}

@article{contreras2002genericity,
  title={Genericity of geodesic flows with positive topological entropy on {$S^2$}},
  author={Contreras-Barandiar{\'a}n, Gonzalo and Paternain, Gabriel P},
  journal={Journal of Differential Geometry},
  volume={61},
  number={1},
  pages={1--49},
  year={2002},
  publisher={Lehigh University}
}

@article{contreras2010geodesic,
  title={Geodesic flows with positive topological entropy, twist maps and hyperbolicity},
  author={Contreras, Gonzalo},
  journal={Annals of mathematics},
  pages={761--808},
  year={2010},
  publisher={JSTOR}
}

@article{clarke2022generic,
  title={Generic properties of geodesic flows on analytic hypersurfaces of {Euclidean} space},
  author={Clarke, Andrew},
journal = {Discrete and Continuous Dynamical Systems},
volume = {42},
number = {12},
pages = {5839-5868},
year = {2022},
issn = {1078-0947},
doi = {10.3934/dcds.2022127}
}

@article{nash1954c,
  title={{$C^1$} isometric imbeddings},
  author={Nash, John},
  journal={Annals of mathematics},
  volume={60},
  number={3},
  pages={383--396},
  year={1954},
  publisher={JSTOR}
}

@article{nash1956imbedding,
  title={The imbedding problem for {Riemannian} manifolds},
  author={Nash, John},
  journal={Annals of mathematics},
  volume={63},
  number={1},
  pages={20--63},
  year={1956},
  publisher={JSTOR}
}

@article{gonchenko2007homoclinic,
  title={Homoclinic tangencies of arbitrarily high orders in conservative and dissipative two-dimensional maps},
  author={Gonchenko, Sergey and Turaev, Dmitry and Shilnikov, Leonid},
  journal={Nonlinearity},
  volume={20},
  number={2},
  pages={241--275},
  year={2007}
}

@article{gelfreich2010universal,
  title={Universal dynamics in a neighborhood of a generic elliptic periodic point},
  author={Gelfreich, Vassili and Turaev, Dmitry},
  journal={Regular and Chaotic Dynamics},
  volume={15},
  number={2},
  pages={159--164},
  year={2010},
  publisher={Springer}
}

@article{peetre1961another,
  title={Another approach to elliptic boundary problems},
  author={Peetre, Jaak},
  journal={Communications on pure and applied mathematics},
  volume={14},
  number={4},
  pages={711--731},
  year={1961}
}

@inproceedings{berger2026wild,
  title={Wild dynamics on manifolds},
  author={Berger, Pierre},
  booktitle={International Congress of Mathematicians 2026},
  pages={24--41},
  year={2026},
  organization={SIAM}
}

@article{liu2026positive,
  title={Positive Liouville Entropy near the Round Two-Sphere},
  author={Liu, Fei and Liu, Xiaokai and Ures, Raul and Zhang, Yinghan},
  journal={arXiv preprint arXiv:2612.10547},
  year={2026}
}

@inproceedings{abramov1959entropy,
  title={On the entropy of a flow},
  author={Abramov, Leonid M},
  booktitle={Dokl. Akad. Nauk SSSR},
  volume={128},
  number={5},
  pages={873--875},
  year={1959}
}

\end{document}